\documentclass[onefignum,onetabnum]{siamart251216} 

\usepackage{enumitem}
\setlist[itemize]{leftmargin=*}
\setlist[enumerate]{leftmargin=*}

\usepackage{lipsum}
\usepackage{amsfonts}
\usepackage{graphicx}
\usepackage{epstopdf}
\usepackage{algorithmic}
\ifpdf
  \DeclareGraphicsExtensions{.eps,.pdf,.png,.jpg}
\else
  \DeclareGraphicsExtensions{.eps}
\fi

\usepackage{microtype} 
\usepackage{amssymb}
\usepackage{bm}
\usepackage{mathtools} 
\usepackage{float}
\usepackage{tabularx}
\usepackage{pdflscape}
\usepackage{booktabs}
\usepackage{xurl}
\usepackage{subcaption}
\allowdisplaybreaks

\newsiamremark{assumption}{Assumption}
\newsiamremark{example}{Example}
\newsiamremark{remark}{Remark}

\AddToHook{env/assumption/begin}{\crefalias{theorem}{assumption}}
\AddToHook{env/example/begin}{\crefalias{theorem}{example}}
\AddToHook{env/remark/begin}{\crefalias{theorem}{remark}}

\crefname{assumption}{assumption}{assumptions}
\Crefname{assumption}{Assumption}{Assumptions}
\crefname{example}{example}{examples}
\Crefname{example}{Example}{Examples}
\crefname{remark}{remark}{remarks}
\Crefname{remark}{Remark}{Remarks}

\headers{PACL II: fully discrete multi-entropy stability}{Y.~Wu and Z.~Sun}

\title{PACL for compact single-step DG methods, II: Fully discrete multi-entropy stability for hyperbolic conservation laws\thanks{Submitted to the editors DATE.
}}

\author{Yue~Wu\thanks{Division of Applied Mathematics, Brown University, Providence, RI 02912, USA (\protect\href{mailto:yue_wu3@brown.edu}{yue\_wu3@brown.edu}).}
\and Zheng~Sun\thanks{Department of Mathematics, The University of Alabama, Tuscaloosa, AL 35487, USA (\protect\href{mailto:zsun30@ua.edu}{zsun30@ua.edu}).}}

\newcommand{\dd}{\,\mathrm d}
\newcommand{\R}{\mathbb R}
\newcommand{\vect}[1]{\mathbf{#1}}

\newcommand{\norm}[1]{\left\lVert{#1}\right\rVert}
\newcommand{\abs}[1]{\left\lvert{#1}\right\rvert}
\newcommand{\avg}[1]{\langle{#1}\rangle}

\DeclareMathOperator{\diam}{diam}

\newcommand{\Pk}{\mathbb P}
\newcommand{\Qk}{\mathbb Q}

\newcommand{\GE}{\mathcal G_{\mathrm E}}

\DeclareMathOperator{\dist}{dist}

\usepackage{tikz}
\newcommand{\op}[1]{\mathsf{#1}}

\ifpdf
\hypersetup{
  pdftitle={PACL for compact single-step DG methods, II: Fully discrete multi-entropy stability for hyperbolic conservation laws},
  pdfauthor={Yue Wu and Zheng Sun}
}
\fi

\begin{document}

\maketitle

\begin{abstract}
	We extend the Patch-based Admissibility and Conservative Limiting (PACL) framework to fully discrete multi-entropy stability for compact single-step discontinuous Galerkin (DG) methods for hyperbolic conservation laws. These methods include compact Runge--Kutta DG, ADER-DG, and Lax--Wendroff DG methods. Under a suitable CFL condition, we establish a weak entropy inequality for the weighted patch averages after a complete time step. Conservative patchwise redistribution of the cell averages and entropy budgets, followed by cellwise scaling, yields fully discrete cell entropy inequalities for a prescribed finite family of smooth uniformly convex entropies. The framework accommodates arbitrary consistent conservative interface fluxes, signed Runge--Kutta output weights in compact Runge--Kutta DG methods and compatible quadrature rules with possibly negative face weights. No auxiliary low-order discretization is required. We prove that one limiting step preserves the local approximation order for smooth solutions, including at degenerate extrema, and establish a Lax--Wendroff theorem. Numerical examples for scalar conservation laws and the compressible Euler equations demonstrate the accuracy and robustness of the proposed methods.
\end{abstract}



\section{Introduction}\label{sec:intro}

It is well known that solutions to nonlinear hyperbolic conservation laws can develop discontinuities in finite time even from smooth initial data. Since weak solutions are generally not unique, entropy inequalities are imposed to select physically relevant solutions. For scalar conservation laws, uniqueness follows from the Kru\v{z}kov entropy inequalities under standard assumptions~\cite{10.1070/SM1970v010n02ABEH002156}. Under suitable consistency assumptions on the numerical fluxes, any strong limit of conservative approximations satisfying discrete entropy inequalities is a weak solution satisfying the corresponding entropy inequalities~\cite{10.1002/cpa.3160130205,10.1090/S0025-5718-06-01881-3}. Entropy stability can be established via monotonicity for scalar laws~\cite{10.1090/S0025-5718-1980-0551288-3}, homotopy arguments~\cite{10.1016/B978-0-12-775850-3.50018-2}, averaging of exact Riemann solutions~\cite{10.1137/1025002}, or sufficient numerical dissipation~\cite{10.1090/S0025-5718-1984-0758189-X,10.1090/S0025-5718-1987-0890255-3,10.1017/S0962492902000156}.

\subsection{A brief review of entropy-stable high-order schemes}

For discontinuous Galerkin (DG) methods, Jiang and Shu~\cite{10.1090/S0025-5718-1994-1223232-7} proved a semi-discrete cell inequality for the square entropy of scalar laws. Semi-discrete stability for \emph{one} prescribed convex entropy can be achieved using summation-by-parts (SBP) operators, entropy-conservative volume fluxes, and entropy-stable interface fluxes~\cite{10.1137/130932193,10.1016/j.jcp.2015.08.034, 10.1016/j.jcp.2017.05.025,10.1016/j.jcp.2018.02.033, 10.4208/csiam-am.2020-0003}. Such semi-discrete entropy stability can also be obtained through artificial viscosity~\cite{10.1016/j.jcp.2025.113926,10.1016/j.jcp.2025.114380}. Fully discrete entropy stability has been established using space--time DG formulations in entropy variables~\cite{10.1007/978-3-642-58535-7_5,10.1007/s00211-013-0558-0}, temporal relaxation~\cite{10.1016/j.camwa.2020.06.016}, and flux correction based on entropy-stable low-order schemes~\cite{10.1016/j.cma.2021.114428,10.1007/s10915-022-01792-0}. Carlier and Renac~\cite{10.1137/22M1492015} derived invariant-domain conditions for high-order cell averages by convex decomposition into three-point updates.

More recently, several limiter-based constructions have targeted fully discrete entropy inequalities for high-order DG methods. Liu, Guo, Jiang, and Sun~\cite{10.48550/arXiv.2603.27478} combine a forward Euler cell-average entropy estimate~\cite{10.1137/22M1492015} with end-of-step cellwise scaling and strong-stability-preserving (SSP) multistep formulas. Wu~\cite{10.48550/arXiv.2604.00301} proposed a unified limiting framework for entropy stability, positivity preservation and oscillation suppression. These approaches were further extended to relativistic hydrodynamics~\cite{10.48550/arXiv.2608.09327} and compressible magnetohydrodynamics (MHD)~\cite{10.48550/arXiv.2609.07005,10.48550/arXiv.2609.26791}. For entropy stability of compact single-step DG in the predictor--corrector form of \cite{10.1016/j.jcp.2010.10.024}, including compact Runge--Kutta DG (cRKDG)~\cite{10.1137/23M158629X}, arbitrary high-order derivative DG (ADER-DG)~\cite{10.1016/j.jcp.2008.05.025} and Lax--Wendroff DG (LWDG)~\cite{10.1016/j.cma.2004.11.007}, Liu, Jiang, and Zhang~\cite{10.48550/arXiv.2610.30535} retain the preliminary conservative cell average and project a high-order numerical entropy flux onto an interface feasibility interval. Their accuracy analysis for one-dimensional scalar equations assumes $\abs{u_x}+\abs{u_{xx}} \geq c_* > 0$ on the relevant local space--time neighborhood (\cite[Assumption~3.10]{10.48550/arXiv.2610.30535}), and hence excludes degenerate extrema. Sun~\cite{10.48550/arXiv.2610.18837} proves a weak cell entropy inequality for multidimensional cRKDG methods with nonnegative Runge--Kutta (RK) weights and a sufficiently dissipative Lax--Friedrichs flux.

\subsection{Our contributions}

Our goal is to construct compact single-step DG methods that mimic the entropy inequalities $\partial_t\eta_\ell(\vect{U}) +\nabla\cdot\vect{q}_\ell(\vect{U})\le0$ at the fully discrete level for a prescribed finite family of convex entropy pairs. We seek to avoid common requirements such as a carefully selected numerical flux~\cite{10.1137/1025002,10.1137/S1064827593260140,10.1016/j.jcp.2016.05.054}, a stable low-order scheme~\cite{10.1016/j.cma.2021.114428,10.1007/s10915-022-01792-0}, temporal relaxation~\cite{10.1016/j.camwa.2020.06.016}, or a convex decomposition of the cell average assigning positive weights to face quadrature nodes~\cite{10.1016/j.jcp.2009.12.030,10.1016/j.jcp.2010.08.016,10.1007/s10915-011-9472-8,10.1016/j.jcp.2022.111882,10.1137/23M1549365}.

A natural strategy is to enforce entropy inequalities by scaling the preliminary DG solution toward its cell average while retaining conservation~\cite{10.48550/arXiv.2603.27478,10.48550/arXiv.2610.30535}. By Jensen's inequality, setting the scaling coefficient to zero minimizes the total entropy at fixed cell averages. In \Cref{prop:necessity}, we show that this minimum may exceed the total entropy at the previous time step, even with an entropy-conservative numerical flux. Since conservative numerical entropy fluxes cancel globally on periodic meshes, no cell-average-preserving limiter can enforce the cell entropy inequalities in such cases.

For the same data, however, the weighted average on every vertex patch satisfies all prescribed weak entropy inequalities. We exploit this property to extend the Patch-based Admissibility and Conservative Limiting (PACL) framework of Wu and Sun~\cite{10.48550/arXiv.2611.33574} to fully discrete multi-entropy stability. We establish these patchwise inequalities under a CFL condition, redistribute the cell averages and entropy budgets within each patch, and scale the solution about the corrected cell averages. As shown in \Cref{thm:cell}, the resulting scheme is locally conservative~\eqref{eq:conservation} and satisfies the fully discrete cell entropy inequalities~\eqref{eq:cellentropy}. The framework also permits signed RK output weights in cRKDG.

Under the hypotheses of \Cref{thm:entropy-limit}, every strong $L^1$ limit is a weak solution satisfying all prescribed entropy inequalities. We further prove that a single limiting step preserves the local approximation order for smooth interior solutions, including at degenerate extrema (\Cref{thm:accuracy}).

A key feature of PACL is that shared face fluxes cancel on each patch by continuity of the vertex hat functions. Consequently, the sufficient CFL condition for patch feasibility is independent of the choice of consistent conservative interface flux. PACL thus provides a safeguard for entropy stability even when the underlying conservative scheme is linearly unstable. In such cases, however, the global convergence order may deteriorate despite the preservation of one-step accuracy (\Cref{rem:global-accuracy}).

\subsection{Organization of the paper}

The rest of this paper is organized as follows. \Cref{sec:step} introduces the compact single-step DG methods. \Cref{sec:weak} establishes patch feasibility and shows why cell average corrections may be necessary. \Cref{sec:limiting} presents the conservative limiting algorithm, proves cell entropy inequalities, and states a Lax--Wendroff theorem. \Cref{sec:accuracy} proves that a single limiting step preserves the approximation order. \Cref{sec:experiments} presents numerical experiments.

\section{Compact single-step DG methods and patch quantities}\label{sec:step}

Consider $\vect{U}_t + \sum_{j=1}^d \partial_{x_j} \vect{f}_j(\vect{U})=0$ on a periodic domain. Here $\vect{U}$ belongs to an open convex set $\mathcal G\subset\R^m$, $f=(\vect{f}_1,\ldots,\vect{f}_d)$, and $\vect{f}_{\vect{n}}(\vect{U})=\sum_j n_j \vect{f}_j(\vect{U})$ denotes the interface flux for a unit vector $\vect{n}=(n_1,\ldots,n_d)$. An entropy pair consists of a convex scalar entropy function $\eta$ and an entropy flux $\vect{q}$ satisfying $Dq_j=D\eta\,D\vect{f}_j$. Let $\mathcal D\Subset\mathcal G$ be a compact convex admissible set with nonempty interior.

Following \cite[Sections~2.1 and 3.1]{10.48550/arXiv.2611.33574}, consider a conforming mesh of intervals, affine triangles or bilinear quadrilaterals. Use $\mathbb V_K=\Pk^{k_K}(K)$ on intervals and triangles and $\mathbb V_K=\{\widehat v\circ T_K^{-1}:\widehat v\in\Qk^{k_K}([0,1]^2)\}$ on quadrilaterals. Assume $\norm{DT_K}_\infty\le Ch_K$ and $\norm{(DT_K)^{-1}}_\infty\le C/h_K$. For systems, use these spaces componentwise.

Let $\psi_a$ be the continuous piecewise linear or mapped bilinear hat associated with vertex $a$. These nonnegative functions form a partition of unity. Assume $k_K\ge1$ so that $\psi_a|_K\in\mathbb V_K$ (\Cref{rem:zero-degree} treats $k_K=0$). Write $\mathcal T_a$ for the cells sharing vertex $a$ and $\mathcal A_K$ for the vertices of $K$. We call $(a,K)$ an \emph{active pair} if $K\in\mathcal T_a$. As in \cite[Eq.~(5.10)]{10.48550/arXiv.2611.33574}, let $\omega_K\coloneqq\bigcup_{a\in\mathcal A_K}\bigcup_{J\in\mathcal T_a}J$. Define
\begin{equation}\label{eq:moments}
	\begin{aligned}
		m_{aK}&\coloneqq\int_K\psi_a\dd x, &
		m_a&\coloneqq\sum_{K\in\mathcal T_a}m_{aK},\\
		\avg{w}_{aK}&\coloneqq\frac{1}{m_{aK}}\int_K\psi_a w\dd x, &
		\avg{w}_a&\coloneqq\frac{1}{m_a}\sum_{K\in\mathcal T_a}m_{aK}\avg{w}_{aK}.
	\end{aligned}
\end{equation}
Write $\bar w_K \coloneqq \abs{K}^{-1}\int_Kw\dd x$. Unless a quadrature rule is specified, integrals are exact.

\subsection{The completed conservative update}\label{subsec:corrector}

Throughout this paper, $k$ denotes the spatial polynomial degree and $p$ the order of the complete time discretization. For $e\subset\partial K$, face fluxes indexed by $K,e$ are oriented outward from $K$, with unit normal $\vect{n}_{K,e}$. The preliminary polynomial $\vect{U}_h^\star$ after a step of length $\tau$ satisfies, for every $\vect{v}\in(\mathbb V_K)^m$,
\begin{equation}\label{eq:dg}
	\int_K \vect{U}_h^\star\cdot \vect{v} \dd x = \int_K \vect{U}_h^n\cdot \vect{v}\dd x + \tau \int_K F_{K,\tau} : \nabla \vect{v}\dd x - \tau \sum_{e\subset\partial K} \int_e \widehat{\vect{F}}_{K,e,\tau} \cdot \vect{v}\dd S .
\end{equation}
The volume flux $F_{K,\tau}$ depends only on $\vect{U}_h^n|_K$, while $\widehat{\vect{F}}_{K,e,\tau}$ depends on the two cells sharing $e$. For $e=K\cap K'$, assume $\widehat{\vect{F}}_{K,e,\tau}=-\widehat{\vect{F}}_{K',e,\tau}$. For any admissible constant state $\vect{c}$, require $F_{K,\tau}(\vect{c})=f(\vect{c})$ and $\widehat{\vect{F}}_{K,e,\tau}(\vect{c})=f(\vect{c})\vect{n}_{K,e}$.

Write $s=(t-t^n)/\tau$ and $\vect{u}=\vect{U}_h^n$, with restriction to $K$ when appropriate. \Cref{tab:steps} summarizes the local predictors and time-averaged conservative volume fluxes for the three methods. For cRKDG, the local predictors are the RK stages $\vect{Y}_i$ computed using the local DG divergence operator $\op{D}_K$, which uses the interior normal flux on each face. In Appendix~\ref{app:rk-reconstruction}, we additionally construct a polynomial predictor $\vect{P}_K$ from the RK stages to define the numerical entropy fluxes in \Cref{subsec:predictor-bounds}. For ADER-DG and LWDG, the conservative update already uses a local space--time polynomial predictor $\vect{P}_K(\cdot,s)\approx \vect{U}(\cdot,t^n+s\tau)$. For ADER-DG, $\vect{Y}^{(J)}$ denotes the result of $J$ local space--time Picard iterations starting from $\vect{Y}^{(0)}=\vect{u}$. For LWDG, $\vect{Y}_{K,j}(\vect{u})$ and $F_{K,j}(\vect{u})$ denote the $j$th Cauchy--Kowalevski (CK) time derivatives of the state and flux, respectively. Only the state derivatives are interpolated, using a uniformly bounded local operator reproducing $\mathbb V_K$, with possible enrichment to accommodate all evaluation points.

\begin{table}[htb!]
	\centering
	\caption{Local predictors and time-averaged conservative volume fluxes in \eqref{eq:dg}.}
	\label{tab:steps}
	\small
	\setlength{\tabcolsep}{2pt}
	\begin{tabular}{@{}lll@{}}
		\toprule
		Method & Local predictor & Volume flux $F_{K,\tau}$ \\
		\midrule
		cRKDG~\cite{10.1137/23M158629X}
			& $\vect{Y}_i=\vect{u}-\tau\sum_{j<i}a_{ij}\op{D}_Kf(\vect{Y}_j)$
			& $\sum_i b_i f(\vect{Y}_i)$ \\
			& $\vect{P}_K(\cdot,s)=\vect{u}-\tau\sum_i\beta_i(s)\op{D}_Kf(\vect{Y}_i)$
			(Appendix~\ref{app:rk-reconstruction})
			& \\
		ADER-DG~\cite{10.1007/s42967-023-00290-w}
			& $\vect{P}_K(\cdot,s)=\vect{Y}^{(J)}(\cdot,s)$
			& $\int_0^1 f(\vect{P}_K(\cdot,s))\dd s$ \\
		LWDG~\cite{10.1016/j.cma.2004.11.007}
			& $\vect{P}_K(\cdot,s)=\vect{u}+\sum_{j=1}^{p-1}(s\tau)^j\vect{Y}_{K,j}(\vect{u})/j!$
			& $\sum_{j=0}^{p-1}\tau^jF_{K,j}(\vect{u})/(j+1)!$ \\
		\bottomrule
	\end{tabular}
\end{table}

At each face quadrature point, all three methods evaluate the numerical flux in \eqref{eq:dg} using a two-point flux $\widehat{\vect{f}}$, such as the local Lax--Friedrichs or Harten--Lax--van Leer (HLL) flux:
\begin{equation}\label{eq:face-evaluations}
	\widehat{\vect{F}}_{K,e,\tau}
	= \sum_i w_i \widehat{\vect{f}}(\vect{n}_{K,e},\vect{Y}_i^-,\vect{Y}_i^+).
\end{equation}
Here $K^-=K$ and $K^+$ is its neighbor across $e$. For cRKDG, $\vect{Y}_i^\pm$ are the corresponding RK stage traces and $w_i=b_i$. For ADER-DG and LWDG, $\vect{Y}_i^\pm=\vect{P}_{K^\pm}(\cdot,s_i)|_e$ with time quadrature weights $w_i$. All three methods use predictor traces for the entropy quadrature in \Cref{subsec:predictor-bounds}.

\subsection{Weighted patch averages, entropy budgets, and feasibility}\label{subsec:budgets}

For each entropy pair $(\eta_\ell,\vect{q}_\ell)$, $1\le\ell\le L$, let $\vect{Q}_{K,\tau}^\ell$ and $\widehat Q_{K,e,\tau}^\ell$ be consistent with $\vect{q}_\ell$ and $\vect{q}_\ell\cdot\vect{n}_{K,e}$, respectively (\Cref{subsec:predictor-bounds}). For each active pair $(a,K)$, define the weighted state and its entropy budget by
\begin{subequations}\label{eq:share}
	\begin{align}
		\vect{z}_{aK}^\star&\coloneqq\avg{\vect{U}_h^\star}_{aK},\\
		m_{aK} b_{aK}^{\ell,\star}
		&\coloneqq \int_K\psi_a\eta_\ell(\vect{U}_h^n)\dd x
		+\tau\int_K \vect{Q}_{K,\tau}^\ell\cdot\nabla\psi_a\dd x
		-\tau\sum_{e\subset\partial K}\int_e\psi_a\widehat Q_{K,e,\tau}^\ell\dd S. \label{eq:share-2}
	\end{align}
\end{subequations}
Define the patch entropy budget $b_a^\ell \coloneqq m_a^{-1} \sum_{K \in \mathcal T_a} m_{aK} b_{aK}^{\ell,\star}$. Testing \eqref{eq:dg} componentwise with $\psi_a$ and summing \eqref{eq:share} on $\mathcal T_a$ gives
\begin{subequations}\label{eq:patch}
	\begin{align}
		\avg{\vect{U}_h^\star}_a &= \avg{\vect{U}_h^n}_a + \frac{\tau}{m_a} \sum_{K \in \mathcal T_a} \int_K F_{K,\tau} \nabla\psi_a \dd x,\label{eq:patch1}\\
		b_a^\ell &= \avg{\eta_\ell(\vect{U}_h^n)}_a + \frac{\tau}{m_a} \sum_{K \in \mathcal T_a} \int_K \vect{Q}_{K,\tau}^\ell\cdot\nabla\psi_a\dd x.\label{eq:patch2}
	\end{align}
\end{subequations}
The hat function $\psi_a$ is continuous across interior faces, so shared face fluxes cancel in both equations of \eqref{eq:patch}. Using $\avg{\vect{U}_h^\star}_a$ as the reference state, we require the following \emph{patch feasibility} conditions:
\begin{subequations}\label{eq:patch-feasibility}
	\begin{flalign}
		&\text{Patchwise weak admissibility:}
		&&\avg{\vect{U}_h^\star}_a \in \mathcal D, &&
		\label{eq:patch-feasibility-admissibility} \\
		&\text{Patchwise weak entropy inequality:}
		&&\eta_\ell(\avg{\vect{U}_h^\star}_a) \leq b_a^\ell,
		\quad 1 \leq \ell \leq L. &&
		\label{eq:patch-feasibility-entropy-budget}
	\end{flalign}
\end{subequations}
A sufficient CFL condition is derived in \Cref{sec:weak}. Here weak admissibility requires only the weighted patch average to belong to $\mathcal D$. Unlike the physical admissibility considered in \cite{10.48550/arXiv.2611.33574}, our condition requires $\mathcal D$ to be a compact convex set on which the prescribed entropies have uniformly bounded and uniformly positive definite Hessians.

\begin{remark}[One-dimensional interpretation]
	On a uniform one-dimensional mesh with cells $K_j=(x_{j-1/2},x_{j+1/2})$ of length $h$, taking $a=x_{j+1/2}$ in \eqref{eq:patch-feasibility} gives $\eta_\ell(\avg{\vect{U}_h^\star}_a) \leq \avg{\eta_\ell(\vect{U}_h^n)}_a -(\tau/h)(\bar Q_{j+1,\tau}^\ell-\bar Q_{j,\tau}^\ell)$ with $\bar Q_{j,\tau}^\ell = h^{-1}\int_{K_j}Q_{K_j,\tau}^\ell\dd x$. This resembles a weak cell entropy inequality on the dual mesh with hat-weighted averages.
\end{remark}

\section{Patch feasibility for cRKDG, ADER-DG, and LWDG}\label{sec:weak}

We derive a sufficient CFL condition for \eqref{eq:patch-feasibility} by estimating the difference between the patch entropy budget $b_a^\ell$ and $\eta_\ell(\avg{\vect{U}_h^\star}_a)$. We then show that patch feasibility may hold even when no cell-average-preserving limiter can enforce the prescribed cell entropy inequalities.

\subsection{A general criterion for patch feasibility}\label{subsec:cfl}

Fix a vertex $a$ and set $\vect{c}=\avg{\vect{u}}_a$ and $V_a=\avg{\abs{\vect{u}-\vect{c}}^2}_a$. Assume $\vect{u}(\vect{x})\in\mathcal D$. Throughout this subsection, $K$ ranges over $\mathcal T_a$.

Let $\omega=\abs{\nabla\psi_a}$ and $\norm{w}_{2,\omega}^2=\int_K\omega\abs{w}^2\dd x$. Set
\[
	\lambda_{aK} \coloneqq \frac{\int_K\omega\dd x}{m_{aK}},\quad
	\Lambda_{aK} \coloneqq \sup_{0\ne w\in\mathbb V_K}
	\frac{\norm{w}_{2,\omega}^2}{m_{aK}\avg{\abs{w}^2}_{aK}}.
\]
Taking $w\equiv1$ gives $\lambda_{aK}\le\Lambda_{aK}$. At fixed degree $k$, both scale as $h_K^{-1}$ on shape-regular cells. Let $L_{f,K}$ bound $\norm{Df}$ between $\vect{c}$ and $\vect{u}(\vect{x})$ for all $\vect{x}\in K$.

\begin{theorem}[Patchwise weak admissibility]\label{thm:patch-admissibility}
	Assume that for each $K\in\mathcal T_a$ there exists $d_{aK}^F\ge0$ such that
	\begin{equation}\label{eq:flux-state}
		\norm{\Delta F}_{2,\omega}\le d_{aK}^F\norm{\vect{u}-\vect{c}}_{2,\omega},
		\quad \Delta F\coloneqq F_{K,\tau}-f(\vect{u}).
	\end{equation}
	Then
	\begin{equation}\label{eq:patch-increments1}
		\abs{\avg{\vect{U}_h^\star}_a-\vect{c}}\le\tau A_a\sqrt{V_a},\quad
		A_a\coloneqq\max_K\sqrt{\lambda_{aK}\Lambda_{aK}}\,
		(L_{f,K}+d_{aK}^F).
	\end{equation}
	In particular, \eqref{eq:patch-feasibility-admissibility} holds if
	\begin{equation}\label{eq:cfl-state}
		\tau A_a\sqrt{V_a}\le\dist(\vect{c},\partial\mathcal D).
	\end{equation}
\end{theorem}
\begin{proof}
	Since $\sum_K\int_K\nabla\psi_a\dd x=0$, we may replace $F_{K,\tau}$ by $F_{K,\tau}-f(\vect{c})$ in \eqref{eq:patch1}, as in \cite[Lemma~3.3]{10.48550/arXiv.2611.33574}. By \eqref{eq:flux-state} and Lipschitz continuity of $f$, $\norm{F_{K,\tau}-f(\vect{c})}_{2,\omega} \le(L_{f,K}+d_{aK}^F)\norm{\vect{u}-\vect{c}}_{2,\omega}$. Applying Cauchy--Schwarz first on each cell and then over the patch yields \eqref{eq:patch-increments1}.
\end{proof}

For the patchwise weak entropy inequality~\eqref{eq:patch-feasibility-entropy-budget}, fix a smooth entropy pair $(\eta_\ell,\vect{q}_\ell)$ and set $\vect{v}_\ell=D\eta_\ell$. Define the relative entropy flux $\vect{R}_{\boldsymbol{\xi}}^\ell$ and the flux increment $\Delta \vect{G}^\ell$ by
\begin{subequations}\label{eq:relative-fluxes}
	\begin{align}
		\vect{R}_{\boldsymbol{\xi}}^\ell(\vect{w})
		&\coloneqq \vect{q}_\ell(\vect{w})-\vect{q}_\ell(\boldsymbol{\xi})
		-\vect{v}_\ell(\boldsymbol{\xi})[f(\vect{w})-f(\boldsymbol{\xi})], \label{eq:relativevolume}\\
		\Delta \vect{G}^\ell
		&\coloneqq \vect{Q}_{K,\tau}^\ell-\vect{q}_\ell(\vect{u})
		-\vect{v}_\ell(\vect{c})\Delta F. \label{eq:delta-G}
	\end{align}
\end{subequations}
Since $\vect{q}_\ell(\vect{c})-\vect{v}_\ell(\vect{c})f(\vect{c})$ cancels in the patch sum, subtracting $\vect{v}_\ell(\vect{c})$ times \eqref{eq:patch1} from \eqref{eq:patch2} gives, whenever \eqref{eq:patch-feasibility-admissibility} holds,
\begin{equation}\label{eq:patch-gap-decomposition}
	b_a^\ell-\eta_\ell(\avg{\vect{U}_h^\star}_a)
	=J_a^\ell-H_a^\ell+I_a^\ell
	+\frac{\tau}{m_a}\sum_K\int_K\Delta \vect{G}^\ell\cdot\nabla\psi_a\dd x.
\end{equation}
Here $J_a^\ell \coloneqq \avg{\eta_\ell(\vect{u})}_a-\eta_\ell(\vect{c})$ is the \emph{Jensen gap}, $H_a^\ell \coloneqq \eta_\ell(\avg{\vect{U}_h^\star}_a)-\eta_\ell(\vect{c}) -\vect{v}_\ell(\vect{c})(\avg{\vect{U}_h^\star}_a-\vect{c})$ is the Taylor remainder, and $I_a^\ell \coloneqq \frac{\tau}{m_a}\sum_K\int_K \vect{R}_{\vect{c}}^\ell(\vect{u})\cdot\nabla\psi_a\dd x$. Only $\Delta \vect{G}^\ell$ involves the cell-local entropy volume flux $\vect{Q}_{K,\tau}^\ell$.

\begin{theorem}[Patchwise weak entropy inequality]\label{thm:patch}
	Assume \eqref{eq:flux-state} and $0\prec\mu_\ell I\preceq D^2\eta_\ell\preceq M_\ell I$ on $\mathcal D$ for each prescribed entropy. Assume that for each $K\in\mathcal T_a$ there exists $d_{aK}^\ell\ge0$ such that
	\begin{equation}\label{eq:flux-entropy}
		-\int_K\Delta \vect{G}^\ell\cdot\nabla\psi_a\dd x\le d_{aK}^\ell\norm{\vect{u}-\vect{c}}_{2,\omega}^2,\quad K\in\mathcal T_a,\quad 1\le\ell\le L.
	\end{equation}
	Whenever \eqref{eq:patch-feasibility-admissibility} holds, we have
	\begin{equation}\label{eq:patch-gap-estimate}
		b_a^\ell-\eta_\ell(\avg{\vect{U}_h^\star}_a)\ge J_a^\ell-\left(\tau B_a^\ell+\tfrac12 M_\ell\tau^2 A_a^2\right)V_a,
	\end{equation}
	where $B_a^\ell\coloneqq\max_K\Lambda_{aK}(\tfrac12 M_\ell L_{f,K}+d_{aK}^\ell)$. In particular, under \eqref{eq:cfl-state}, \eqref{eq:patch-feasibility-entropy-budget} holds if
	\begin{equation}\label{eq:cfl-entropy}
		2\tau B_a^\ell+M_\ell\tau^2 A_a^2\le\mu_\ell,\quad 1\le\ell\le L.
	\end{equation}
\end{theorem}
\begin{proof}
	Assume \eqref{eq:patch-feasibility-admissibility}. Taylor expansion at $\vect{c}$, $\avg{\vect{u}-\vect{c}}_a=0$ and \eqref{eq:patch-increments1} give $J_a^\ell\ge\tfrac12\mu_\ell V_a$ and $0\le H_a^\ell\le\tfrac12 M_\ell\tau^2 A_a^2V_a$. For $\boldsymbol{\xi},\vect{w}\in\mathcal D$, set $\vect{z}(t)=\boldsymbol{\xi}+t(\vect{w}-\boldsymbol{\xi})$. By $Dq_{\ell,j}=\vect{v}_\ell D\vect{f}_j$, we have $\frac{\mathrm d}{\mathrm dt}\vect{R}_{\boldsymbol{\xi}}^\ell(\vect{z}(t))=[\vect{v}_\ell(\vect{z}(t))-\vect{v}_\ell(\boldsymbol{\xi})]\,Df(\vect{z}(t))[\vect{w}-\boldsymbol{\xi}]$. Then $\abs{\vect{v}_\ell(\vect{z}(t))-\vect{v}_\ell(\boldsymbol{\xi})}\le M_\ell t\abs{\vect{w}-\boldsymbol{\xi}}$ gives
	\begin{equation}\label{eq:relative-flux-bound}
		\abs{\vect{R}_{\boldsymbol{\xi}}^\ell(\vect{w})}\le\tfrac12 M_\ell\sup_{\vect{z}\in[\boldsymbol{\xi},\vect{w}]}\norm{Df(\vect{z})}\,\abs{\vect{w}-\boldsymbol{\xi}}^2.
	\end{equation}
	Taking $(\boldsymbol{\xi},\vect{w})=(\vect{c},\vect{u})$ and using \eqref{eq:flux-entropy} yields
	\[
		I_a^\ell+\frac{\tau}{m_a}\sum_K\int_K\Delta \vect{G}^\ell\cdot\nabla\psi_a\dd x
		\ge -\frac{\tau}{m_a}\sum_K\left(\tfrac12 M_\ell L_{f,K}+d_{aK}^\ell\right)\norm{\vect{u}-\vect{c}}_{2,\omega}^2
		\ge -\tau B_a^\ell V_a.
	\]
	Substitution into \eqref{eq:patch-gap-decomposition} proves \eqref{eq:patch-gap-estimate}. By \Cref{thm:patch-admissibility}, \eqref{eq:cfl-state} ensures admissibility~\eqref{eq:patch-feasibility-admissibility}. The entropy inequality~\eqref{eq:patch-feasibility-entropy-budget} then follows from \eqref{eq:cfl-entropy} and $J_a^\ell\ge\tfrac12\mu_\ell V_a$.
\end{proof}

\subsection{Entropy flux construction and predictor estimates}\label{subsec:predictor-bounds}

For a fixed entropy pair, we suppress the index $\ell$ in $\vect{q}$, $\vect{v}$ and $\vect{R}$. A natural way to satisfy \eqref{eq:flux-entropy} is to set $\Delta \vect{G}^\ell=0$. However, the resulting flux $\vect{Q}_{K,\tau}^\ell=\vect{q}(\vect{u})+\vect{v}(\vect{c})\Delta F$ depends on the patch average $\vect{c}$. Replacing $\vect{v}(\vect{c})$ by $\vect{v}(\vect{u})$ gives a cell-local flux with $\Delta \vect{G}^\ell=[\vect{v}(\vect{u})-\vect{v}(\vect{c})]\Delta F$. By \eqref{eq:flux-state} and Cauchy--Schwarz, \eqref{eq:flux-entropy} still holds with $d_{aK}^\ell=M_\ell d_{aK}^F$. To achieve higher-order accuracy, recall that $\vect{q}(\vect{W})=\vect{q}(\vect{u})+\vect{v}(\vect{u})[f(\vect{W})-f(\vect{u})]+\vect{R}_{\vect{u}}(\vect{W})$. Thus $\vect{q}(\vect{u})+\vect{v}(\vect{u})\Delta F$ omits the time average of the relative entropy flux $\vect{R}_{\vect{u}}(\vect{W})$, which is generally of order $\tau^2$ for smooth solutions. We approximate this missing term by time quadrature.

At each volume or face point $\vect{x}$ of $K$ and each node $s_i$ of a positive normalized time quadrature rule $\op{T}_h$, take $\vect{W}_i=\vect{P}_K(\vect{x},s_i)$ if it belongs to $\mathcal D$. Otherwise, choose $\vect{W}_i\in\mathcal D$ with $\abs{\vect{W}_i-\vect{u}}\le \abs{\vect{P}_K(\vect{x},s_i)-\vect{u}}$, for example, the last admissible point on the segment from $\vect{u}$ to $\vect{P}_K(\vect{x},s_i)$. Define
\begin{equation}\label{eq:entropy-quadrature}
	\boldsymbol{\mathcal M}_{\vect{u}}
	\coloneqq \op{T}_h \vect{R}_{\vect{u}}(\vect{W})
	=\sum_i\omega_i \vect{R}_{\vect{u}}(\vect{W}_i),\quad
	\omega_i>0,\quad\sum_i\omega_i=1.
\end{equation}
The completed entropy volume flux is then
\begin{equation}\label{eq:target}
	\vect{Q}_{K,\tau}^\ell
	\coloneqq \vect{q}(\vect{u})+\vect{v}(\vect{u})\Delta F
	+\boldsymbol{\mathcal M}_{\vect{u}}
	=\op{T}_h \vect{q}(\vect{W})+\vect{v}(\vect{u})
	\left[F_{K,\tau}-\op{T}_h f(\vect{W})\right].
\end{equation}
By \eqref{eq:delta-G}, $\Delta\vect{G}^\ell =[\vect{v}(\vect{u})-\vect{v}(\vect{c})]\Delta F +\boldsymbol{\mathcal M}_{\vect{u}}$. The correction preserves the quadratic structure since $\abs{\boldsymbol{\mathcal M}_{\vect{u}}}\le C\sum_i\omega_i\abs{\vect{W}_i-\vect{u}}^2$ by \eqref{eq:relative-flux-bound}.

At a face point, evaluate the predictor and the old state separately on each side. Use the outward normal $\vect{n}=\vect{n}_{K,e}$ for both traces. For $\sigma\in\{-,+\}$, let $\vect{u}^\sigma$ denote the old trace, and let $\vect{F}_{\vect{n}}^\sigma$ and $Q_{\vect{n}}^\sigma$ denote the normal components of the completed volume fluxes~\eqref{eq:dg} and~\eqref{eq:target} evaluated from that cell at the face point. Write $q_{\vect{n}}=\vect{q}\cdot\vect{n}$. Use the same conservative flux in the two contributions
\begin{equation}\label{eq:target-face}
	\begin{aligned}
		&G_{\vect{n}}^\sigma \coloneqq \op{T}_h q_{\vect{n}}(\vect{W}^\sigma)+\vect{v}(\vect{u}^\sigma)\left[\widehat{\vect{F}}_{K,e,\tau}-\op{T}_h \vect{f}_{\vect{n}}(\vect{W}^\sigma)\right]
		= Q_{\vect{n}}^\sigma+\vect{v}(\vect{u}^\sigma)(\widehat{\vect{F}}_{K,e,\tau}-\vect{F}_{\vect{n}}^\sigma),\\
		&\widehat Q_{K,e,\tau}^\ell \coloneqq \tfrac12(G_{\vect{n}}^-+G_{\vect{n}}^+).
	\end{aligned}
\end{equation}
The face flux~\eqref{eq:target-face} is conservative and consistent and cancels in the patch identities~\eqref{eq:patch}. The positive weights in \eqref{eq:entropy-quadrature} are independent of the possibly negative RK weights $b_i$. One choice is the $p$-point left Gauss--Radau rule~\cite[Section~3.5]{10.48550/arXiv.2610.30535}.

Write $r=\norm{\vect{u}-\vect{c}}_{2,\omega}$ and $d_F=d_{aK}^F$. For all three methods, we establish
\begin{equation}\label{eq:predictor-increments}
	\norm{\Delta F}_{2,\omega}\le d_F r,\quad
	\max_i\norm{\vect{P}_K(s_i)-\vect{u}}_{2,\omega}\le d_P r.
\end{equation}
Choose $E_{aK}$ such that $\norm{w}_{L^\infty(K)}\le E_{aK}\norm{w}_{2,\omega}$ for all $w\in \mathbb{V}_K$. Assume that $f$ is defined and continuously differentiable on a convex set containing $\mathcal D$ and all states used in the conservative flux evaluations. Let $L_K$ bound $\norm{Df}$ on this set.

\begin{theorem}[Patch feasibility for cRKDG, ADER-DG and LWDG]\label{thm:scheme-patch}
	Use the patch identities~\eqref{eq:patch} and the entropy fluxes~\eqref{eq:entropy-quadrature}--\eqref{eq:target-face}. Suppose the old states lie in the compact convex set $\mathcal D$ and $0\prec \mu_\ell I\preceq D^2\eta_\ell\preceq M_\ell I$ there. Use local operators that preserve constants, with nonsingular mass matrices and the compatible quadrature of \Cref{rem:quadrature} or exact integration. For each active pair, choose $d_F,d_P$ by the applicable prescription below.
	\begin{enumerate}
		\item \emph{cRKDG.} Use a fixed explicit tableau with $\sum_i b_i=1$ and the continuous extension in Appendix~\ref{app:rk-reconstruction}. Let $\norm{\op{D}_K}$ be the operator norm from continuous fluxes with the supremum norm to $\norm{\cdot}_{2,\omega}$. Set $z=\tau L_K E_{aK}\norm{\op{D}_K}$ and $S_i=1+z\sum_{j<i}\abs{a_{ij}}S_j$. Take $d_F=L_K\sum_i\abs{b_i}(S_i-1)$, $d_P=z\max_m\sum_i\abs{\beta_i(s_m)}S_i.$
		\item \emph{ADER-DG.} Start from $\vect{Y}^{(0)}(s)=\vect{u}$ and perform $J$ Picard iterations in a fixed space--time polynomial space with a nonsingular local predictor matrix. Write one update as $\vect{Y}^{(j+1)}=\vect{u}+\tau\op{B}_K f(\vect{Y}^{(j)})$, where $\op{B}_K$ incorporates the local space--time discretization with interior traces. Use exact or positive quadrature-based time integration for the completed volume flux. Set $\vect{P}_K=\vect{Y}^{(J)}$. Measure the input flux $F$ in the space--time supremum norm and the output by $\sup_{0\le s\le1}\norm{(\op{B}_K F)(s)}_{2,\omega}$. Take $z=\tau L_K E_{aK}\norm{\op{B}_K}$, $d_P=\sum_{j=1}^{J}z^j$, $d_F=L_K d_P.$
		\item \emph{LWDG.} Let $\vect{Y}_{K,j}$ be the interpolated CK state derivative in \Cref{tab:steps} and set $F_{K,j}(\vect{u})=\partial_t^j f(\vect{u})$ by the CK procedure. For $j\ge1$, assume that these maps are differentiable along the segment from $\vect{c}$ to $\vect{u}|_K$, with derivative norms bounded by $L^Y_{aK,j}$ and $L^F_{aK,j}$ in $\norm{\cdot}_{2,\omega}$. Take $d_P=\sum_{j=1}^{p-1}\frac{\tau^j}{j!}L^Y_{aK,j}$, $d_F=\sum_{j=1}^{p-1}\frac{\tau^j}{(j+1)!}L^F_{aK,j}.$
	\end{enumerate}
	Set $L_{f,K}=L_K$ and $d_{aK}^\ell=M_\ell(d_F+L_Kd_P^2/2)$. Then the conclusions of \Cref{thm:patch-admissibility} and \Cref{thm:patch} hold. In particular, the CFL conditions~\eqref{eq:cfl-state} and~\eqref{eq:cfl-entropy} ensure \eqref{eq:patch-feasibility}.
\end{theorem}
\begin{proof}
	We first verify \eqref{eq:predictor-increments} for each method.

	\emph{cRKDG.} Since $\op{D}_Kf(\vect{c})=0$, we have $\tau\norm{\op{D}_Kf(\vect{w})}_{2,\omega}\le\tau\norm{\op{D}_K}L_K\norm{\vect{w}-\vect{c}}_\infty\le z\norm{\vect{w}-\vect{c}}_{2,\omega}$. Induction gives $\norm{\vect{Y}_i-\vect{c}}_{2,\omega}\le S_i r$ and $\norm{\vect{Y}_i-\vect{u}}_{2,\omega}\le(S_i-1)r$. The RK weights and continuous extension then give \eqref{eq:predictor-increments}.

	\emph{ADER-DG.} Set $r_j=\sup_{0\le s\le1}\norm{\vect{Y}^{(j)}(s)-\vect{u}}_{2,\omega}$. Since $\op{B}_Kf(\vect{c})=0$, the Picard iteration gives $r_{j+1}\le z(r+r_j)$ with $r_0=0$. Hence $r_J\le d_Pr$, and time averaging gives $\norm{\Delta F}_{2,\omega}\le L_Kd_Pr$.

	\emph{LWDG.} Since all positive-order CK derivatives vanish on constant states, the mean value estimate gives $\norm{\vect{Y}_{K,j}(\vect{u})}_{2,\omega}\le L^Y_{aK,j}r$ and $\norm{F_{K,j}(\vect{u})}_{2,\omega}\le L^F_{aK,j}r$. The bounds follow from \Cref{tab:steps}.

	For all three methods, \eqref{eq:relative-flux-bound}, $\abs{\vect{W}_i-\vect{u}}\le\abs{\vect{P}_K(s_i)-\vect{u}}$, and the positive weights in \eqref{eq:entropy-quadrature} give
	\[
		\int_K\omega\abs{\boldsymbol{\mathcal M}_{\vect{u}}}\dd x
		\le\tfrac12 M_\ell L_K\sum_i\omega_i\norm{\vect{P}_K(s_i)-\vect{u}}_{2,\omega}^2
		\le\tfrac12 M_\ell L_Kd_P^2r^2.
	\]
	Combining this with the bound for $[\vect{v}(\vect{u})-\vect{v}(\vect{c})]\Delta F$ derived at the beginning of this subsection gives \eqref{eq:flux-entropy}. Since \eqref{eq:predictor-increments} also gives \eqref{eq:flux-state}, the result follows from \Cref{thm:patch}.
\end{proof}

\begin{remark}[CFL estimates]
	For cRKDG and fixed-iteration ADER-DG, standard reference-cell scaling gives $E_{aK}\norm{\op{D}_K}, E_{aK}\norm{\op{B}_K} = O(h_K^{-1})$ at fixed degree under uniform stability of the reference-cell operators. An a priori CFL estimate for \eqref{eq:cfl-entropy} follows if $\norm{Df}$ is uniformly bounded over the intermediate states. Appendix~\ref{app:es-roots} gives sharper estimates for linear transport with square entropy.
\end{remark}

\subsection{When cell averages must be corrected}\label{subsec:necessity}

Consider a cell entropy inequality of the form \eqref{eq:cellentropy} with an arbitrary conservative numerical entropy flux. If the limiter preserves the preliminary cell averages, Jensen's inequality and summation over a periodic mesh give the necessary condition~\cite{10.48550/arXiv.2610.30535}
\begin{equation}\label{eq:necessary-averages}
	\sum_K\abs{K}\eta(\bar{\vect{U}}_K^\star)\le\int_\Omega\eta(\vect{U}_h^n)\dd x.
\end{equation}
In one dimension, write $\vect{v}=D\eta$, $\Psi=\vect{v}f-q$ and $[g]=g(\vect{z})-g(\vect{w})$. For $\widehat{\vect{f}}(\vect{w},\vect{z})=\widehat{\vect{f}}(1,\vect{w},\vect{z})$, define the interface entropy production by $\mathcal P_\eta(\vect{w},\vect{z})=[\vect{v}]\widehat{\vect{f}}(\vect{w},\vect{z})-[\Psi]$.

\begin{proposition}[Failure of cell-average-preserving entropy limiting]\label{prop:necessity}
	Consider any of the three methods in \Cref{tab:steps} on the periodic unit interval with fixed $k\ge1$ and a consistent, locally Lipschitz two-point flux $\widehat{\vect{f}}$. Let the prescribed entropies be smooth and uniformly convex on $\mathcal D$. Suppose that for one of them, $\eta$, either $\mathcal P_\eta>0$ at some pair of interior states or $\widehat{\vect{f}}$ is entropy conservative ($\mathcal P_\eta\equiv0$) and $f$ is nonconstant on $\mathcal D$. Then there exist $h_0,\nu_0>0$ and piecewise constant DG data on uniform meshes such that the following hold whenever $h<h_0$ and $0<\tau/h\le\nu_0$.
	\begin{enumerate}[label=(\roman*),nosep]
		\item $\vect{U}_h^\star$ is admissible, but \eqref{eq:necessary-averages} fails for $\eta$. Hence no limiter preserving the preliminary cell averages can enforce the cell entropy inequality for $\eta$ with any conservative numerical entropy flux.
		\item Every patch satisfies \eqref{eq:patch-feasibility} for all prescribed entropies.
	\end{enumerate}
\end{proposition}
\begin{proof}
	Choose $\vect{U}_L,\vect{U}_R\in\operatorname{int}\mathcal D$ with $\mathcal P_\eta(\vect{U}_L,\vect{U}_R)>0$ in the first case and $f(\vect{U}_L)\ne f(\vect{U}_R)$ in the second. For $h=1/N$, set $\vect{U}_h^n|_{K_j}=\vect{U}_j=\vect{U}_R+(j+\tfrac12)h(\vect{U}_L-\vect{U}_R)$ on $K_j=(jh,(j+1)h)$, $0\le j<N$, with indices taken modulo $N$. Since the local predictors preserve constants, $\bar{\vect{U}}_{K_j}^\star=\vect{U}_j-\nu(\vect{F}_j-\vect{F}_{j-1})$, where $\nu=\tau/h$ and $\vect{F}_j=\widehat{\vect{f}}(\vect{U}_j,\vect{U}_{j+1})$. Reference-cell scaling in \eqref{eq:dg} gives $\norm{\vect{U}_h^\star-\vect{U}_h^n}_\infty\le C\nu$. Since $[\vect{U}_L,\vect{U}_R]\Subset\operatorname{int}\mathcal D$, $\vect{U}_h^\star$ is admissible for small $\nu$.

	By convexity, summation by parts and periodicity,
	\begin{equation}\label{eq:counterexample}
		\frac{h\sum_j\eta(\bar{\vect{U}}_{K_j}^\star)-\int_0^1\eta(\vect{U}_h^n)\dd x}{\tau}
		\ge\sum_j(\vect{v}(\vect{U}_{j+1})-\vect{v}(\vect{U}_j))\vect{F}_j
		=\sum_j\mathcal P_\eta(\vect{U}_j,\vect{U}_{j+1}).
	\end{equation}
	By \eqref{eq:relativevolume}, \eqref{eq:relative-flux-bound}, consistency and Lipschitz continuity, $\mathcal P_\eta(\vect{w},\vect{z})=R_{\vect{w}}(\vect{z})+[\vect{v}](\widehat{\vect{f}}(\vect{w},\vect{z})-f(\vect{z}))=O(\abs{\vect{z}-\vect{w}}^2)$. Thus all interfaces except the periodic one contribute $O(h)$ in total. In the first case the sum tends to $\mathcal P_\eta(\vect{U}_L,\vect{U}_R)>0$. In the second case, the sum vanishes, but $\vect{F}_0-\vect{F}_{N-2}\to f(\vect{U}_R)-f(\vect{U}_L)\ne0$. Hence at least one cell average changes, making the inequality in \eqref{eq:counterexample} strict and its left-hand side positive. Thus \eqref{eq:necessary-averages} fails in both cases.

	The interface fluxes cancel in \eqref{eq:patch}. For cellwise constant data, $\Delta F=\Delta\vect{G}^\ell=0$, so we may take $d_{aK}^F=d_{aK}^\ell=0$. Hence $A_a,B_a^\ell=O(h^{-1})$. Since the old patch averages lie in $[\vect{U}_L,\vect{U}_R]$, \eqref{eq:cfl-state} and \eqref{eq:cfl-entropy} hold for sufficiently small $\nu$ uniformly in $h$. The second assertion follows from \Cref{thm:patch-admissibility,thm:patch}.
\end{proof}

For example, take $u_t+u_x=0$, $\mathcal D=[0,6]$ and $\widehat f(u^-,u^+)=\tfrac34u^-+\tfrac14u^+$. For $\eta_1(u)=u^2/2$ and $\eta_2(u)=e^u$, we have $\mathcal P_{\eta_1}=-[u]^2/4$ and $\mathcal P_{\eta_2}(5,1)=4e>0$. With $(u_L,u_R)=(5,1)$ in the proof, \eqref{eq:patch} gives at the common vertex $a$ of $K_j$ and $K_{j+1}$
\[
	(\avg{u_h^\star}_a,b_a^\ell)=(\tfrac12+\nu)(u_j,\eta_\ell(u_j))+(\tfrac12-\nu)(u_{j+1},\eta_\ell(u_{j+1})).
\]
Thus \eqref{eq:patch-feasibility} holds for both entropies for $0<\nu\le1/2$, although \eqref{eq:necessary-averages} fails for $\eta_2$ on sufficiently fine meshes.

\section{Conservative limiting and cell entropy inequalities}\label{sec:limiting}

In view of \Cref{prop:necessity}, we correct the preliminary cell averages while retaining local conservation~\eqref{eq:conservation}. Let $\vect{z}_a^\star \coloneqq \avg{\vect{U}_h^\star}_a$ and $\vect{Y}_a \coloneqq (\vect{z}_a^\star,b_a^1,\ldots,b_a^L)$. Assume that \eqref{eq:patch-feasibility} holds on every patch, i.e., $\vect{Y}_a$ belongs to the convex set
\[
	\mathcal C \coloneqq \{(\vect{U},b^1,\ldots,b^L):\, \vect{U}\in\mathcal D,\, \eta_\ell(\vect{U})\le b^\ell,\, 1\le\ell\le L\}.
\]
Following \cite[Section~5]{10.48550/arXiv.2611.33574}, we redistribute the patch contributions and scale the solution about the corrected cell average. At both levels, we first enforce admissibility and then entropy stability.

\subsection{Admissibility and entropy limiting}\label{subsec:algorithm}

At both limiting stages, choose an admissibility coefficient in $[0,1]$ such that the resulting state belongs to $\mathcal D$ (see \cite{10.48550/arXiv.2611.33574}), setting the coefficient to $1$ whenever the candidate is already admissible. For a convex entropy residual $g = g(\sigma)$ on this segment, parameterized by $0\le\sigma\le1$ with $g(0)\le0$, define
\[
	\op{R}(g) \coloneqq \begin{cases}
		1, & g(1)\le0,\\[2pt]
		\displaystyle\frac{-g(0)}{g(1)-g(0)}, & g(1)>0 .
	\end{cases}
\]
Convexity gives $g(\sigma)\le (1-\sigma)g(0)+\sigma g(1)\le0$ for $0\le\sigma\le\op{R}(g)$.

\begin{enumerate}
	\item Let $\vect{Y}_{aK}^\star=(\vect{z}_{aK}^\star,b_{aK}^{1,\star},\ldots,b_{aK}^{L,\star})$.

	\emph{Limit for admissibility (Patchwise redistribution).} For each $K\in\mathcal T_a$, apply the admissibility limiter to the segment from $\vect{z}_a^\star$ to $\vect{z}_{aK}^\star$. Write $\theta_{aK}^{\rm adm}\in[0,1]$ for its coefficient, and carry the budgets along with the state:
	\[
		(\vect{z}_{aK}^{\rm adm},b_{aK}^{1,\rm adm},\ldots,b_{aK}^{L,\rm adm})
		=\vect{Y}_a+\theta_{aK}^{\rm adm}(\vect{Y}_{aK}^\star-\vect{Y}_a).
	\]

	\emph{Limit for entropy stability (Patchwise redistribution).} Define
	\[
		g_{aK}^\ell(\sigma)
		=\eta_\ell\left(\vect{z}_a^\star+\sigma(\vect{z}_{aK}^{\rm adm}-\vect{z}_a^\star)\right)
		-\left[b_a^\ell+\sigma(b_{aK}^{\ell,\rm adm}-b_a^\ell)\right],
		\quad
		\theta_{aK}^{\rm ent}=\min_\ell\op{R}(g_{aK}^\ell).
	\]
	Here $g_{aK}^\ell(1)$ is the entropy residual of the admissible candidate. Use the smallest combined coefficient for every cell of this patch:
	\begin{equation}\label{eq:blend}
		\theta_a=\min_{K\in\mathcal T_a}
		\left(\theta_{aK}^{\rm adm}\theta_{aK}^{\rm ent}\right),\quad
		\vect{Y}_{aK}=\vect{Y}_a+\theta_a(\vect{Y}_{aK}^\star-\vect{Y}_a)
		=(\vect{z}_{aK},b_{aK}^1,\ldots,b_{aK}^L).
	\end{equation}

	\item \emph{Cellwise recombination.} Form the corrected average, its entropy budgets, and the polynomial with this average:
	\begin{equation}\label{eq:cellbudget}
		(\vect{c}_K,B_K^1,\ldots,B_K^L)
		=\sum_{a\in\mathcal A_K}\frac{m_{aK}}{\abs{K}}\vect{Y}_{aK},
		\quad \vect{v}_K=\vect{U}_h^\star-\bar{\vect{U}}_K^\star+\vect{c}_K .
	\end{equation}
	Convexity gives $\vect{c}_K\in\mathcal D$ and $\eta_\ell(\vect{c}_K)\le B_K^\ell$.

	\item \emph{Cellwise scaling.}
	\emph{Limit for admissibility.} Choose the cell coefficient $\vartheta_K^{\rm adm}\in[0,1]$ by scaling about $\vect{c}_K$ so that
	\[
		\vect{v}_K^{\rm adm}(\vect{x})=\vect{c}_K+\vartheta_K^{\rm adm}(\vect{v}_K(\vect{x})-\vect{c}_K)
		\in\mathcal D \quad (\vect{x}\in\mathcal E_K).
	\]
	For exact integration, take $\mathcal E_K=\overline K$. For quadrature, include the volume nodes and required trace points (\Cref{rem:quadrature}).

	\emph{Limit for entropy stability.} With the same average $\vect{c}_K$, define
	\[
		g_K^\ell(\sigma)
		=\overline{\eta_\ell\left(\vect{c}_K+\sigma(\vect{v}_K^{\rm adm}-\vect{c}_K)\right)}_K-B_K^\ell,
		\quad \vartheta_K^{\rm ent}=\min_\ell\op{R}(g_K^\ell).
	\]
	The final polynomial is
	\begin{equation}\label{eq:strong}
		\begin{aligned}
			\vect{U}_h^{n+1}|_K
			&=\vect{c}_K+\vartheta_K^{\rm ent}(\vect{v}_K^{\rm adm}-\vect{c}_K)
			=\vect{c}_K+\vartheta_K(\vect{v}_K-\vect{c}_K),\quad
			\vartheta_K =\vartheta_K^{\rm adm}\vartheta_K^{\rm ent}.
		\end{aligned}
	\end{equation}
\end{enumerate}

Patch feasibility gives $g_{aK}^\ell(0)\le0$. Since $\vect{Y}_{aK}\in\mathcal C$, convexity and \eqref{eq:cellbudget} give $g_K^\ell(0)\le0$. Using a common coefficient in \eqref{eq:blend} also preserves the patch moments,
\begin{equation}\label{eq:transfer}
	\sum_{K\in\mathcal T_a}m_{aK}(\vect{Y}_{aK}-\vect{Y}_{aK}^\star)=0,
\end{equation}
since $\vect{Y}_a$ is the weighted average of the raw contributions.

\begin{remark}\label{rem:zero-degree}
	For $k_K=0$, use the auxiliary first-degree space of \cite[Remark~5.2]{10.48550/arXiv.2611.33574} with the original face fluxes and constant volume fluxes $f(\bar{\vect{U}}_K^n)$ and $\vect{q}_\ell(\bar{\vect{U}}_K^n)$. The corrected average $\vect{c}_K$ is the final constant on $K$, since $\eta_\ell(\vect{c}_K)\le B_K^\ell$ by \eqref{eq:cellbudget}.
\end{remark}

\subsection{Corrected numerical fluxes and cell entropy inequalities}\label{subsec:flux-recovery}

To establish \eqref{eq:cell-equations}, we represent the redistribution $\boldsymbol{\delta}_{aK}=m_{aK}(\vect{Y}_{aK}-\vect{Y}_{aK}^\star)$ as flux corrections across shared faces~\cite{10.1016/j.compfluid.2017.06.018}. These corrections are nonunique and need not be computed in the limiting procedure.

\begin{figure}[htb!]
	\centering
	\begin{tikzpicture}[font=\small,>=stealth,scale=0.9]
		\begin{scope}
			\draw[fill=black!4] (-1.55,-1.55) rectangle (1.55,1.55);
			\draw (-1.55,-1.55)--(1.55,1.55) (1.55,-1.55)--(0,0);
			\draw[dashed] (0,0)--(-1.55,1.55);
			\fill (0,0) circle (1.5pt) node[below=2pt] {$a$};
			\foreach \i/\angle in {1/90,2/0,3/-90,4/180}
				\node at (\angle:1.17) {$K_{\i}$};
			\foreach \i/\angle in {1/45,2/-45,3/-135}{
				\draw[->,very thick] ({\angle+20}:1.36) arc ({\angle+20}:{\angle-20}:1.36);
				\node[fill=black!4,inner sep=1pt] at (\angle:0.77) {$e_{\i}$};
			}
			\node[fill=black!4,inner sep=1pt] at (135:0.99) {$0$};
		\end{scope}
		\begin{scope}[xshift=6cm]
			\coordinate (A) at (-1.4,0);
			\coordinate (B) at (1.4,0);
			\coordinate (U) at (0,1.55);
			\coordinate (V) at (0,-1.55);
			\draw[fill=black!4] (A)--(U)--(B)--(V)--cycle;
			\draw[very thick] (A)--(B);
			\fill (A) circle (1.5pt) node[left] {$a$};
			\fill (B) circle (1.5pt) node[right] {$b$};
			\node[above] at (0,0) {$e$};
			\node at (0,-.83) {$K$};
			\node at (0,.83) {$K'$};
			\draw[->,very thick] (-.72,-.49)--(-.72,.49) node[above left] {$\boldsymbol{\Phi}_{a,K,e}$};
			\draw[->,very thick] (.72,-.49)--(.72,.49) node[above right] {$\boldsymbol{\Phi}_{b,K,e}$};
		\end{scope}
	\end{tikzpicture}
	\caption{Flux corrections around a vertex (left) and contributions from the two endpoint patches of a shared edge (right). The dashed edge carries zero correction from the displayed patch.}
	\label{fig:patch-transfers}
\end{figure}
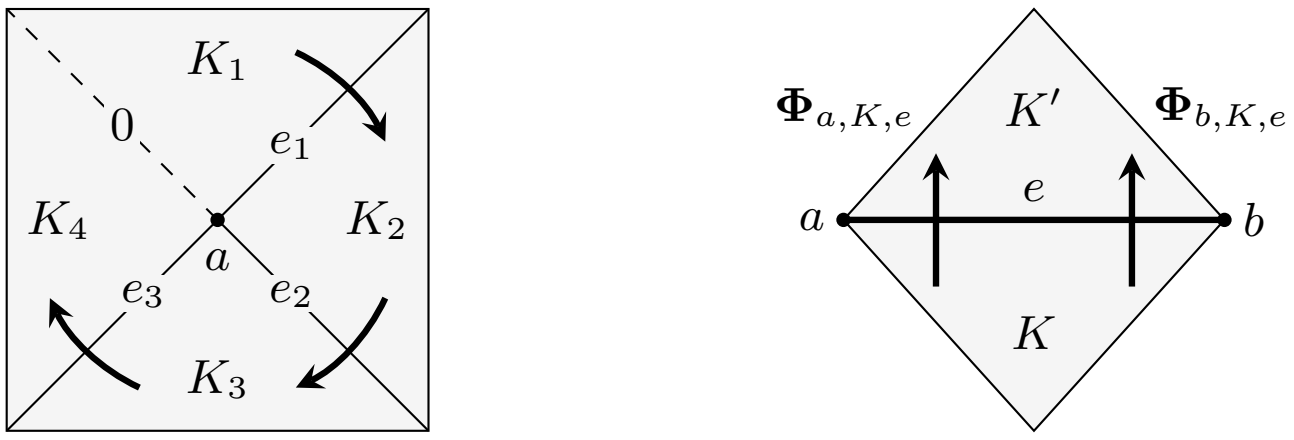

Let $N_a \coloneqq \#\mathcal T_a$. Number the cells $K_1,\ldots,K_{N_a}$ consecutively around $a$ and let $e_i$ be the face shared by $K_i$ and $K_{i+1}$ (\Cref{fig:patch-transfers}). In one dimension, $N_a=2$ and $e_1=\{a\}$. Define
\begin{equation}\label{eq:patch-face-correction}
	\boldsymbol{\Phi}_{a,K_i,e_i}=-\frac{1}{\tau}\sum_{j=1}^i\boldsymbol{\delta}_{aK_j},
	\quad
	\boldsymbol{\Phi}_{a,K_{i+1},e_i}=-\boldsymbol{\Phi}_{a,K_i,e_i},
	\quad 1\le i<N_a.
\end{equation}
All other corrections from this patch vanish. Subtracting consecutive partial sums gives $\sum_{e\subset\partial K_i}\boldsymbol{\Phi}_{a,K_i,e}=-\boldsymbol{\delta}_{aK_i}/\tau$, with the last cell following from \eqref{eq:transfer}.

Adding the corrections from the vertices of $e$ gives the corrected integrated fluxes out of $K$ through $e$,
\begin{equation}\label{eq:corrected-flux}
	\left(\boldsymbol{\mathfrak F}_{K,e},\mathfrak Q_{K,e}^1,\ldots,\mathfrak Q_{K,e}^L\right)
	=\int_e \left(\widehat{\vect{F}}_{K,e,\tau},\widehat Q_{K,e,\tau}^1,\ldots,\widehat Q_{K,e,\tau}^L\right)\dd S+\sum_{a\in e}\boldsymbol{\Phi}_{a,K,e}.
\end{equation}
The corrected flux is local to the vertex patches adjacent to $e$ and satisfies the uniform consistency estimate in \Cref{prop:flux-consistency} under the assumptions of Appendix~\ref{app:lw-proof}.

\begin{theorem}[Conservation and fully discrete cell entropy inequalities]\label{thm:cell}
	Suppose that \eqref{eq:dg} and \eqref{eq:share} use conservative numerical fluxes and that $\vect{Y}_a\in\mathcal C$ for every vertex. Then the limited solution~\eqref{eq:strong} belongs to $\mathcal D$ on the chosen enforcement set and satisfies, with the corrected fluxes~\eqref{eq:corrected-flux},
	\begin{subequations}\label{eq:cell-equations}
		\begin{align}
			\int_K \vect{U}_h^{n+1}\dd x - \int_K \vect{U}_h^n\dd x + \tau\sum_{e\subset\partial K}\boldsymbol{\mathfrak F}_{K,e}&=0, \label{eq:conservation}\\
			\int_K\eta_\ell(\vect{U}_h^{n+1})\dd x-\int_K\eta_\ell(\vect{U}_h^n)\dd x + \tau\sum_{e\subset\partial K}\mathfrak Q_{K,e}^\ell&\leq0, \quad 1\leq\ell\leq L. \label{eq:cellentropy}
		\end{align}
	\end{subequations}
	Each flux has opposite signs in its two adjacent cells. Under the hypotheses of \Cref{thm:patch}, the CFL conditions~\eqref{eq:cfl-state} and~\eqref{eq:cfl-entropy} on every patch ensure $\vect{Y}_a\in\mathcal C$ for every vertex. On a periodic mesh, the total conserved state is preserved and each total discrete entropy is nonincreasing.
\end{theorem}
\begin{proof}
	Summing \eqref{eq:share} over the vertices of $K$ and using $\sum_a\psi_a\equiv1$ recovers the preliminary cell average and entropy budgets. By \eqref{eq:cellbudget}, redistribution changes these integrated quantities by $\sum_a\boldsymbol{\delta}_{aK}$. Since $\tau\sum_{e\subset\partial K}\boldsymbol{\Phi}_{a,K,e}=-\boldsymbol{\delta}_{aK}$ by \eqref{eq:patch-face-correction} and \eqref{eq:transfer}, these changes are accounted for by \eqref{eq:corrected-flux}. The final scaling preserves $\vect{c}_K$, maintains admissibility and gives $\int_K\eta_\ell(\vect{U}_h^{n+1})\dd x\le\abs{K}B_K^\ell$, proving \eqref{eq:cell-equations}. The global statements follow by cancellation of shared face fluxes.
\end{proof}

\begin{remark}[Spatial quadrature]\label{rem:quadrature}
	The preceding results extend to spatial quadrature under the compatibility conditions in \cite[Assumption~6.1]{10.48550/arXiv.2611.33574}, with all spatial integrals interpreted in the quadrature sense. Positive volume weights preserve Jensen's inequality, while common face rules ensure flux cancellation even with signed face weights. To retain the $O(h_K^{-1})$ scaling of $\lambda_{aK}$ and $\Lambda_{aK}$ in \Cref{subsec:cfl}, we require the volume rule $\op{I}_K$ to satisfy $\op{I}_K(w\abs{\phi}^2)\simeq\int_K w\abs{\phi}^2\dd x$ uniformly in $h_K$ for $\phi\in\mathbb V_K$ and $w\in\{\psi_a,\abs{\nabla\psi_a}\}$. By scaling and norm equivalence, fixed positive rules with unisolvent interior nodes satisfy this requirement. See \Cref{cor:space-quadrature} for additional accuracy requirements.
\end{remark}

The following Lax--Wendroff theorem states that the strong $L^1$ limits of the approximations satisfying \Cref{thm:cell} will also be weak solutions satisfying the associated entropy inequalities. Its proof is given in Appendix~\ref{app:lw-proof}.

\begin{theorem}[Lax--Wendroff theorem for PACL]\label{thm:entropy-limit}
	On a periodic domain $\Omega$, consider the limited DG solutions with the volume and face entropy fluxes~\eqref{eq:target} and~\eqref{eq:target-face} for a fixed finite family of $C^2$ uniformly convex entropies on $\mathcal D$. Assume that all weighted patch averages are feasible and that the old DG states lie throughout their cells in a fixed compact convex set $\mathcal D_0\Subset\operatorname{int}\mathcal D$. Let $h=\max_K\diam K\to0$ with CFL condition $0<\tau_n\Lambda_{aK}\le C$ under the mesh, quadrature and flux assumptions stated at the start of Appendix~\ref{app:lw-proof}. Set $\vect{U}_h(\cdot,t)=\vect{U}_h^n$ for $t\in[t^n,t^{n+1})$. If $\vect{U}_h\to \vect{U}$ in $L^1(\Omega\times(0,T))$ and $\vect{U}_h^0\to \vect{U}_0$ in $L^1(\Omega)$, then $\vect{U}$ is a weak solution with initial data $\vect{U}_0$ satisfying all prescribed entropy inequalities.
\end{theorem}

\begin{remark}[Other boundary conditions]
	Extensions to physical boundaries, such as Dirichlet, outflow, symmetry, and slip-wall, as in \cite[Appendix~B]{10.48550/arXiv.2611.33574} require additional boundary entropy estimates and are left for future work.
\end{remark}

\subsection{Examples of uniformly convex entropies}\label{sec:models}

\subsubsection{Scalar conservation laws}

For scalar conservation laws, any convex function $\eta$ is an entropy, with an associated entropy flux $\vect{q}$ satisfying $q_j'=\eta'f_j'$, $j=1,\ldots,d$. Examples satisfying the Hessian bounds on bounded intervals include $u^2/2$ and $\sqrt{(u-\kappa)^2+\epsilon^2}$ for fixed $\epsilon>0$. The latter loses uniform convexity as $\epsilon\to0$.

\begin{remark}[Kru\v{z}kov entropies]
	For the Kru\v{z}kov entropies $\eta_\kappa(u)=|u-\kappa|$, the monotonicity of the patch update established in the proof of \cite[Theorem~3.6]{10.48550/arXiv.2611.33574} allows a similar argument to that of Crandall and Majda~\cite{10.1090/S0025-5718-1980-0551288-3} to derive a patchwise weak entropy inequality with a different entropy flux under a sufficiently small CFL number. However, the Jensen gap vanishes whenever all values on a patch lie on the same side of $\kappa$, precluding the accuracy argument in \Cref{thm:accuracy}. We thus restrict our analysis to smooth uniformly convex entropies.
\end{remark}

\subsubsection{The compressible Euler equations}\label{subsec:euler}

Let $\vect U = (\rho,\vect m,E)^T$, $\vect v=\vect m/\rho$, $p=(\gamma-1)(E-\abs{\vect m}^2/(2\rho))$ with $\gamma>1$, and $s^{\mathrm{ent}}=\log(p/\rho^\gamma)$. On the convex physical set $\GE=\{\vect U:\rho>0,\,p>0\}$, we consider Harten's entropy pairs~\cite{10.1016/0021-99918390118-3}:
\begin{equation}\label{eq:euler-entropies}
	\eta_g(\vect{U})=-\rho g(s^{\mathrm{ent}}),\quad
	\vect{q}_g(\vect{U})=\eta_g(\vect{U})\vect{v} .
\end{equation}
Two choices are $g_1(s^{\mathrm{ent}})=s^{\mathrm{ent}}$ and $g_2(s^{\mathrm{ent}})=1-\exp(-\beta s^{\mathrm{ent}})$, $\beta>0$.

Along an affine line in the conservative variables, write $a=\dot\rho/\rho$ and $b=\dot p/p$. Differentiating \eqref{eq:euler-entropies} twice gives
\begin{equation}\label{eq:euler-hessian}
	\frac{\ddot\eta_g}{\rho}
	=g'(s^{\mathrm{ent}})\left[(b-a)^2+(\gamma-1)a^2+
	\frac{(\gamma-1)\rho}{p}\abs{\dot{\vect{v}}}^2\right]
	-g''(s^{\mathrm{ent}})(b-\gamma a)^2 .
\end{equation}
Thus $g'>0$ and $g''\le0$ imply $D_{\vect{U}}^2\eta_g\succ0$ on $\GE$. Both choices satisfy these conditions and are uniformly convex on compact convex subsets of $\GE$.

\section{Accuracy of a single limiting step}\label{sec:accuracy}

For smooth solutions, one PACL limiting step preserves the local approximation order. The main difficulty in the analysis is to overcome the degeneracy of the Jensen gap in \eqref{eq:est-theta} near smooth extrema. Fix a cell $K$ and let $h=\diam K$, $0<\tau\le Ch$. Let $\omega_K^+$ consist of $\omega_K$ and its face neighbors. Assume all cells in $\omega_K^+$ have degree $k\ge1$ and diameters comparable to $h$. Write $I_n=[t^n,t^{n+1}]$, $\vect{U}^n=\vect{U}(\cdot,t^n)$, $\vect{U}^+=\vect{U}(\cdot,t^{n+1})$, and $\op{T}g=\tau^{-1}\int_{I_n}g(t)\dd t$. Assume $\vect{U}$ is smooth on $\omega_K^+\times I_n$ with range in a fixed compact subset of $\operatorname{int}\mathcal D$, near which $0\prec\mu I\preceq D^2\eta_\ell\preceq MI$ for all $\ell$. Set $\varepsilon\coloneqq \norm{\vect{U}_h^n-\vect{U}^n}_{L^\infty(\omega_K^+)}+h^{k+1}$ and assume $\varepsilon\to0$ as $h\to0$.

\subsection{Accuracy of the completed conservative fluxes}\label{subsec:raw-order}

Assume $f$ is smooth near the range of $\vect{U}$ and the numerical flux is consistent, conservative and locally Lipschitz. The estimates in this and the next subsection apply to every cell in a patch incident to $K$.

\begin{proposition}\label{prop:raw-order}
	Use \eqref{eq:dg} with the fluxes in \Cref{tab:steps} and \eqref{eq:face-evaluations}, with $p\ge k+1$. For cRKDG, use an explicit RK method of order $p$. For ADER-DG, use the local weak predictor~\cite{10.1007/s42967-023-00290-w} in $\Pk^{p-1}([0,1])\otimes \mathbb{V}_K$ with $p-1$ Picard updates starting from $\vect{U}_h^n|_K$.

	Use exact integration or fixed positive quadrature rules. In space, assume \Cref{rem:quadrature} and exactness through degree $2k$ on intervals, triangles and edges and through degree $2k+1$ in each reference coordinate on quadrilaterals. In time, require exactness through degree $2p-2$ for the ADER-DG predictor and $p-1$ for the ADER-DG conservative fluxes and the LWDG conservative face fluxes. For sufficiently small $h$,
	\begin{equation}\label{eq:raw-order}
		\norm{F_{K,\tau}-\op{T}f(\vect{U})}_{L^\infty(K)}
		+\max_{e\subset\partial K}
		\norm{\widehat{\vect{F}}_{K,e,\tau}-\op{T}\vect{f}_{\vect{n}}(\vect{U})}_{L^\infty(e)}
		+\norm{\vect{U}_h^\star-\vect{U}^+}_{L^\infty(K)}
		\le C\varepsilon .
	\end{equation}
\end{proposition}
\begin{proof}
	The stated spatial quadrature rules integrate the DG moments of degree-$k$ Taylor polynomials exactly. Indeed, on bilinear cells these polynomials pull back into $\Qk^k$, and the Jacobian determinant and cofactor entries are affine. Edge maps are affine. The normalized mass matrix has a uniformly bounded inverse, and a flux error of size $O(\varepsilon)$ contributes $O((\tau/h)\varepsilon)$ to the update, both in the volume and on the faces.

	\emph{cRKDG.} Let $\vect{y}_i$ be the smooth RK stages for $\vect{U}_t=\op{G}(\vect{U})\coloneqq-\nabla\cdot f(\vect{U})$ starting from $\vect{U}^n$. Applying the preceding estimate to the Taylor approximation of each $f(\vect{y}_j)$ gives
	\[
		\norm{\vect{Y}_i-\vect{y}_i}_\infty
		\le C\varepsilon+C\frac{\tau}{h}\sum_{j<i}\norm{\vect{Y}_j-\vect{y}_j}_\infty
		\le C\varepsilon
	\]
	by induction. Applying the order-$p$ RK method to $\vect{U}'=\op{G}(\vect{U})$, $Z'=f(\vect{U})$ and dividing the local error in $Z$ by $\tau$ gives $\sum_i b_i f(\vect{y}_i)=\op{T}f(\vect{U})+O(\tau^p)$. The stage estimate gives the volume flux estimate. Since the smooth stages have common traces, consistency and Lipschitz continuity give the same estimate on each face.

	\emph{ADER-DG.} For exact spatial differentiation and initial data $\vect{U}^n$, each Picard update gains one order in time~\cite{10.1007/s10915-020-01397-5}. Indeed, if the iterate agrees with $\vect{U}$ through order $j$ in $\tau$, the next update reproduces the time Taylor polynomial through order $j+1$ for $0\le j\le p-2$. The flux coefficients through order $j$ have degree at most $j$ in $s$, so their products with time test functions are integrated exactly. Denote the smooth iterates by $\vect{y}^{(j)}$ and set $e_j=\norm{\vect{Y}^{(j)}-\vect{y}^{(j)}}_{L^\infty(K\times[0,1])}$. The spatial estimate and the bounded inverse of the reference time matrix give $e_{j+1}\le C\varepsilon+C(\tau/h)e_j$ with $e_0\le C\varepsilon$. Thus $\norm{\vect{P}_K-\vect{U}}_\infty\le e_{p-1}+C\tau^p\le C\varepsilon$ for fixed $p$.

	\emph{LWDG.} For $j\ge1$, the $j$th CK derivative of the state or flux is a sum of terms $g(\vect{U})\prod_{\ell=1}^m\partial^{\alpha_\ell}U_{i_\ell}$ with $g$ smooth, $r_\ell=\abs{\alpha_\ell}\ge1$ and $\sum_\ell r_\ell=j$. For $r=\abs{\alpha}\le p-1$, Taylor approximation and an inverse estimate give $h^r\norm{\partial^\alpha(\vect{U}_h^n-\vect{U}^n)}_\infty\le C\varepsilon$. Thus each term multiplied by $\tau^j$ has error $O(\varepsilon)$ since $\tau\le Ch$. The time remainder is $O(\tau^p)$. Bounded spatial interpolation of the CK state preserves this accuracy by comparison with a degree-$k$ Taylor polynomial of $\vect{U}$.

	For ADER-DG and LWDG, the time rule contributes $O(\tau^p)$ on smooth fluxes. Lipschitz continuity gives the face estimate. For all three methods, subtracting the weak formulation of the exact solution from \eqref{eq:dg} gives $O(\varepsilon)$ errors in the normalized moments since $\tau^p = O(\varepsilon)$. Mass matrix inversion and comparison with the Taylor polynomial of $\vect{U}^+$ give \eqref{eq:raw-order}.
\end{proof}

\subsection{Accuracy of the relative entropy fluxes}\label{subsec:relative-accuracy}

Fix any $\vect{z}$ in the range of $\vect{U}$ on $\omega_K^+ \times I_n$ and set $A=\sup_{(\vect{x},t)\in\omega_K^+ \times I_n}\abs{\vect{U}(\vect{x},t)-\vect{z}}$. For a fixed smooth entropy pair, we suppress the index $\ell$ in $\vect{q}$, $\vect{v}$ and $\vect{R}$.

\begin{lemma}\label{lem:relative-flux-accuracy}
	Under the hypotheses of \Cref{prop:raw-order}, take $\op{T}_h$ exact through degree $2p-2$. For cRKDG, assume an $O(\varepsilon)$ predictor error at the time quadrature points (Appendix~\ref{app:rk-reconstruction}). The volume fluxes $(\vect{Q},F)=(\vect{Q}_{K,\tau}^\ell,F_{K,\tau})$ satisfy
	\begin{equation}\label{eq:relative-flux-accuracy}
		\vect{E}\coloneqq \vect{Q}-\op{T}\vect{q}(\vect{U})-\vect{v}(\vect{z})[F-\op{T}f(\vect{U})],\quad
		\abs{\vect{E}}\le C\varepsilon(A+\varepsilon).
	\end{equation}
	On each face, the bound holds with $(\vect{Q},F,\vect{q},f)$ replaced by $(\widehat Q_{K,e,\tau}^\ell,\widehat{\vect{F}}_{K,e,\tau},q_{\vect{n}},\vect{f}_{\vect{n}})$.
\end{lemma}
\begin{proof}
	Using \eqref{eq:target} and \eqref{eq:relativevolume}, and noting that $\vect{q}(\vect{z})-\vect{v}(\vect{z})f(\vect{z})$ is constant,
	\[
		\begin{aligned}
			\vect{E}&=\op{T}_h[\vect{q}(\vect{W})-\vect{v}(\vect{z})f(\vect{W})]-\op{T}[\vect{q}(\vect{U})-\vect{v}(\vect{z})f(\vect{U})]
			+[\vect{v}(\vect{u})-\vect{v}(\vect{z})][F-\op{T}_hf(\vect{W})]\\
			&=\op{T}_h\vect{R}_{\vect{z}}(\vect{W})-\op{T}\vect{R}_{\vect{z}}(\vect{U})+[\vect{v}(\vect{u})-\vect{v}(\vect{z})][F-\op{T}_hf(\vect{W})]\\
			&=\underbrace{\op{T}_h[\vect{R}_{\vect{z}}(\vect{W})-\vect{R}_{\vect{z}}(\vect{U})]}_{\vect{E}_1}
			+\underbrace{(\op{T}_h-\op{T})\vect{R}_{\vect{z}}(\vect{U})}_{\vect{E}_2}
			+\underbrace{[\vect{v}(\vect{u})-\vect{v}(\vect{z})][F-\op{T}_hf(\vect{W})]}_{\vect{E}_3}.
		\end{aligned}
	\]

	\emph{Predictor error $\vect{E}_1$.} For small $h$, $\vect{W}_i=\vect{U}(t^n+s_i\tau)+O(\varepsilon)$ by assumption for cRKDG and by the proof of \Cref{prop:raw-order} otherwise. For $\vect{w}$ between these states, $\abs{\vect{w}-\vect{z}}\le A+C\varepsilon$. Entropy compatibility gives $D\vect{R}_{\vect{z}}(\vect{w})=[\vect{v}(\vect{w})-\vect{v}(\vect{z})]Df(\vect{w})=O(A+\varepsilon)$. The mean value theorem gives $\abs{\vect{E}_1}\le C\varepsilon(A+\varepsilon)$.

	\emph{Quadrature error $\vect{E}_2$.} Write $\vect{R}_{\vect{z}}(\vect{U})=B\vect{X}$ with $\vect{X}=\vect{U}-\vect{z}$ and $B=\int_0^1 D\vect{R}_{\vect{z}}(\vect{z}+r\vect{X})\dd r$. Both factors are $O(A)$ since $D\vect{R}_{\vect{z}}(\vect{z})=0$. Their degree-$(p-1)$ Taylor polynomials in time have errors $O(\tau^p)$. Since $\op{T}_h$ integrates their product of degree at most $2p-2$ exactly, $\abs{\vect{E}_2}\le C\tau^p(A+\tau^p)\le C\varepsilon(A+\varepsilon)$.

	\emph{Flux correction $\vect{E}_3$.} The predictor and quadrature estimates give $\op{T}_hf(\vect{W})=\op{T}f(\vect{U})+O(\varepsilon)$, so $F-\op{T}_hf(\vect{W})=O(\varepsilon)$ by \eqref{eq:raw-order}. Since $\vect{v}(\vect{u})-\vect{v}(\vect{z})=O(A+\varepsilon)$ by the old-state bound, $\abs{\vect{E}_3}\le C\varepsilon(A+\varepsilon)$. On a face, apply the same argument to each $G_{\vect{n}}^\sigma$ in \eqref{eq:target-face} with the common flux $\widehat{\vect{F}}_{K,e,\tau}$ and average the two estimates.
\end{proof}

\subsection{Weighted averages and the final scaling}\label{subsec:limiter-accuracy}

Let $\vect{x}_K$ be the center of $K$ and take $\vect{z}=\vect{U}^+(\vect{x}_K)$ throughout $\omega_K^+$. Let $\vect{P}$ be the degree-$k$ Taylor polynomial of $\vect{U}^+$ about $\vect{x}_K$ and set $D=\norm{\vect{P}-\vect{z}}_{L^\infty(K)}$.

\begin{theorem}[Local accuracy after limiting]\label{thm:accuracy}
	For a fixed finite family of smooth entropies, assume the hypotheses of \Cref{lem:relative-flux-accuracy} with exact spatial integration. Suppose \eqref{eq:patch-feasibility} holds on every patch incident to $K$. For sufficiently small $h$, the coefficients in \eqref{eq:blend} and \eqref{eq:strong} yield
	\[
		\norm{\vect{U}_h^{n+1}-\vect{U}^+}_{L^\infty(K)}\le C\varepsilon.
	\]
	In particular, an $O(h^{k+1})$ approximation at $t^n$ remains $O(h^{k+1})$ accurate at $t^{n+1}$.
\end{theorem}
\begin{proof}
	\emph{Local variation.} We first show that $A\le C(D+\varepsilon)$. On each cell $L$ in $\omega_K^+$, Taylor approximation and polynomial scaling give $\norm{\vect{U}^+-\vect{P}}_{L^\infty(L)}\le C\varepsilon$ and $\norm{\vect{P}-\vect{z}}_{L^\infty(L)}\le CD$. For $1\le j\le k$, an inverse estimate for $\vect{P}-\vect{z}$ and Taylor's theorem give $h^j\norm{\nabla^j \vect{P}}_\infty\le CD$ and $h^j\norm{\nabla^j(\vect{U}^+-\vect{P})}_\infty\le C\varepsilon$ on $L$. In the CK expansion of $\partial_t^j\vect{U}$, the spatial derivative orders in each product sum to $j$. Thus $\tau^j\norm{\partial_t^j\vect{U}(\cdot,t^{n+1})}_\infty\le C(D+\varepsilon)$. Backward Taylor expansion in time gives the claim since $\tau^{k+1}=O(\varepsilon)$.

	\emph{Nearly constant data.} Fix $C_1$ sufficiently large. If $D\le C_1\varepsilon$, then $\vect{U}^+=\vect{z}+O(\varepsilon)$ on $\omega_K^+$. By \eqref{eq:raw-order}, $\vect{U}_h^\star=\vect{z}+O(\varepsilon)$ on every incident patch. Weighted averages and the convex blends in \eqref{eq:blend} preserve this bound. Thus $\vect{c}_K=\vect{z}+O(\varepsilon)$ and \eqref{eq:strong} gives the result for any $\vartheta_K\in[0,1]$.

	\emph{Entropy budgets.} Suppose $D>C_1\varepsilon$, so $A+\varepsilon\le CD$. Fix $a\in\mathcal A_K$ and $L\in\mathcal T_a$. Suppress the entropy index $\ell$ and set $\Phi_{\vect{z}}(\vect{w})=\eta(\vect{w})-\vect{v}(\vect{z})\vect{w}$. Subtract \eqref{eq:dg} tested with $\psi_a\vect{v}(\vect{z})^T$ from \eqref{eq:share-2} and test $\partial_t\Phi_{\vect{z}}(\vect{U})+\nabla\cdot\vect{R}_{\vect{z}}(\vect{U})=0$ with $\psi_a$ on $L\times I_n$. By \eqref{eq:relative-flux-accuracy},
	\begin{equation}\label{eq:relative-share-accuracy}
		\begin{aligned}
			&b_{aL}^\star-\vect{v}(\vect{z})\vect{z}_{aL}^\star
			-\avg{\Phi_{\vect{z}}(\vect{U}_h^n)}_{aL}\\
			&=\avg{\Phi_{\vect{z}}(\vect{U}^+)-\Phi_{\vect{z}}(\vect{U}^n)}_{aL}
			+\frac{\tau}{m_{aL}}\left(
			\int_L\vect{E}\cdot\nabla\psi_a\dd x
			-\sum_{e\subset\partial L}\int_e\widehat E_e\psi_a\dd S
			\right),
		\end{aligned}
	\end{equation}
	where $\widehat E_e$ denotes the face analogue of $\vect{E}$. The flux errors contribute $O(\varepsilon D)$ since $A+\varepsilon\le CD$ and $\tau/h\le C$. Moreover, $D\Phi_{\vect{z}}(\vect{w})=\vect{v}(\vect{w})-\vect{v}(\vect{z})=O(D)$ between the exact and numerical states at both time levels. Hence replacing $\vect{U}^n$ and $\vect{U}^+$ by $\vect{U}_h^n$ and $\vect{U}_h^\star$, respectively, costs $O(\varepsilon D)$ by the initial error bound and \eqref{eq:raw-order}. The linear terms cancel by \eqref{eq:share}, giving $b_{aL}^\star=\avg{\eta(\vect{U}_h^\star)}_{aL}+O(\varepsilon D)$.

	\emph{Jensen gap.} On each such $L$, $\avg{\abs{\vect{U}_h^\star-\vect{z}_{aL}^\star}^2}_{aL}^{1/2}\ge c_0D-C_0\varepsilon\ge cD$. Since $\psi_a>0$ in the interior of $L$, the weighted standard deviation is a norm modulo constants on polynomials of degree at most $k$. After scaling by $h$, norm equivalence gives the lower bound $c_0D$ for the standard deviation of $\vect{P}$, uniformly by shape regularity, comparable diameters and bounded scaled distances. Replacing $\vect{P}$ by $\vect{U}_h^\star$ costs $O(\varepsilon)$ by Taylor approximation and \eqref{eq:raw-order}. The unweighted bound on $K$ follows likewise.

	\emph{Patch redistribution.} Strong convexity gives $\avg{\eta(\vect{U}_h^\star)}_{aL}-\eta(\vect{z}_{aL}^\star)\ge cD^2$. Hence $b_{aL}^\star-\eta(\vect{z}_{aL}^\star)\ge cD^2-C\varepsilon D>0$ for $C_1$ sufficiently large, uniformly over the finite family. For small $h$, \eqref{eq:raw-order} and the interior bound ensure admissibility of $\vect{U}_h^\star$ and its weighted averages. Thus every incident patch has $\theta_a=1$, and $\vect{c}_K=\bar{\vect{U}}_K^\star$.

	\emph{Cell scaling.} Set $E_K^\ell=\overline{\eta_\ell(\vect{U}_h^\star)}_K$. Summing the budget estimates with weights $m_{aK}/\abs{K}$ gives $\abs{E_K^\ell-B_K^\ell}\le C\varepsilon D$ by \eqref{eq:cellbudget} and $\sum_a\psi_a\equiv1$. Strong convexity gives $E_K^\ell-\eta_\ell(\vect{c}_K)\ge cD^2$. Since $\vartheta_K^{\rm adm}=1$, the entropy secant yields
	\begin{equation}\label{eq:est-theta}
		1-\vartheta_K\le
		\max_\ell\frac{\max\{E_K^\ell-B_K^\ell,0\}}
		{E_K^\ell-\eta_\ell(\vect{c}_K)}
		\le C\varepsilon/D .
	\end{equation}
	Since $\norm{\vect{U}_h^\star-\vect{c}_K}_\infty\le CD$, we have $\norm{\vect{U}_h^{n+1}-\vect{U}_h^\star}_\infty=(1-\vartheta_K)\norm{\vect{U}_h^\star-\vect{c}_K}_\infty\le C\varepsilon$. The extra factor $D$ in \eqref{eq:relative-share-accuracy} ensures that the estimate is uniform in $D$, even at degenerate extrema. The result follows from \eqref{eq:raw-order}.
\end{proof}

\begin{corollary}[Accuracy with spatial quadrature]\label{cor:space-quadrature}
	The conclusion of \Cref{thm:accuracy} holds for the spatial quadrature rules of \Cref{prop:raw-order}, provided that the volume weights are positive, the nodes are interior, and the edge rules are exact through degree $2k+1$. In particular, one may use $(k+1)$-point Gauss--Legendre rules on intervals, edges and in each tensor-product direction, and positive interior rules of degree $2k$ on triangles~\cite{10.2307/43693493}.
\end{corollary}
\begin{proof}
	It suffices to verify \eqref{eq:relative-share-accuracy} and the variance bound for $D>C_1\varepsilon$, where $A+\varepsilon\le CD$.

	Approximate both factors of $\vect{R}_{\vect{z}}(\vect{U})=B\vect{X}$ in \Cref{lem:relative-flux-accuracy} by degree-$k$ spatial Taylor polynomials. For
	\[
		\Phi_{\vect{z}}(\vect{U}^+)-\Phi_{\vect{z}}(\vect{U}^n)
		=\left(\int_0^1[\vect{v}(\vect{U}^n+r(\vect{U}^+-\vect{U}^n))-\vect{v}(\vect{z})]\dd r\right)(\vect{U}^+-\vect{U}^n),
	\]
	use degrees $k$ and $k-1$, respectively, since $\norm{\nabla^k(\vect{U}^+-\vect{U}^n)}_\infty\le C\tau$. All factors are $O(D)$ with approximation errors $O(\varepsilon)$. Hence the two products have polynomial approximations of degrees $2k$ and $2k-1$ with errors $O(\varepsilon D)$.

	The hats are linear on simplices and edges. On bilinear cells, with $J_L=\abs{\det DT_L}$, we have $J_L\widehat\psi_a\in\Qk^2$ and $J_L DT_L^{-T}\widehat\nabla\widehat\psi_a\in(\Qk^1)^2$. Thus all polynomial terms are integrated exactly. Since \(\tau/h\le C\), the normalized quadrature errors are \(O(\varepsilon D)\). Thus \eqref{eq:relative-share-accuracy} holds with an additional \(O(\varepsilon D)\) term on the right-hand side.

	The interior volume nodes are unisolvent for $\mathbb V_L$ and satisfy $\psi_a>0$. Hence the discrete weighted standard deviation is a norm modulo constants, and the variance estimate follows as in \Cref{thm:accuracy}.
\end{proof}

\begin{remark}[Entropy stability and global accuracy]\label{rem:global-accuracy}
	The preceding accuracy analysis concerns a single limiting step and does not address error propagation over successive time steps. Although interface fluxes cancel in the patch identities~\eqref{eq:patch}, they still affect the preliminary DG solution in each cell and hence may influence global accuracy. Indeed, we performed an additional numerical test for $u_t+u_x=0$ using cRKDG3 with the downwind flux $\widehat f(u^-,u^+)=u^+$, keeping all other settings as in \Cref{ex:flat} with additional mesh refinements. Despite the linear instability of the underlying scheme, PACL maintained both prescribed cell entropy inequalities throughout the computation. While third-order accuracy was retained after one step, the observed $L^2$ convergence order at $T=1$ deteriorated from three to approximately one. This suggests that establishing optimal-order global error estimates may require additional stability assumptions on the underlying scheme. We leave this question for future work.
\end{remark}

\section{Numerical examples}\label{sec:experiments}

All examples use $k=2$ and $p=3$ with the spatial quadrature rules in \Cref{cor:space-quadrature} and the Heun cRKDG predictor in Appendix~\ref{app:rk-reconstruction}. For time integration, we use three-point left Gauss--Radau quadrature for the ADER-DG predictor, LWDG face fluxes and \eqref{eq:entropy-quadrature}, and the two-point rule for the ADER-DG conservative fluxes. No additional oscillation limiter or damping is applied.

Unless otherwise stated, we use the HLL flux with wave speeds estimated from the spectral radius of the normal flux Jacobian for scalar equations and Einfeldt's estimates for the Euler equations. In the latter case, we impose density and pressure floors of $10^{-13}$ and use $\max\{p(\vect{U}),0\}$ in the wave speed estimates.

In the numerical experiments, we check \eqref{eq:patch-feasibility} directly. The CFL number $r_m=0.438967$ derived in Appendix~\ref{app:es-roots} for linear transport with square entropy is used only to select the initial trial time step. With $S_{aK}$ from \eqref{eq:calibration-scale}, we take
\begin{equation}
	\tau=\frac{r_m}{\max_{(a,K)}\alpha_K^n S_{aK}},\quad
	\alpha_K^n=\max_{\vect{x}\in X_K^{\rm vol}}\max_{\abs{\vect{n}}=1}
	\rho_{\rm sp}\left(D\vect{f}_{\vect{n}}(\vect{U}_h^n(\vect{x}))\right).
\end{equation}
Here $(a,K)$ ranges over active pairs, $X_K^{\rm vol}$ is the set of volume quadrature nodes, and $\rho_{\rm sp}$ denotes the spectral radius. If \eqref{eq:patch-feasibility} fails on any patch, we halve $\tau$ and recompute the step from $\vect{U}_h^n$. For the Euler equations, we also retry if a state used in the conservative flux evaluation has nonpositive density.

\subsection{Scalar equations}

For scalar equations, we take the admissibility enforcement set to be the whole element, i.e., $\mathcal E_K=\overline K$, since the extrema of quadratic polynomials are easy to compute.

\begin{example}[Smooth transport and a flat minimum]\label{ex:flat}
	We solve $u_t+u_x=0$ on the periodic unit interval with $u(x,0)=1+(1-\cos(2\pi x))^2$. The exact solution has a fourth-order minimum and satisfies the prescribed bounds $0\le u\le6$ strictly. We enforce both $\eta_1=u^2/2$ and $\eta_2=e^u$ and compute to $T=1$ on uniform meshes with $N=20,40,80,160$ cells. \Cref{tab:smooth} shows the convergence orders for all three methods. The three methods give identical errors to the reported precision, consistent with the common predictor expansion for linear transport in Appendix~\ref{app:es-roots}.
\end{example}

\begin{table}[htb!]
	\centering
	\caption{$L^2$ errors and observed orders for smooth transport with a flat minimum.}
	\label{tab:smooth}
	\begin{tabular}{@{}r rr rr rr@{}}
		\toprule
		& \multicolumn{2}{c}{cRKDG3}
		& \multicolumn{2}{c}{ADER3}
		& \multicolumn{2}{c}{LWDG3} \\
		\cmidrule(lr){2-3}\cmidrule(lr){4-5}\cmidrule(lr){6-7}
		$N$ & $L^2$ error & Order & $L^2$ error & Order & $L^2$ error & Order \\
		\midrule
		20 & $1.18\times10^{-3}$ & --   & $1.18\times10^{-3}$ & --   & $1.18\times10^{-3}$ & --   \\
		40 & $1.20\times10^{-4}$ & 3.29 & $1.20\times10^{-4}$ & 3.29 & $1.20\times10^{-4}$ & 3.29 \\
		80 & $1.26\times10^{-5}$ & 3.25 & $1.26\times10^{-5}$ & 3.25 & $1.26\times10^{-5}$ & 3.25 \\
		160 & $1.43\times10^{-6}$ & 3.15 & $1.43\times10^{-6}$ & 3.15 & $1.43\times10^{-6}$ & 3.15 \\
		\bottomrule
	\end{tabular}
\end{table}

\begin{figure}[htb!]
	\centering
	\begin{subfigure}{0.32\linewidth}
		\centering
		\includegraphics[width=\linewidth]{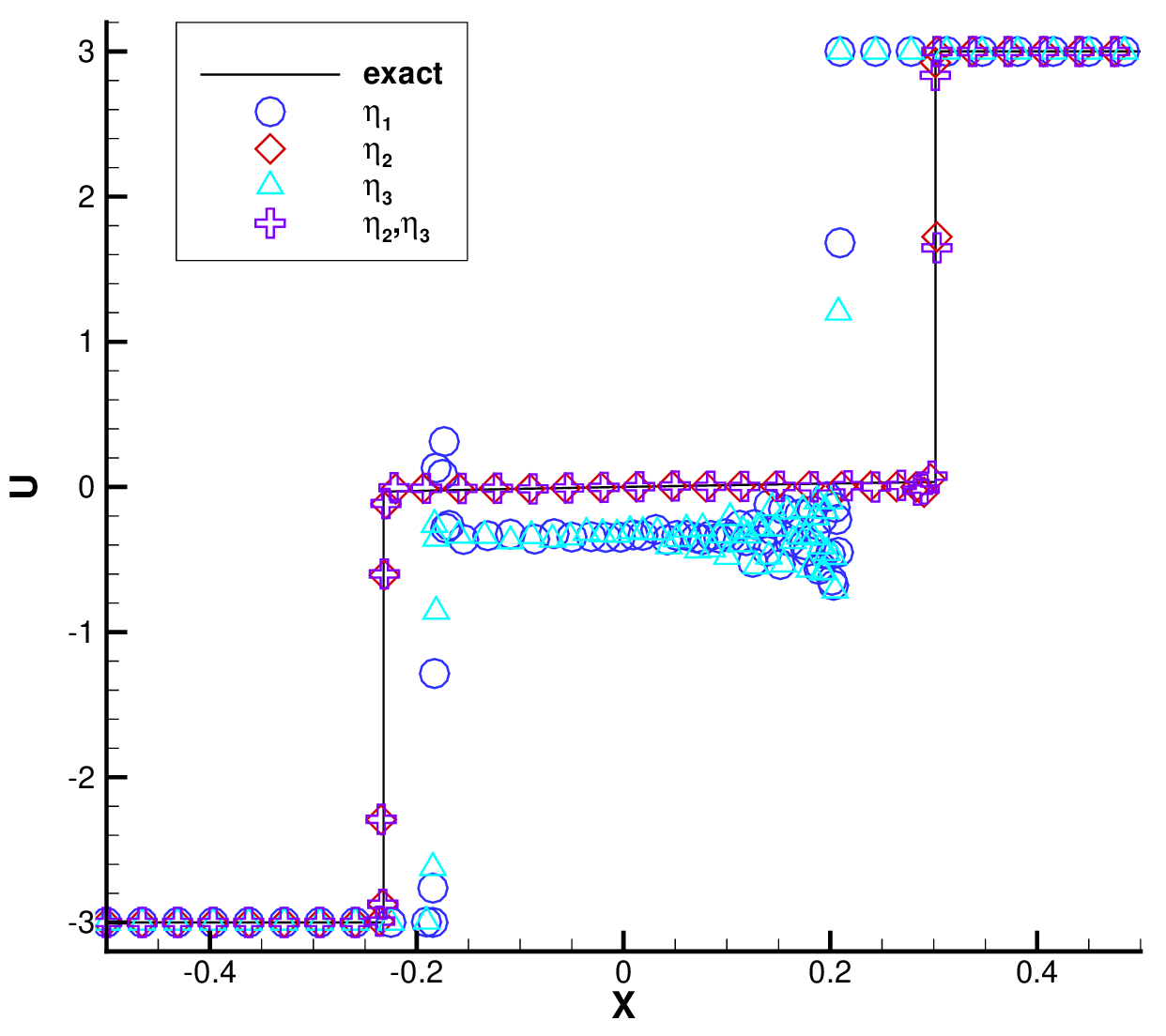}
		\caption{cRKDG3, IC1}
	\end{subfigure}
	\begin{subfigure}{0.32\linewidth}
		\centering
		\includegraphics[width=\linewidth]{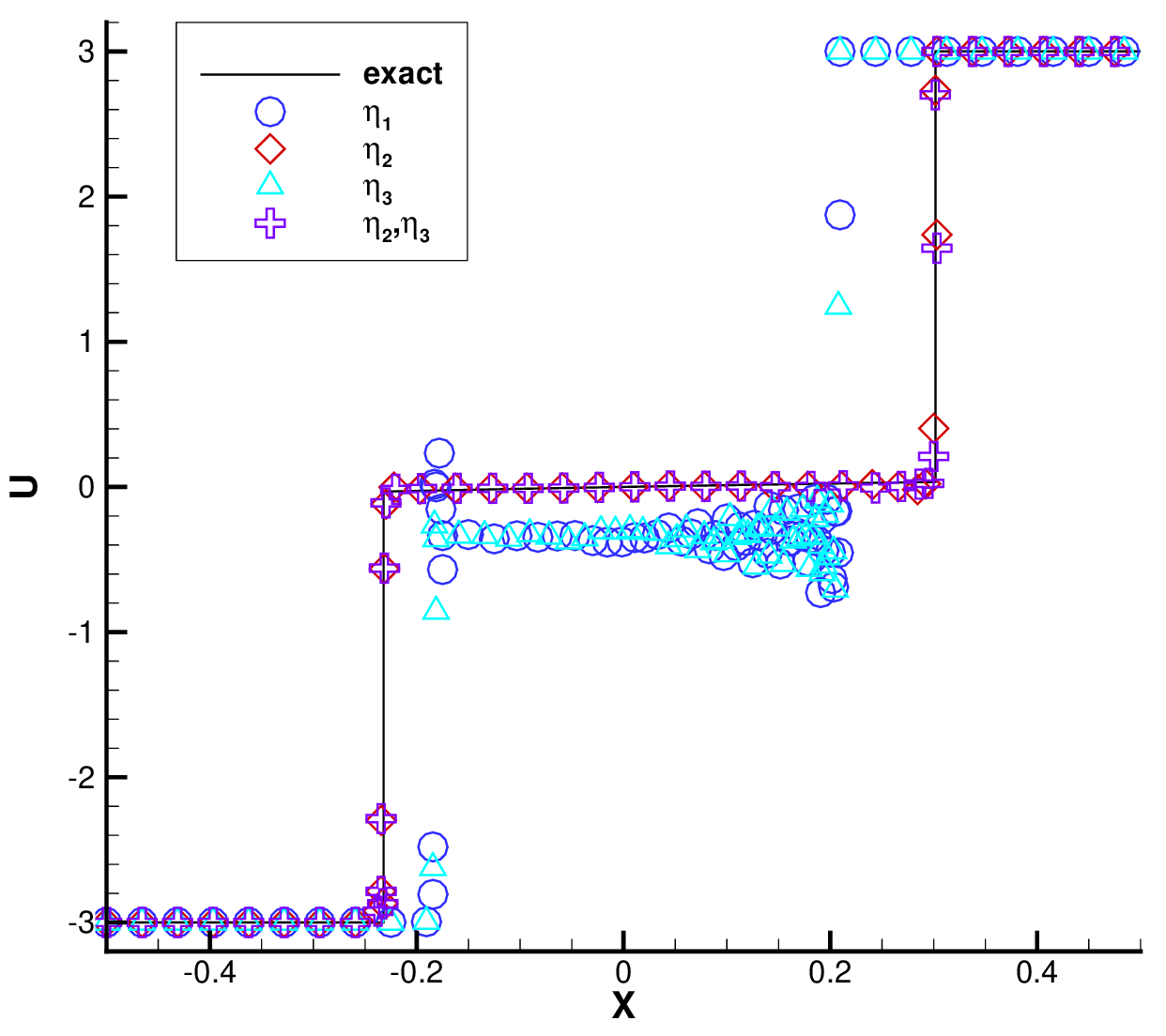}
		\caption{ADER3, IC1}
	\end{subfigure}
	\begin{subfigure}{0.32\linewidth}
		\centering
		\includegraphics[width=\linewidth]{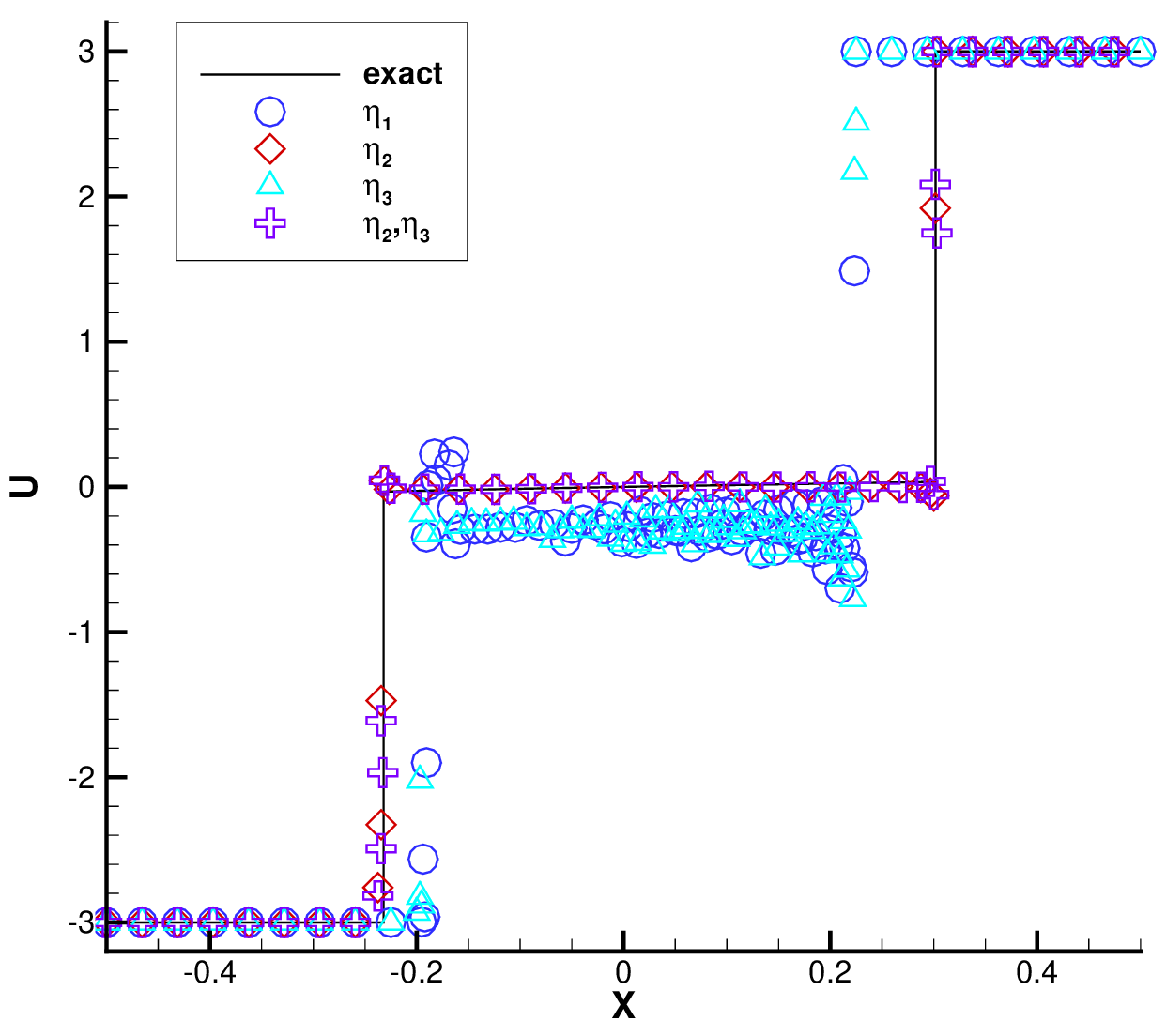}
		\caption{LWDG3, IC1}
	\end{subfigure}
	\\
	\begin{subfigure}{0.32\linewidth}
		\centering
		\includegraphics[width=\linewidth]{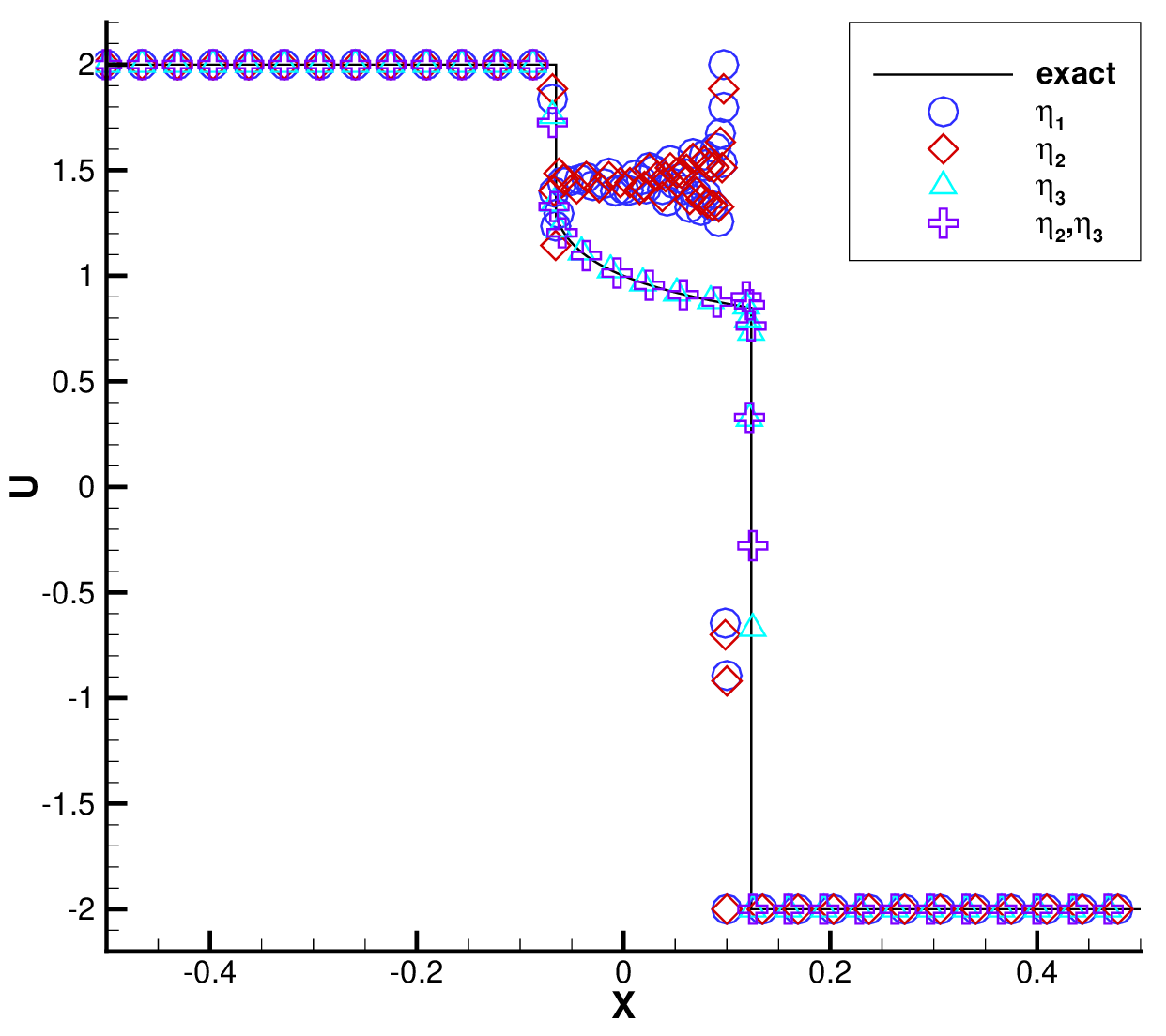}
		\caption{cRKDG3, IC2}
	\end{subfigure}
	\begin{subfigure}{0.32\linewidth}
		\centering
		\includegraphics[width=\linewidth]{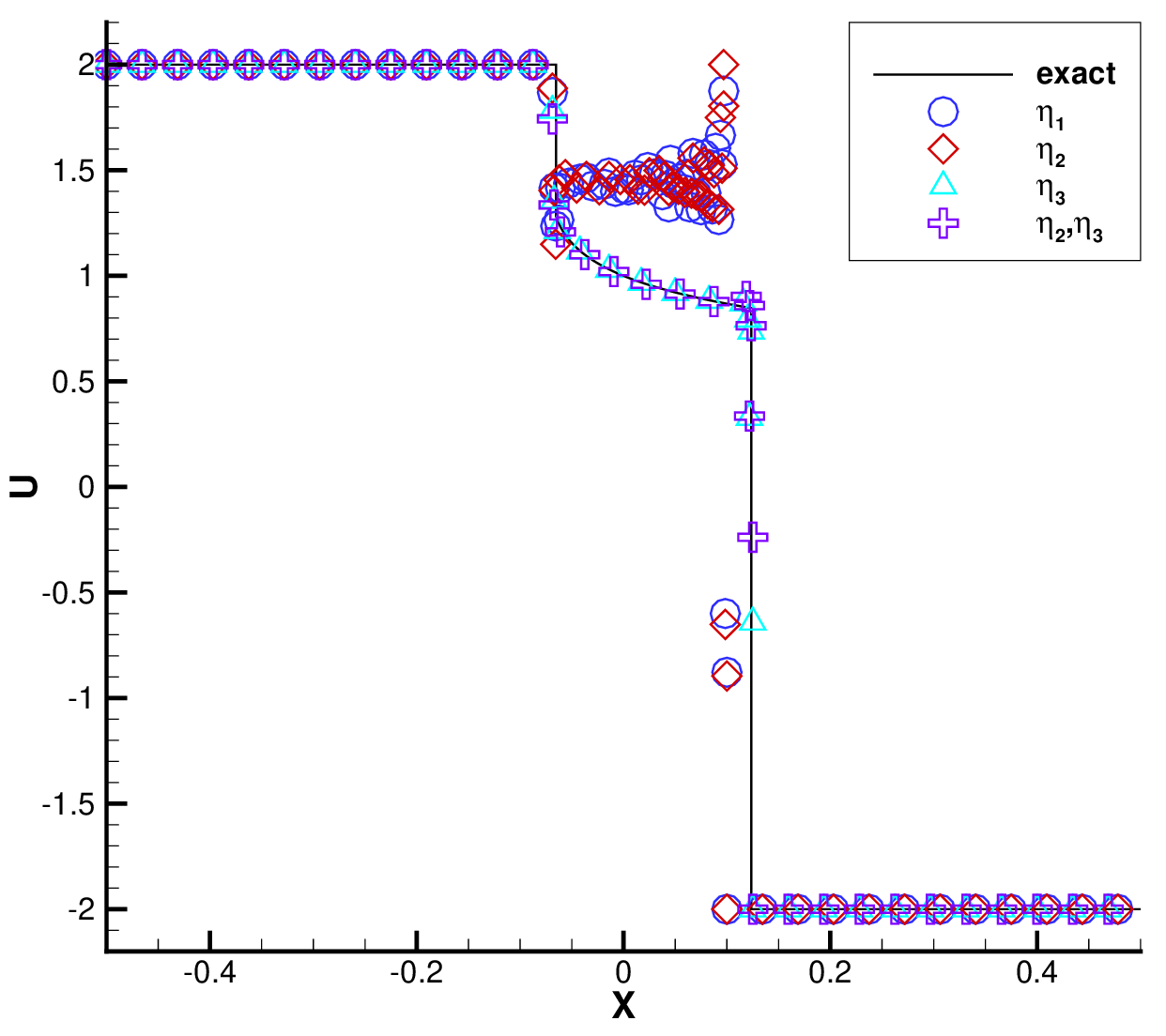}
		\caption{ADER3, IC2}
	\end{subfigure}
	\begin{subfigure}{0.32\linewidth}
		\centering
		\includegraphics[width=\linewidth]{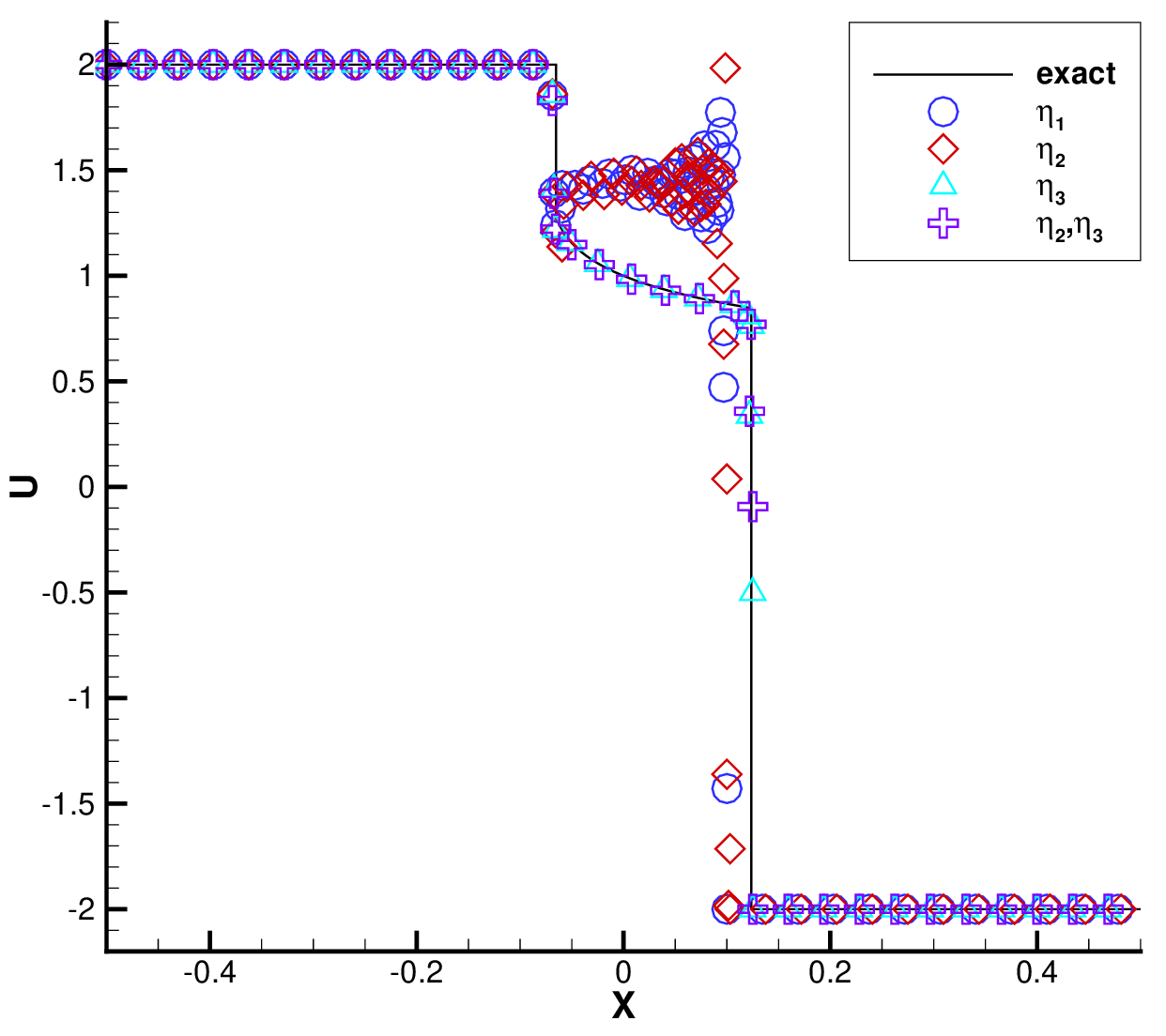}
		\caption{LWDG3, IC2}
	\end{subfigure}
	\caption{Buckley--Leverett Riemann problem with two initial conditions and different choices of enforced entropies.}
	\label{fig:Buckley}
\end{figure}

\begin{example}[Entropy selection for the Buckley--Leverett equation]\label{ex:buckley}
	We consider the Buckley--Leverett equation with $f(u)=4u^2/(4u^2+(1-u)^2)$ on $[-1/2,1/2]$ with Dirichlet boundary conditions. We solve the following two Riemann problems: $(u_L,u_R)=(-3,3)$ (IC1) and $(2,-2)$ (IC2). We compare the following four choices of entropies at $T=1$: $\{\eta_1 = u^2/2\}$, $\{\eta_2 = \Phi(u)\}$, $\{\eta_3 = \Phi(u-1)\}$, $ \{\eta_2, \eta_3\}$, where $\Phi(z)=z\arctan(20z)-\tfrac1{40}\log(1+400z^2)$. On a uniform mesh of $320$ cells, only the pair $\{\eta_2,\eta_3\}$ gives good agreement with the entropy solution for both initial conditions (\Cref{fig:Buckley}), in agreement with \cite[Example~5.3]{10.48550/arXiv.2610.18837} and \cite[Example~4.3]{10.48550/arXiv.2610.30535}.
\end{example}

\subsection{Compressible Euler equations}

For the Euler equations, we take $\gamma=1.4$ and enforce the physical entropy $\eta(\vect{U})=-\rho s^{\mathrm{ent}}/(\gamma-1)$, corresponding to $g=g_1/(\gamma-1)$ in \eqref{eq:euler-entropies}. We also report the cumulative entropy balance
\begin{equation}\label{eq:entropy-balance}
	\mathcal B^n\coloneqq
	\sum_K\int_K[\eta(\vect{U}_h^n)-\eta(\vect{U}_h^0)]\dd x
	+\sum_{j=0}^{n-1}\tau_j\sum_{e\subset\partial\Omega}
	\int_e\widehat Q_{K,e,\tau_j}^{(j)}\dd S,
\end{equation}
where the superscript $(j)$ denotes the time step.

\begin{figure}[htb!]
	\centering
	\begin{subfigure}{0.24\linewidth}
		\centering
		\includegraphics[width=\linewidth]{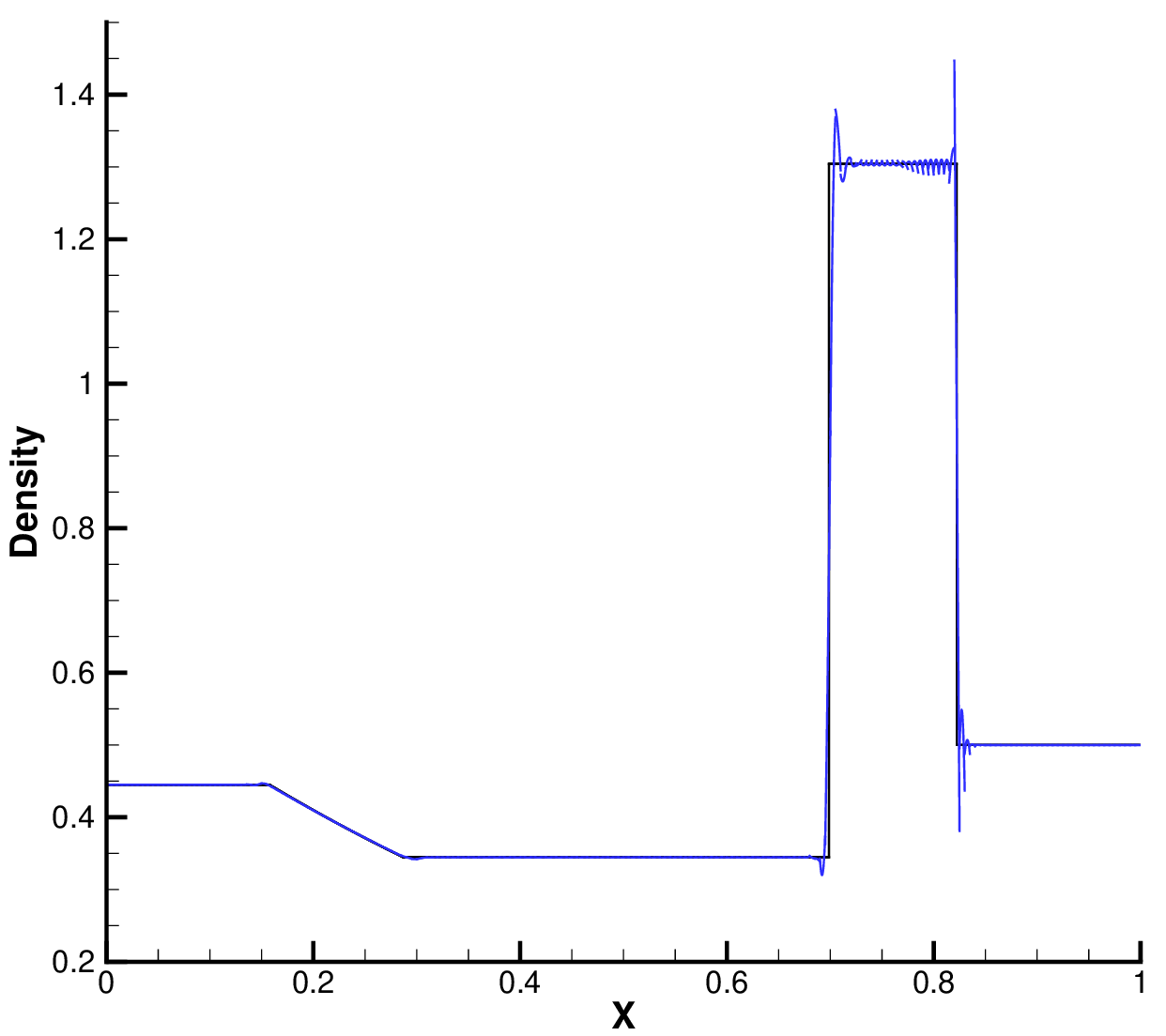}
		\caption{cRKDG3}
	\end{subfigure}
	\begin{subfigure}{0.24\linewidth}
		\centering
		\includegraphics[width=\linewidth]{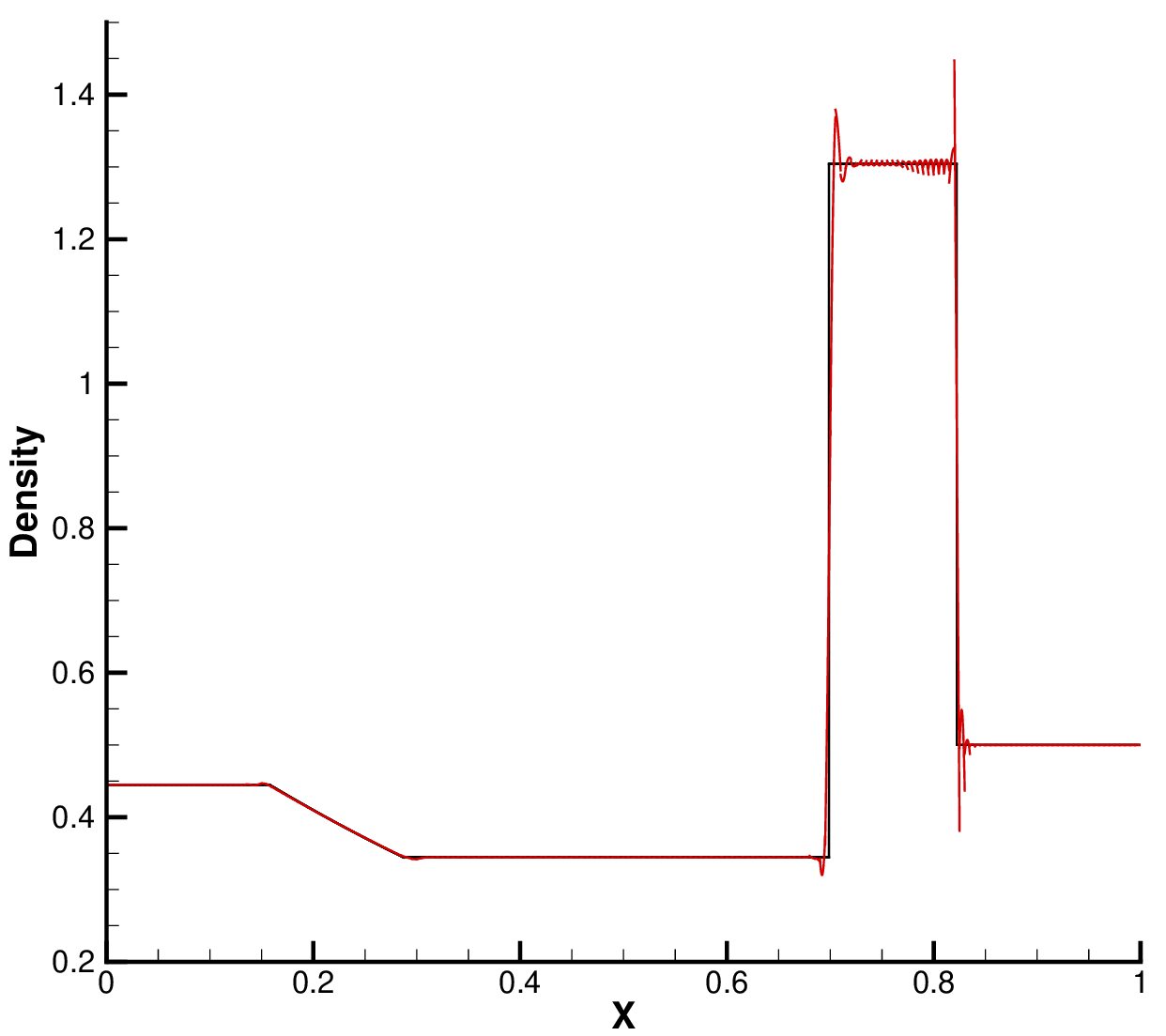}
		\caption{ADER3}
	\end{subfigure}
	\begin{subfigure}{0.24\linewidth}
		\centering
		\includegraphics[width=\linewidth]{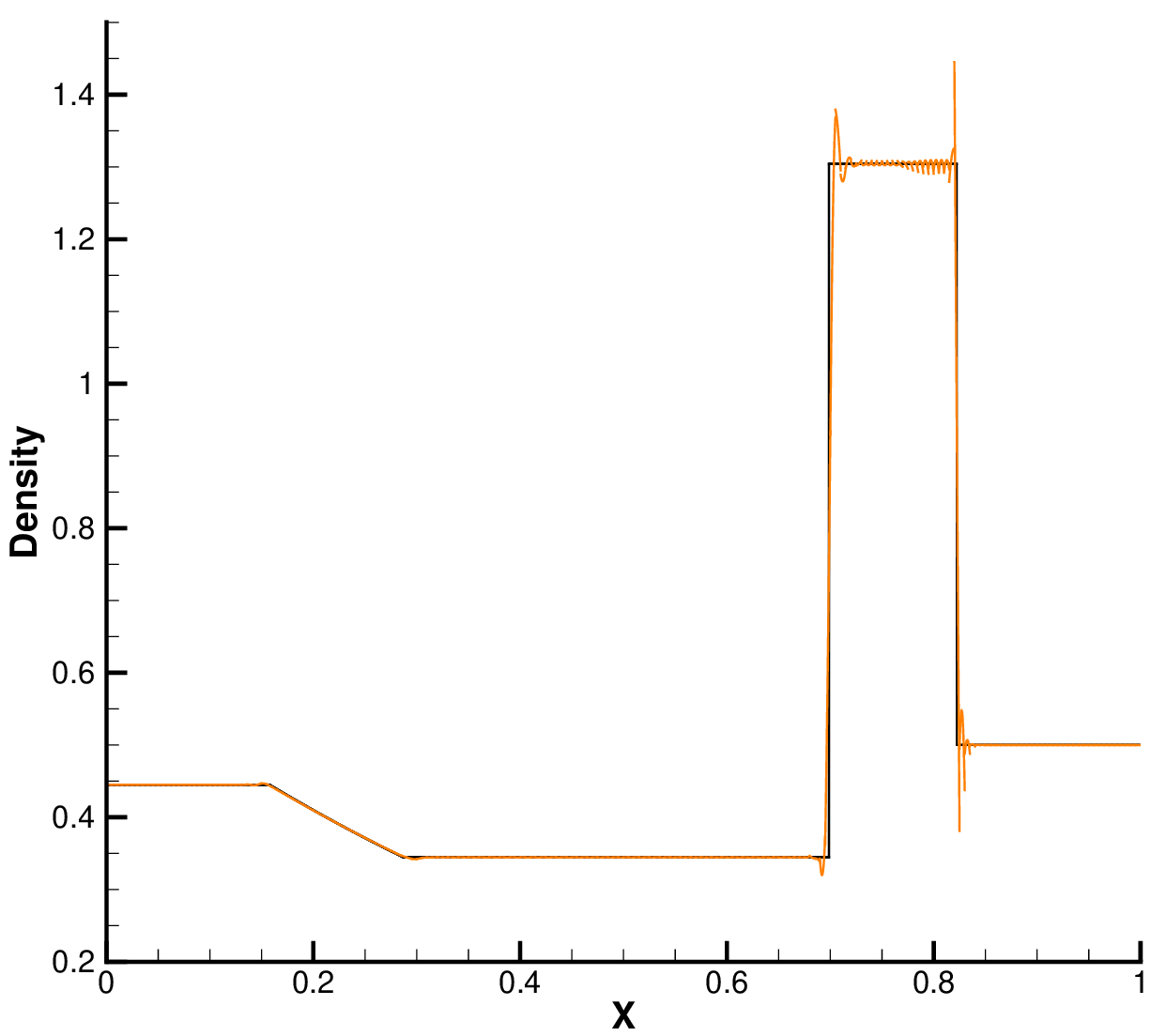}
		\caption{LWDG3}
	\end{subfigure}
	\begin{subfigure}{0.24\linewidth}
		\centering
		\includegraphics[width=\linewidth]{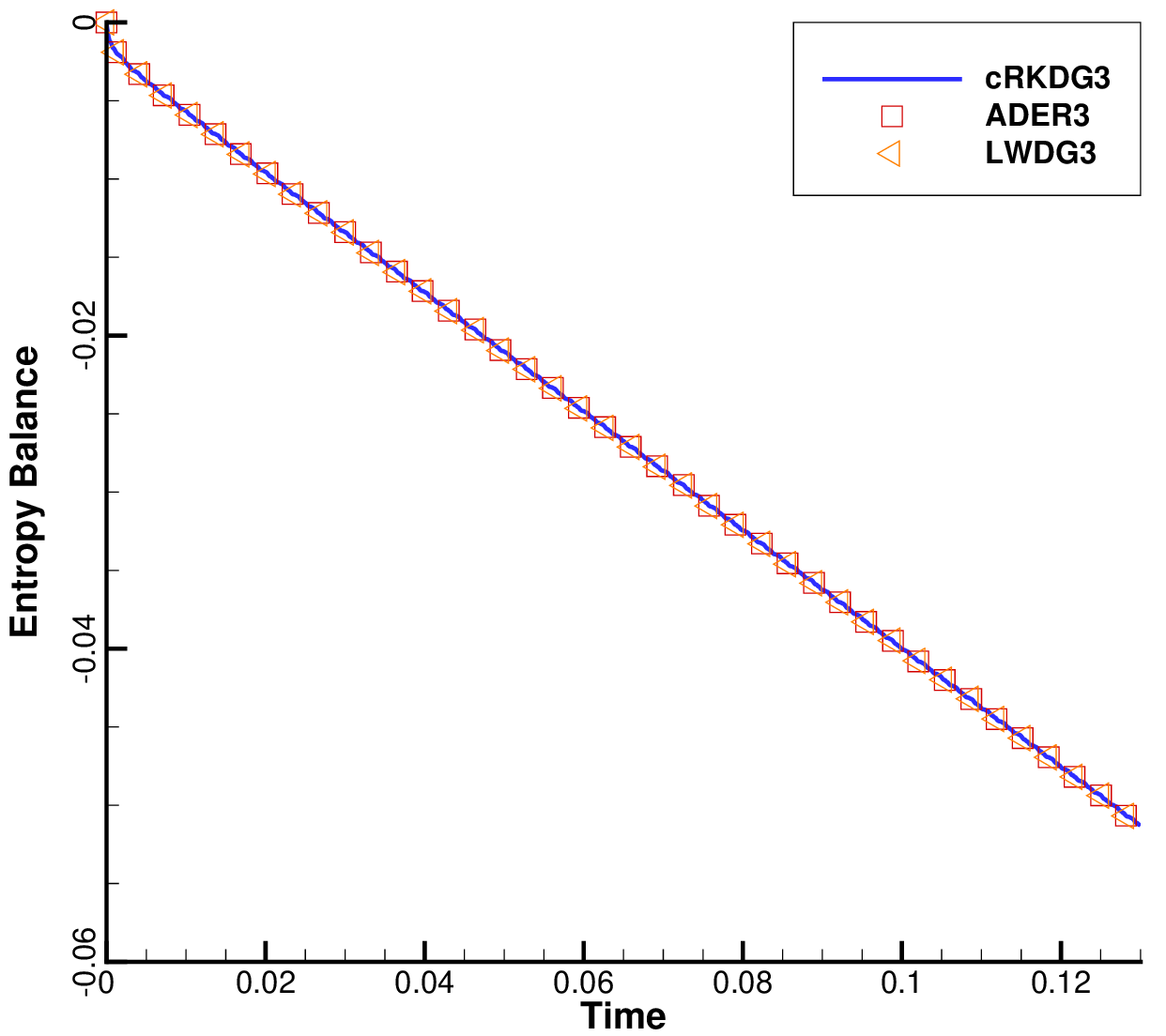}
		\caption{entropy balance}
	\end{subfigure}
	\caption{Lax shock tube problem. Black curves are the exact Riemann solution.}
	\label{fig:Lax-shock-tube}
\end{figure}

\begin{example}[Lax shock tube]\label{ex:shock}
	On $[0,1]$, we prescribe the initial primitive states $(\rho,v,p)_L=(0.445,0.698,3.528)$ for $x<0.5$ and $(\rho,v,p)_R=(0.5,0,0.571)$ for $x\geq0.5$. We compute on \(N=200\) uniform cells to \(T=0.13\). All three methods resolve the shock and contact discontinuity well (\Cref{fig:Lax-shock-tube}).
\end{example}

\begin{figure}[htb!]
	\centering
	\begin{subfigure}{0.24\linewidth}
		\centering
		\includegraphics[width=\linewidth]{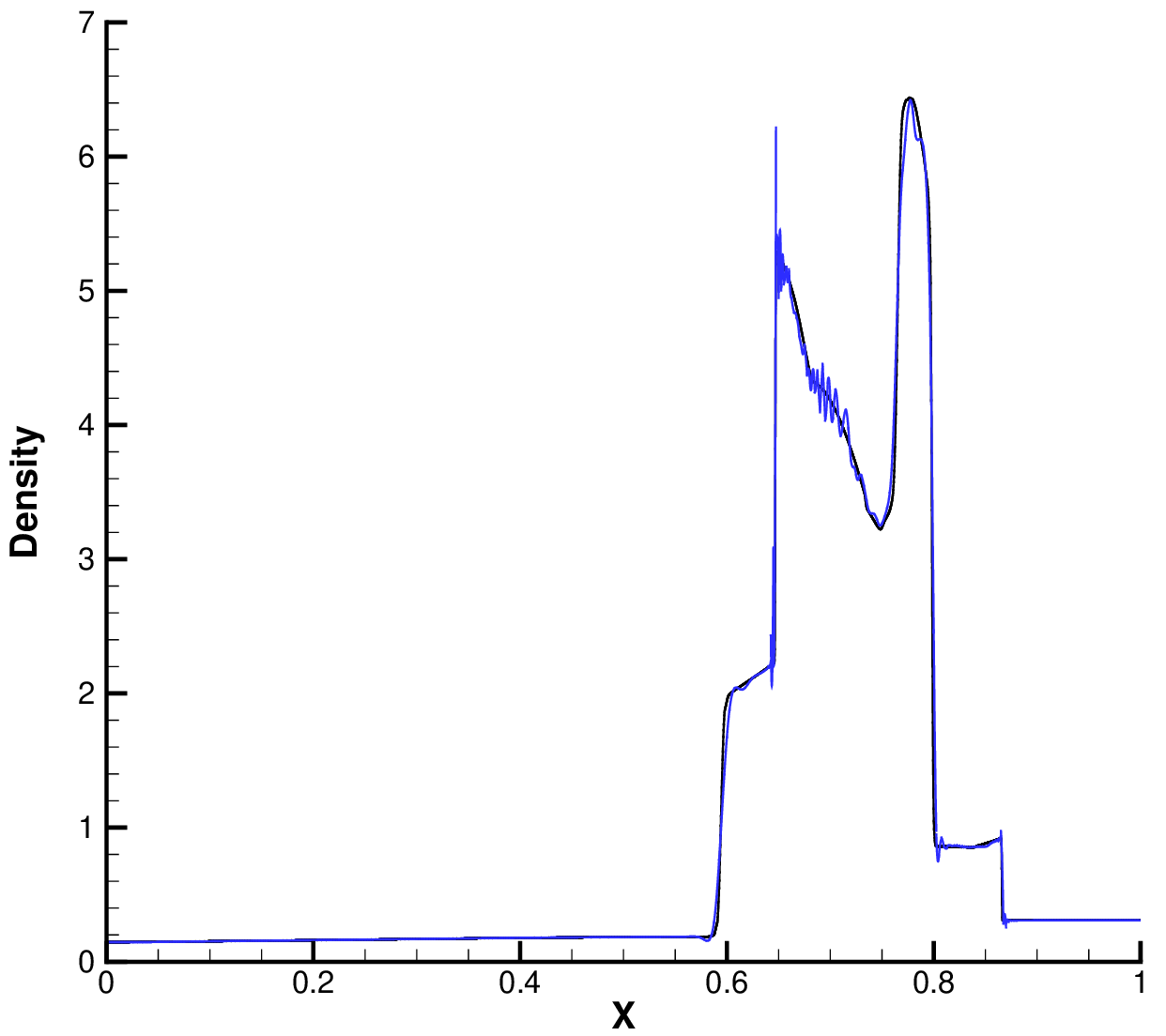}
		\caption{cRKDG3}
	\end{subfigure}
	\begin{subfigure}{0.24\linewidth}
		\centering
		\includegraphics[width=\linewidth]{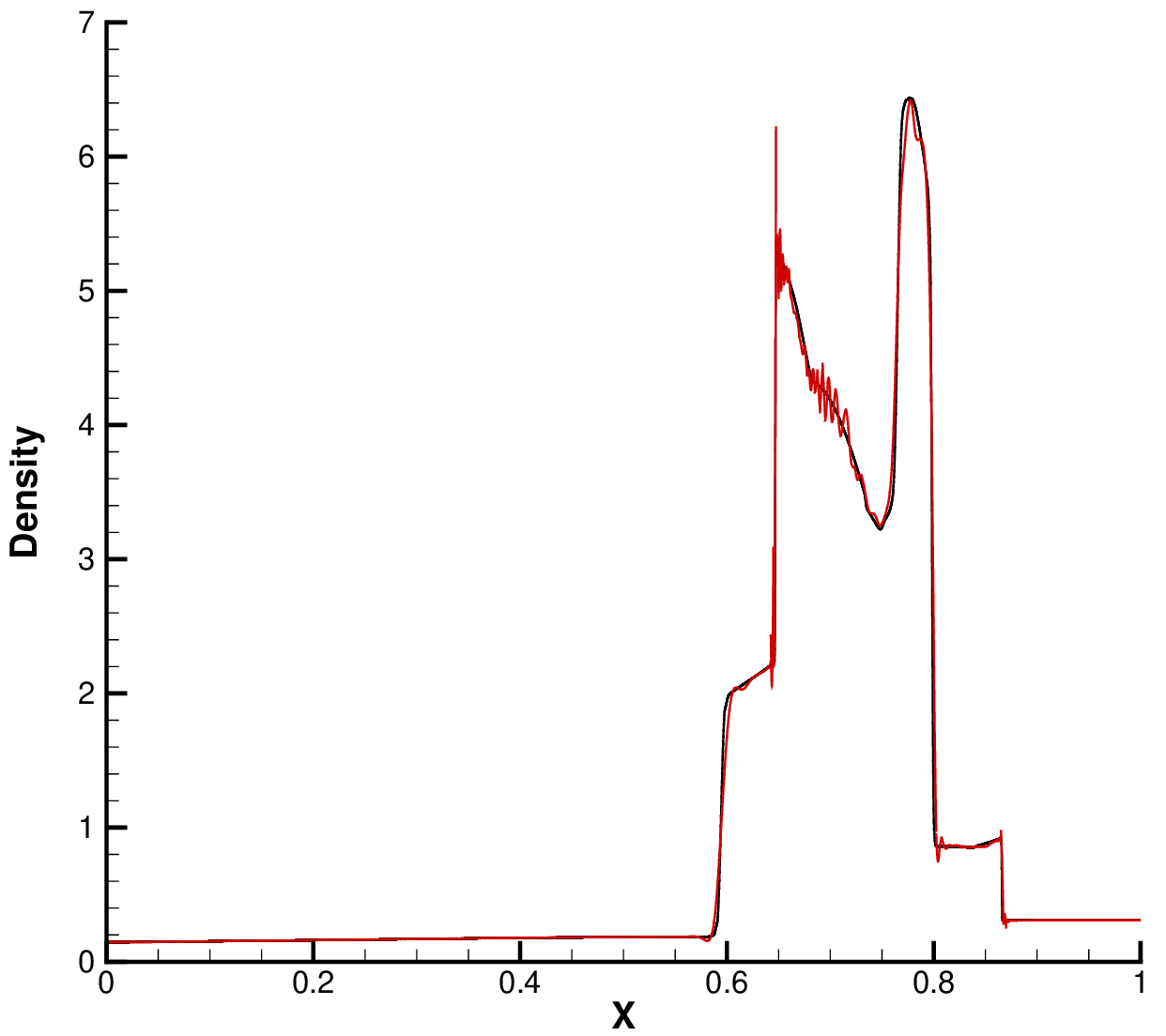}
		\caption{ADER3}
	\end{subfigure}
	\begin{subfigure}{0.24\linewidth}
		\centering
		\includegraphics[width=\linewidth]{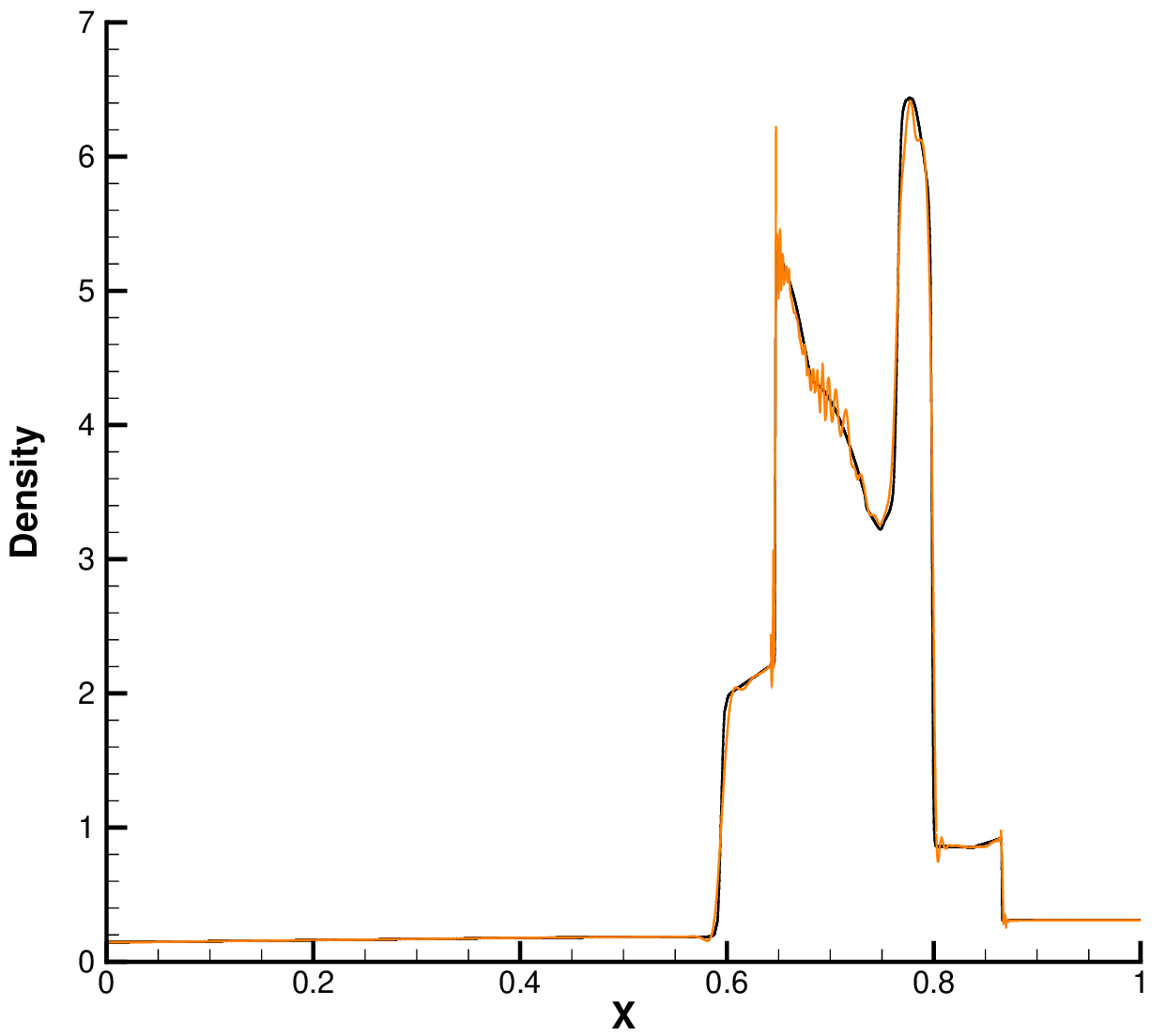}
		\caption{LWDG3}
	\end{subfigure}
	\begin{subfigure}{0.24\linewidth}
		\centering
		\includegraphics[width=\linewidth]{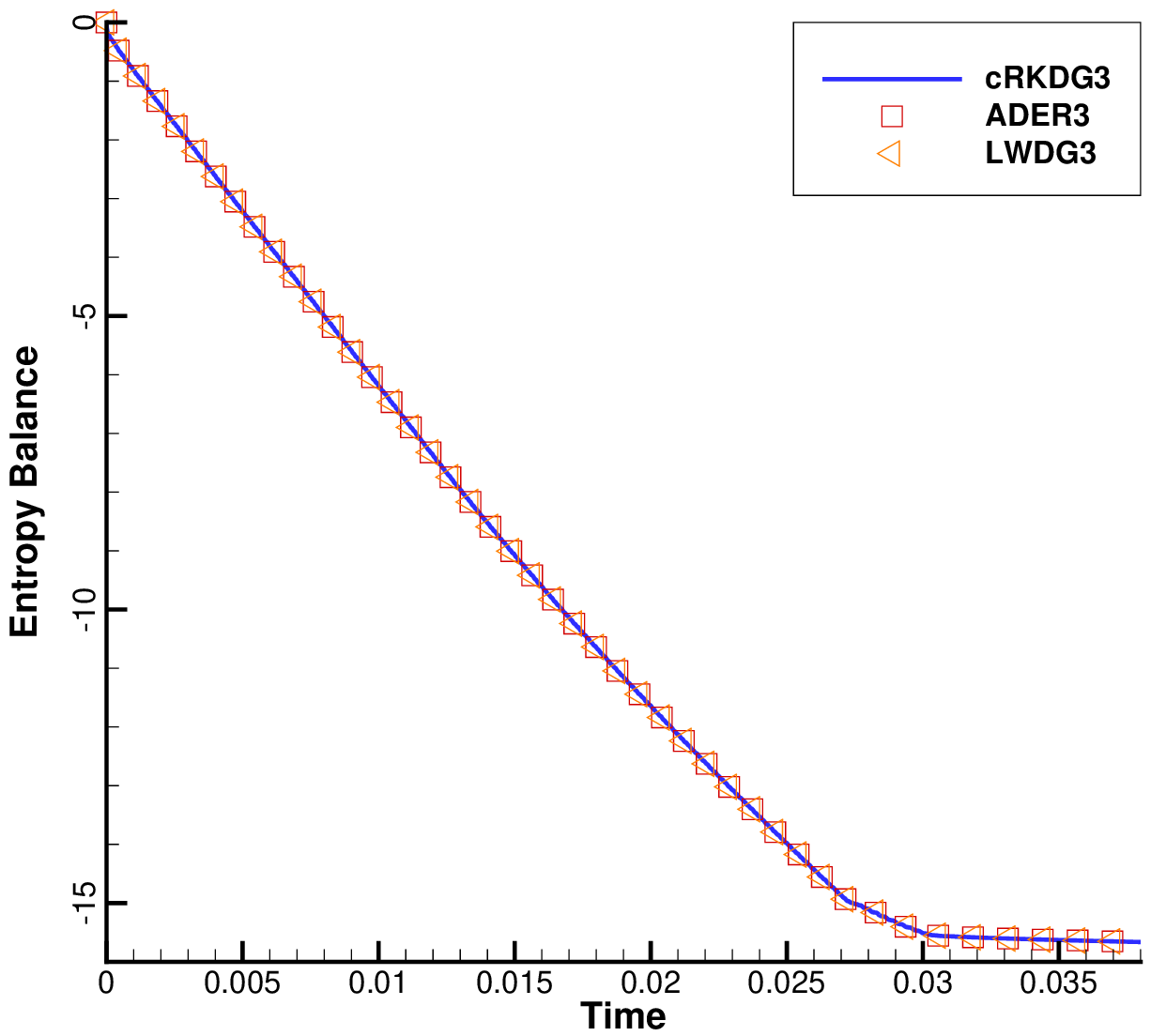}
		\caption{entropy balance}
	\end{subfigure}
	\caption{Blast wave problem. Black curves are the reference solution.}
	\label{fig:blast-wave}
\end{figure}

\begin{example}[Interacting blast waves]\label{ex:blast}
	We consider the interaction of two blast waves~\cite{10.1016/0021-99918490142-6} on $[0,1]$ with reflecting boundary conditions. Initially, $\rho=1$, $v=0$, and $p=1000$, $0.01$ and $100$ on $[0,0.1)$, $[0.1,0.9]$ and $(0.9,1]$, respectively. We compute to $T=0.038$ using $N=400$ uniform cells. The results agree well with the reference solution computed by a fifth-order finite difference WENO scheme with third-order SSP-RK time discretization on 4096 uniform cells (\Cref{fig:blast-wave}).
\end{example}

\begin{figure}[htb!]
	\centering
	\begin{subfigure}[b]{0.24\linewidth}
		\centering
		\includegraphics[width=\linewidth]{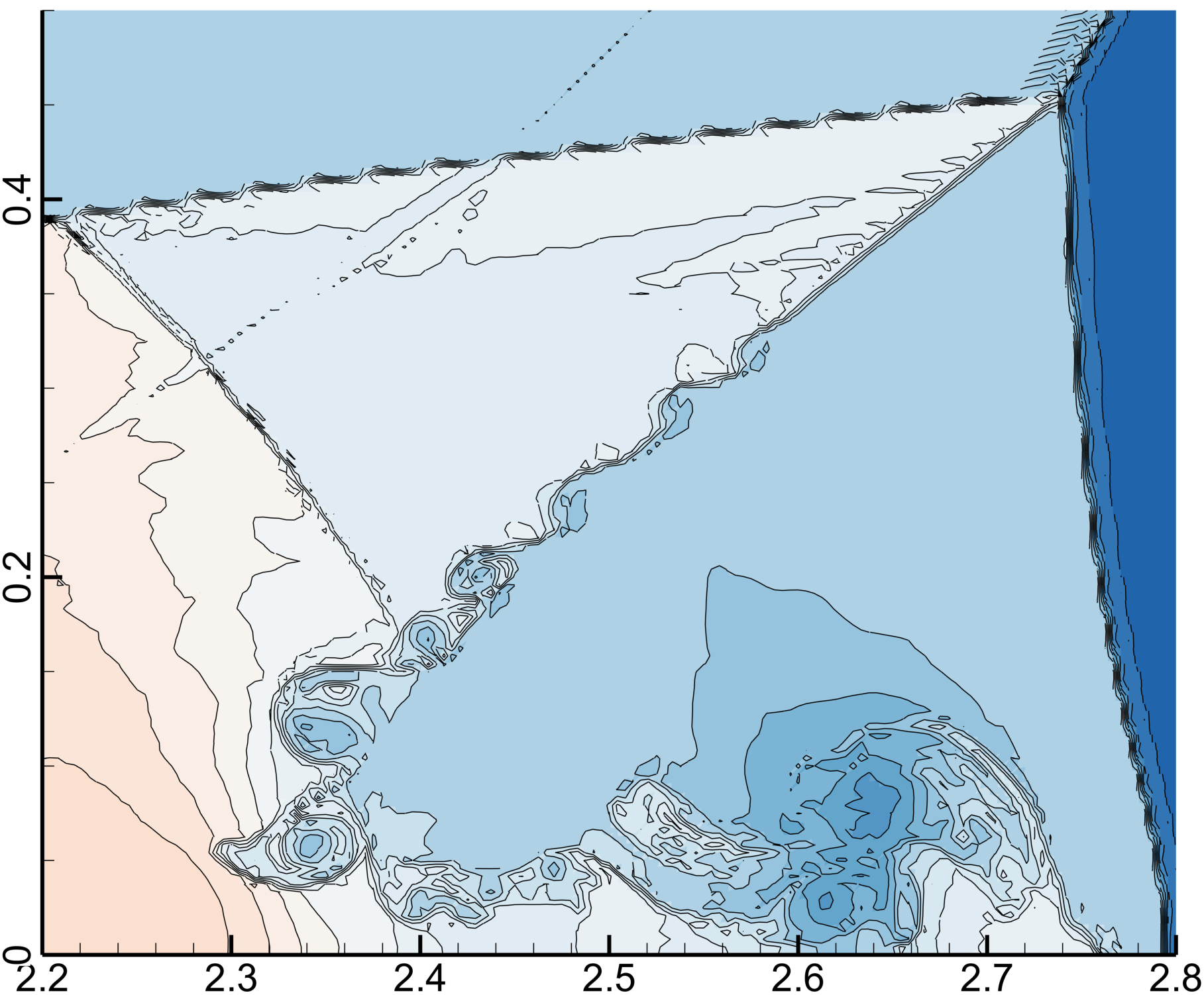}
		\caption{cRKDG3}
	\end{subfigure}
	\begin{subfigure}[b]{0.24\linewidth}
		\centering
		\includegraphics[width=\linewidth]{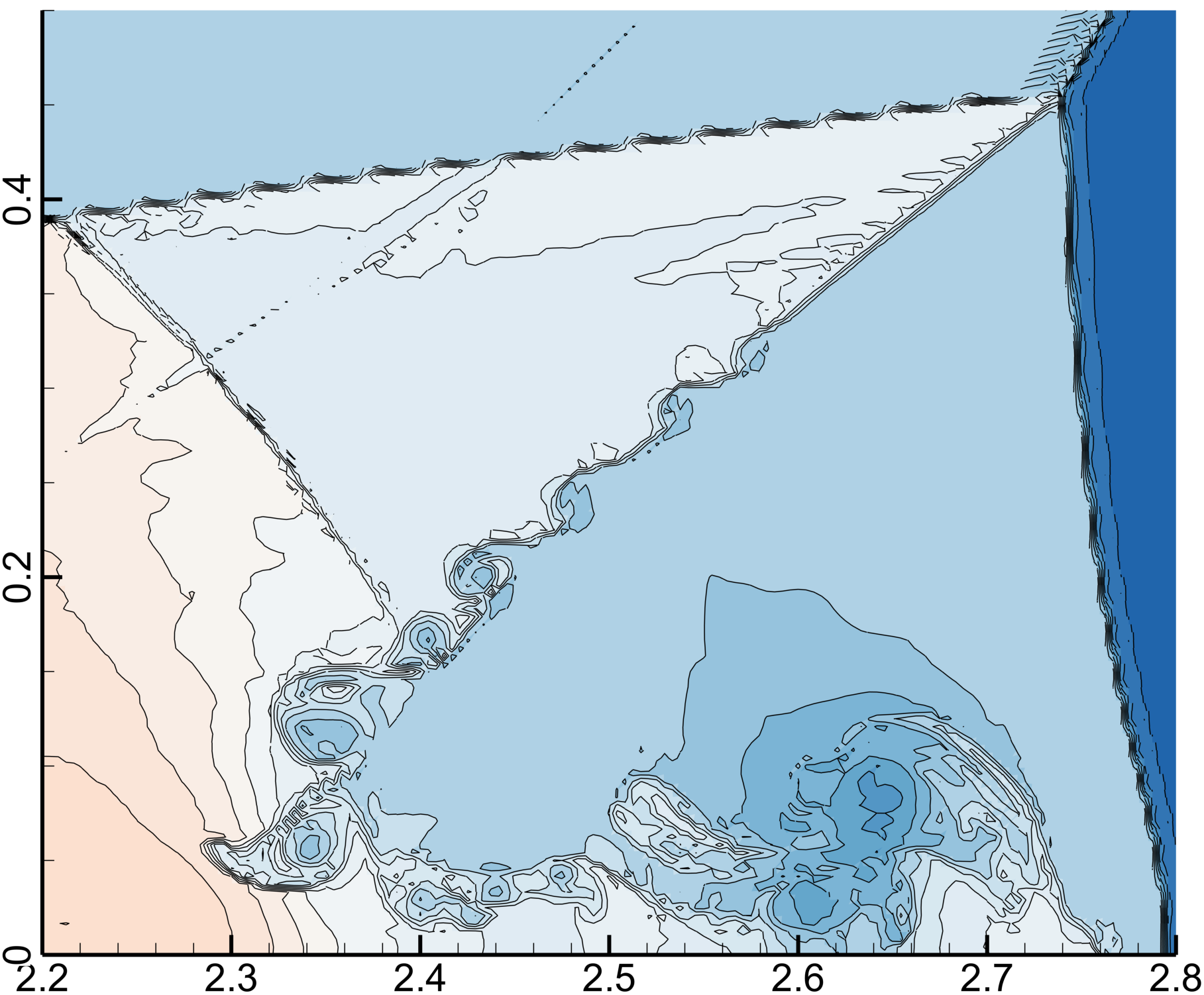}
		\caption{ADER3}
	\end{subfigure}
	\begin{subfigure}[b]{0.24\linewidth}
		\centering
		\includegraphics[width=\linewidth]{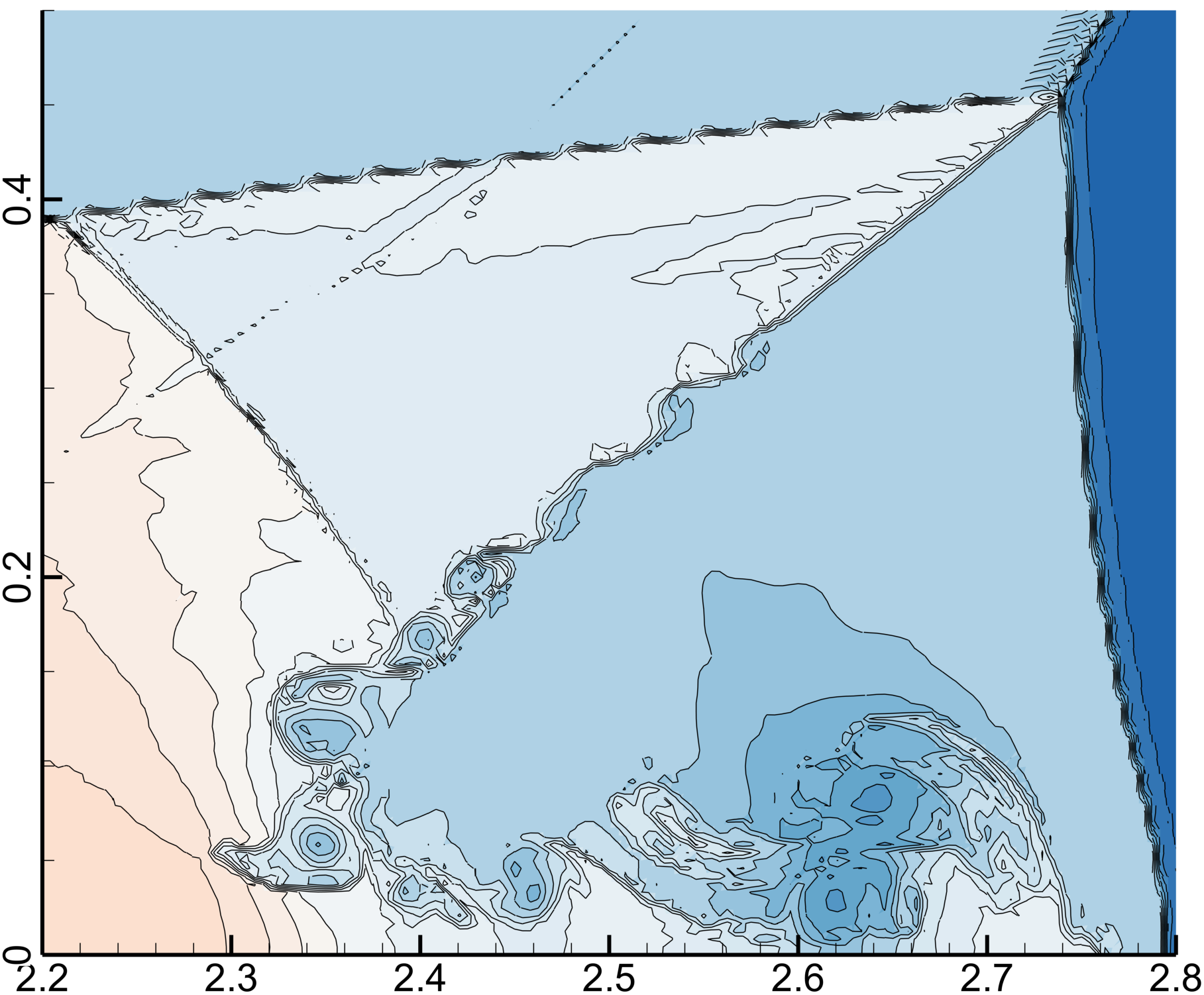}
		\caption{LWDG3}
	\end{subfigure}
	\begin{subfigure}[b]{0.24\linewidth}
		\centering
		\includegraphics[width=\linewidth]{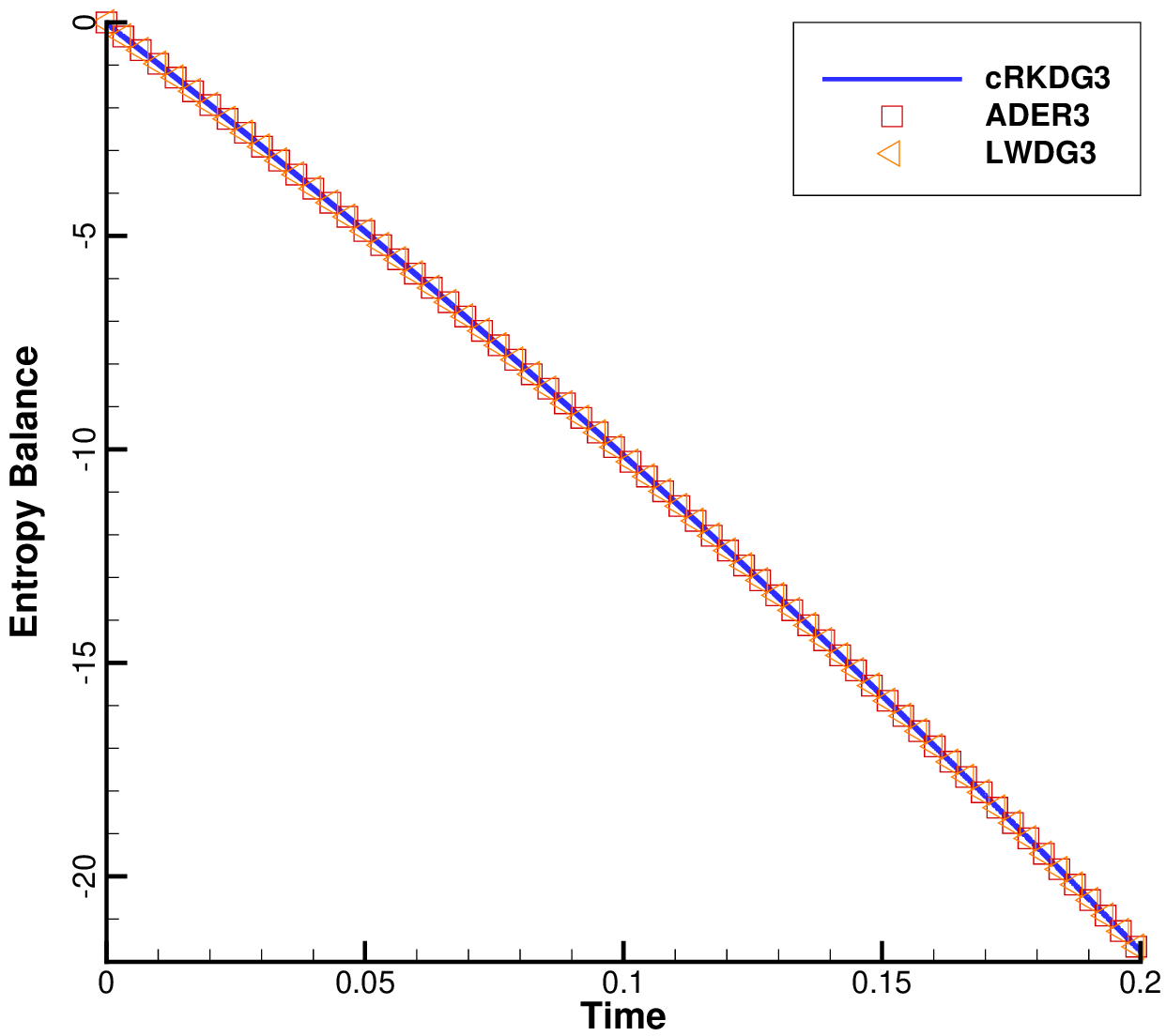}
		\caption{entropy balance}
	\end{subfigure}
	\caption{Double Mach reflection. 25 equally spaced density contours in \([1.5, 25]\).}
	\label{fig:double-mach-reflection}
\end{figure}

\begin{example}[Double Mach reflection]\label{ex:double-mach}
	We consider the Mach-10 double Mach reflection~\cite[Section IV(c)]{10.1016/0021-99918490142-6} on $[0,4]\times[0,1]$. Write $\vect{W}=(\rho,v_x,v_y,p)$ and let
	\[
		\vect{W}_{\rm post}=(8,8.25\cos(\pi/6),-8.25\sin(\pi/6),116.5),
		\quad \vect{W}_{\rm pre}=(1.4,0,0,1).
	\]
	The shock position is $x_s(y,t)=1/6+(y+20t)/\sqrt{3}$. Initially, $\vect{W}=\vect{W}_{\rm post}$ for $x<x_s(y,0)$ and $\vect{W}=\vect{W}_{\rm pre}$ otherwise. We prescribe the post-shock and pre-shock states at the left and right boundaries, respectively, and the exact moving shock at the top. At the bottom, we impose the post-shock state for $x<1/6$ and a reflecting boundary condition elsewhere. \Cref{fig:double-mach-reflection} shows the results at $T=0.2$ on a uniform $960\times240$ mesh. The three methods give nearly identical results.
\end{example}

\begin{figure}[htb!]
	\centering
	\begin{subfigure}[b]{0.24\linewidth}
		\centering
		\includegraphics[width=\linewidth]{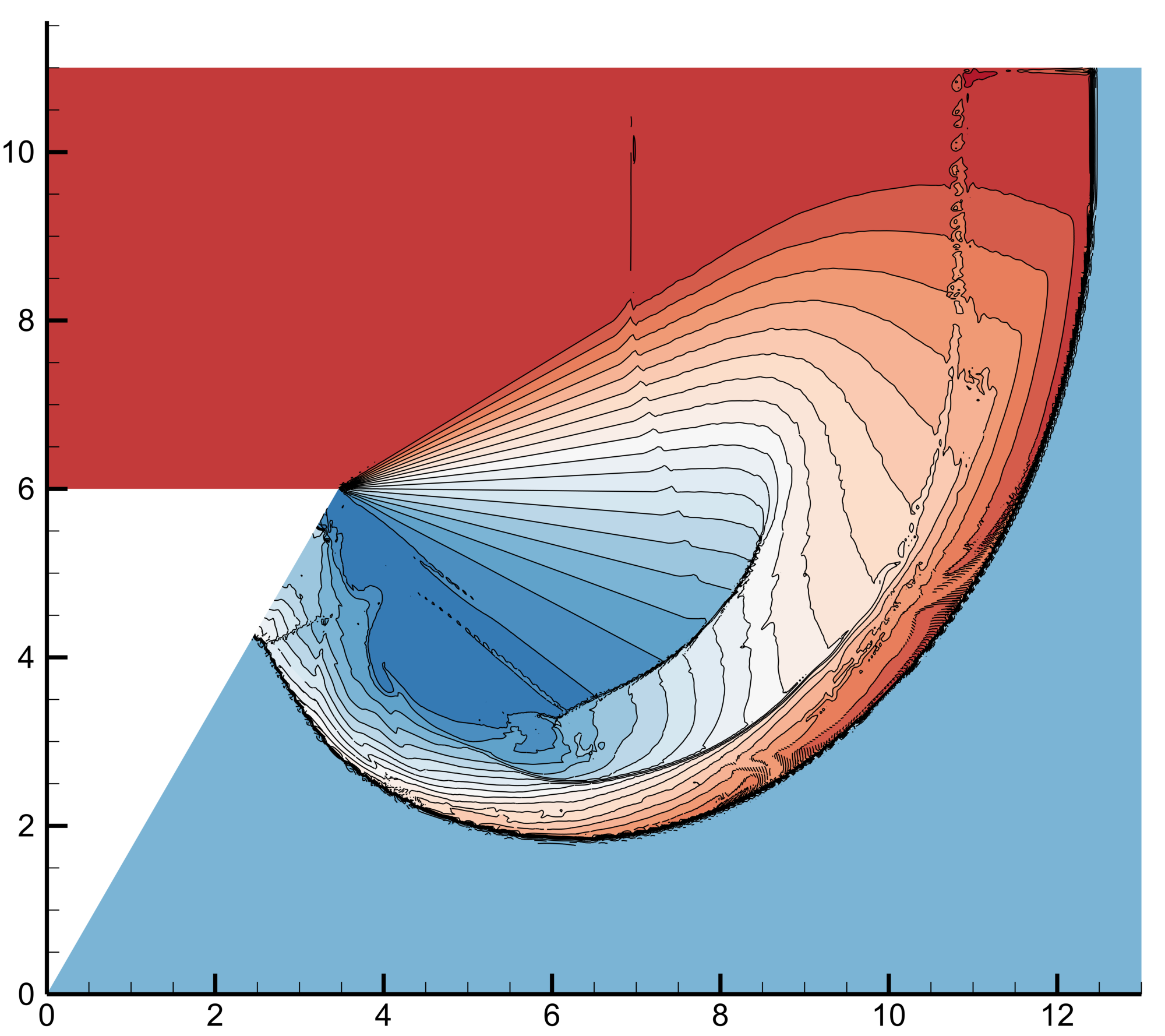}
		\caption{cRKDG3}
	\end{subfigure}
	\begin{subfigure}[b]{0.24\linewidth}
		\centering
		\includegraphics[width=\linewidth]{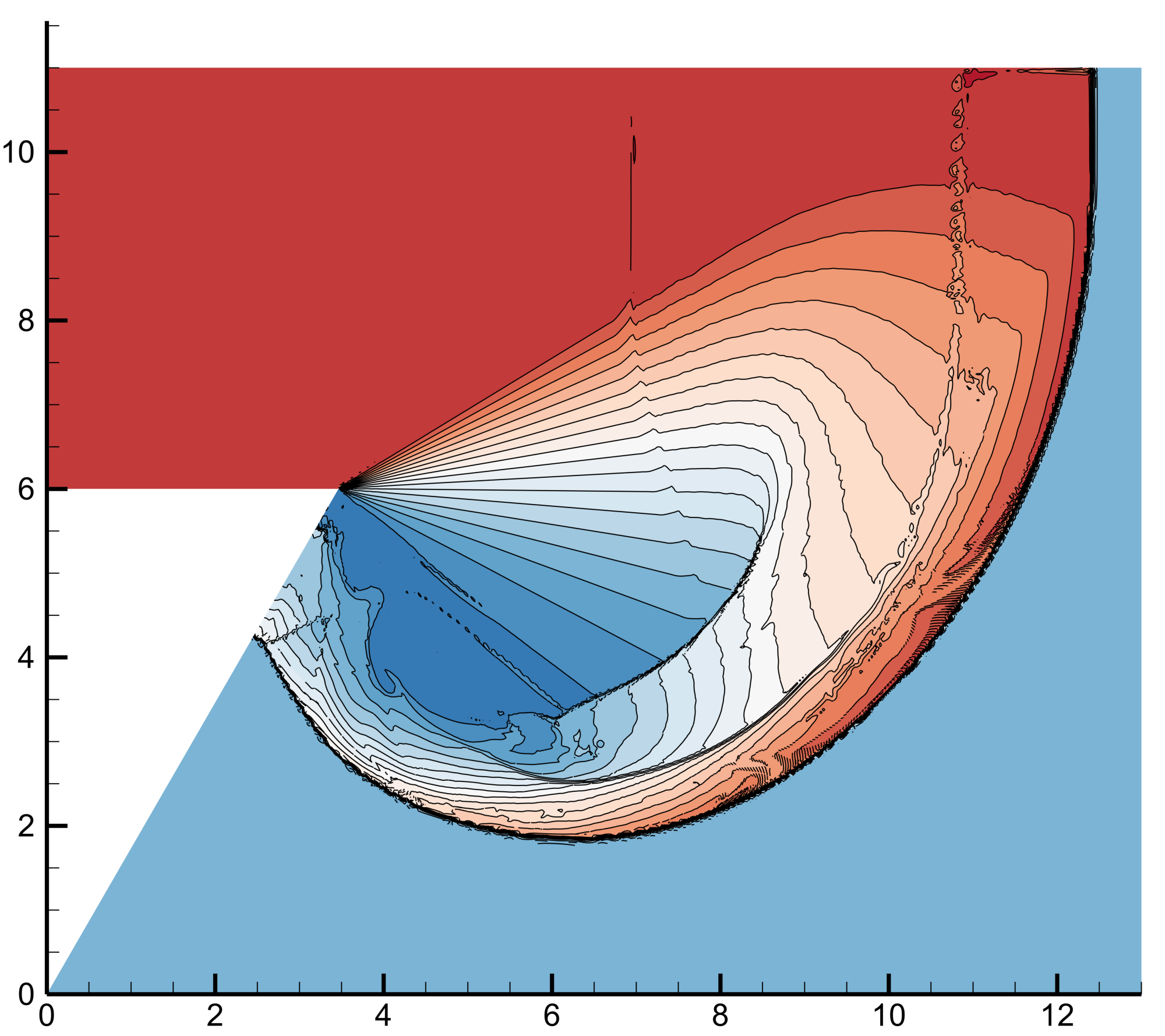}
		\caption{ADER3}
	\end{subfigure}
	\begin{subfigure}[b]{0.24\linewidth}
		\centering
		\includegraphics[width=\linewidth]{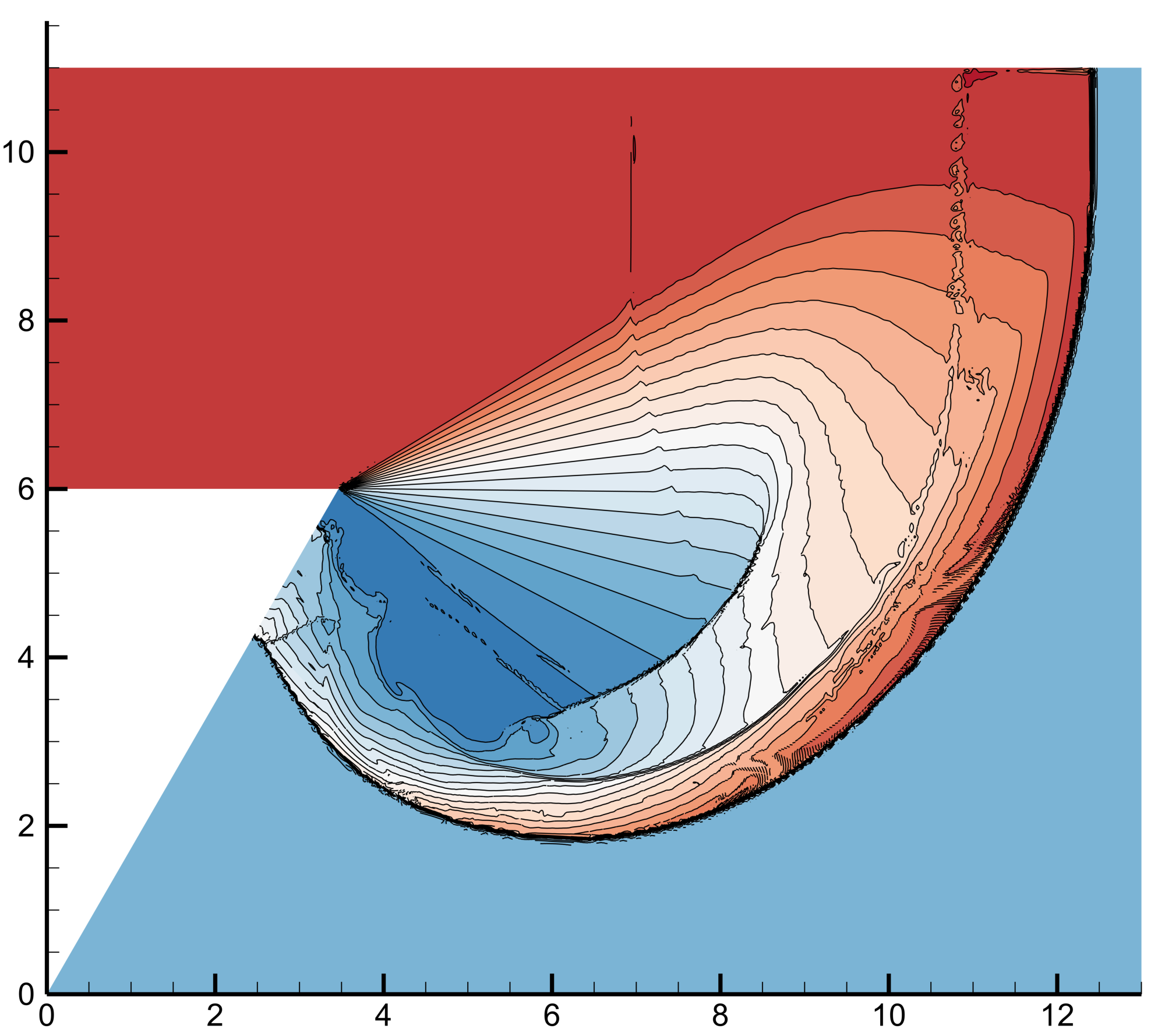}
		\caption{LWDG3}
	\end{subfigure}
	\begin{subfigure}[b]{0.24\linewidth}
		\centering
		\includegraphics[width=\linewidth]{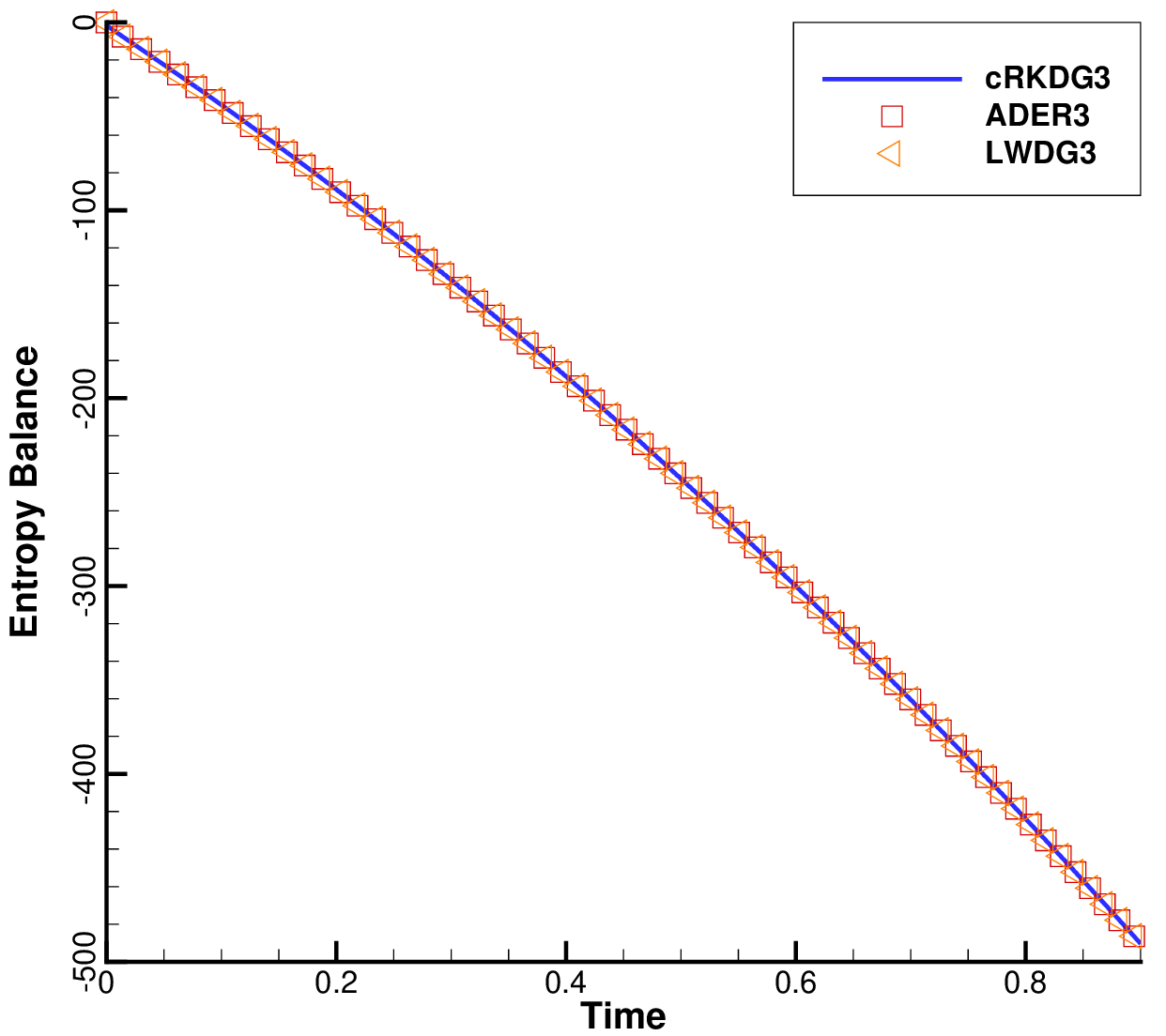}
		\caption{entropy balance}
	\end{subfigure}
	\caption{$120^\circ$ shock diffraction. 20 equally spaced density contours in \([0.04, 8.1]\).}
	\label{fig:diff120}
\end{figure}

\begin{example}[$120^\circ$ shock diffraction]\label{ex:num-diffraction120}
	We consider the $120^\circ$ shock diffraction problem~\cite[Example~6.9]{10.1007/s10915-011-9472-8} with the boundary conditions in \cite[Example~6.2.6]{10.1016/j.jcp.2017.05.025}. The mesh is obtained by three uniform refinements of the 1871-cell mesh in \cite[Figure~11(b)]{10.48550/arXiv.2611.33574}. \Cref{fig:diff120} shows the near-vertical upper incident shock and the curved diffracted front below it. Our result is comparable to those in the literature.
\end{example}

\begin{figure}[htb!]
	\centering
	\begin{subfigure}[b]{0.32\linewidth}
		\centering
		\includegraphics[width=\linewidth]{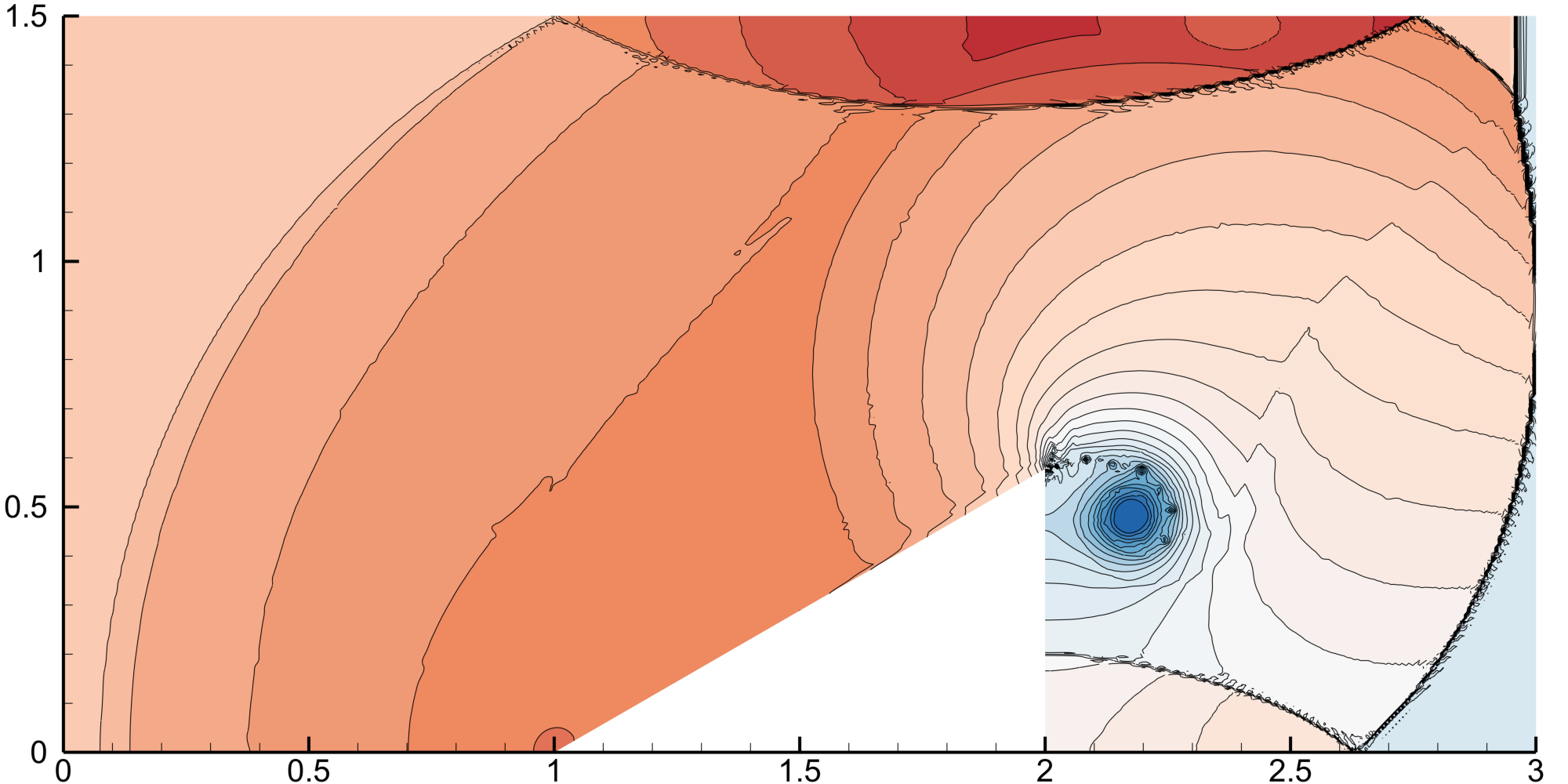}
		\caption{cRKDG3}
	\end{subfigure}
	\begin{subfigure}[b]{0.32\linewidth}
		\centering
		\includegraphics[width=\linewidth]{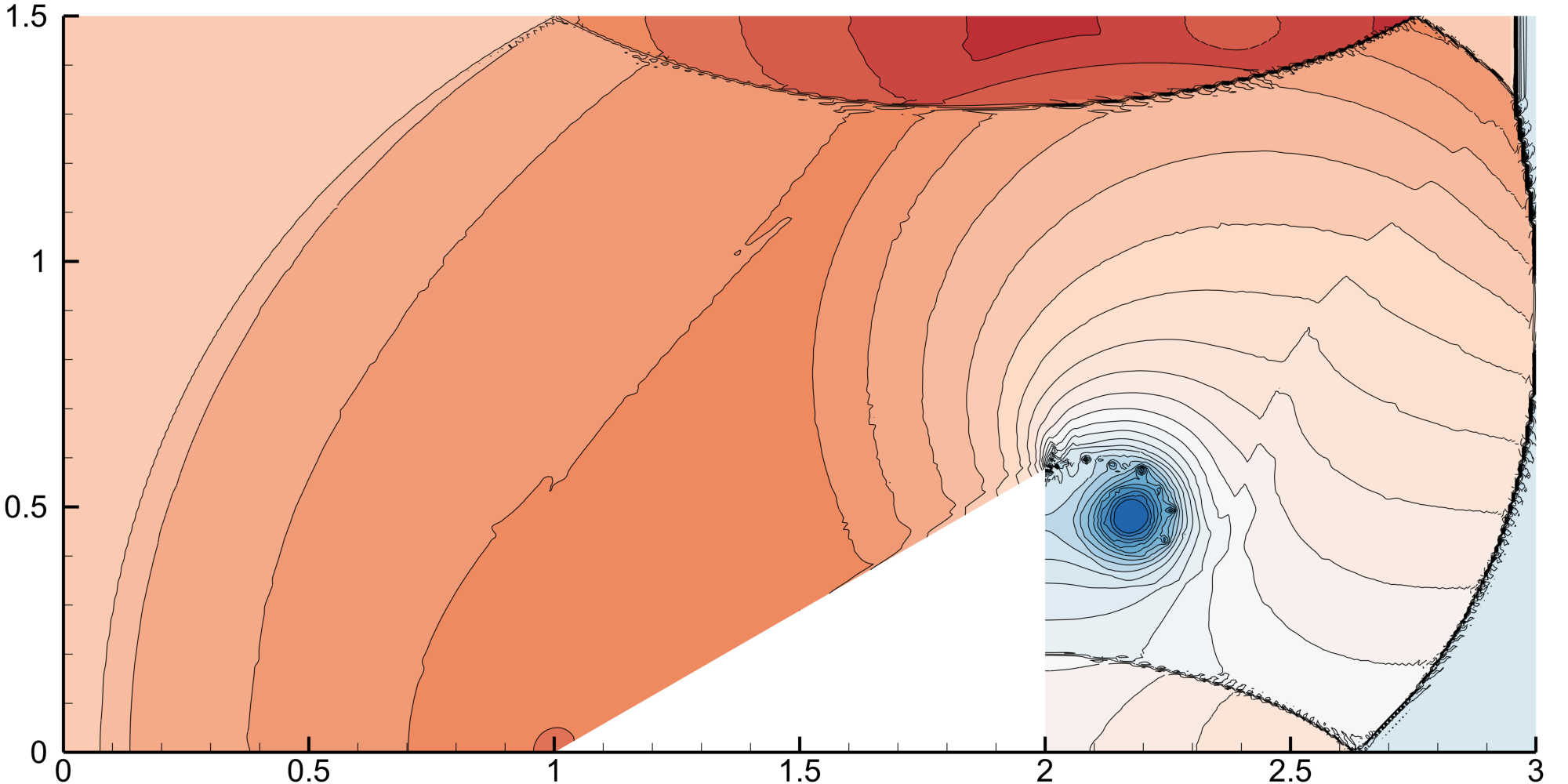}
		\caption{ADER3}
	\end{subfigure}
	\begin{subfigure}[b]{0.32\linewidth}
		\centering
		\includegraphics[width=\linewidth]{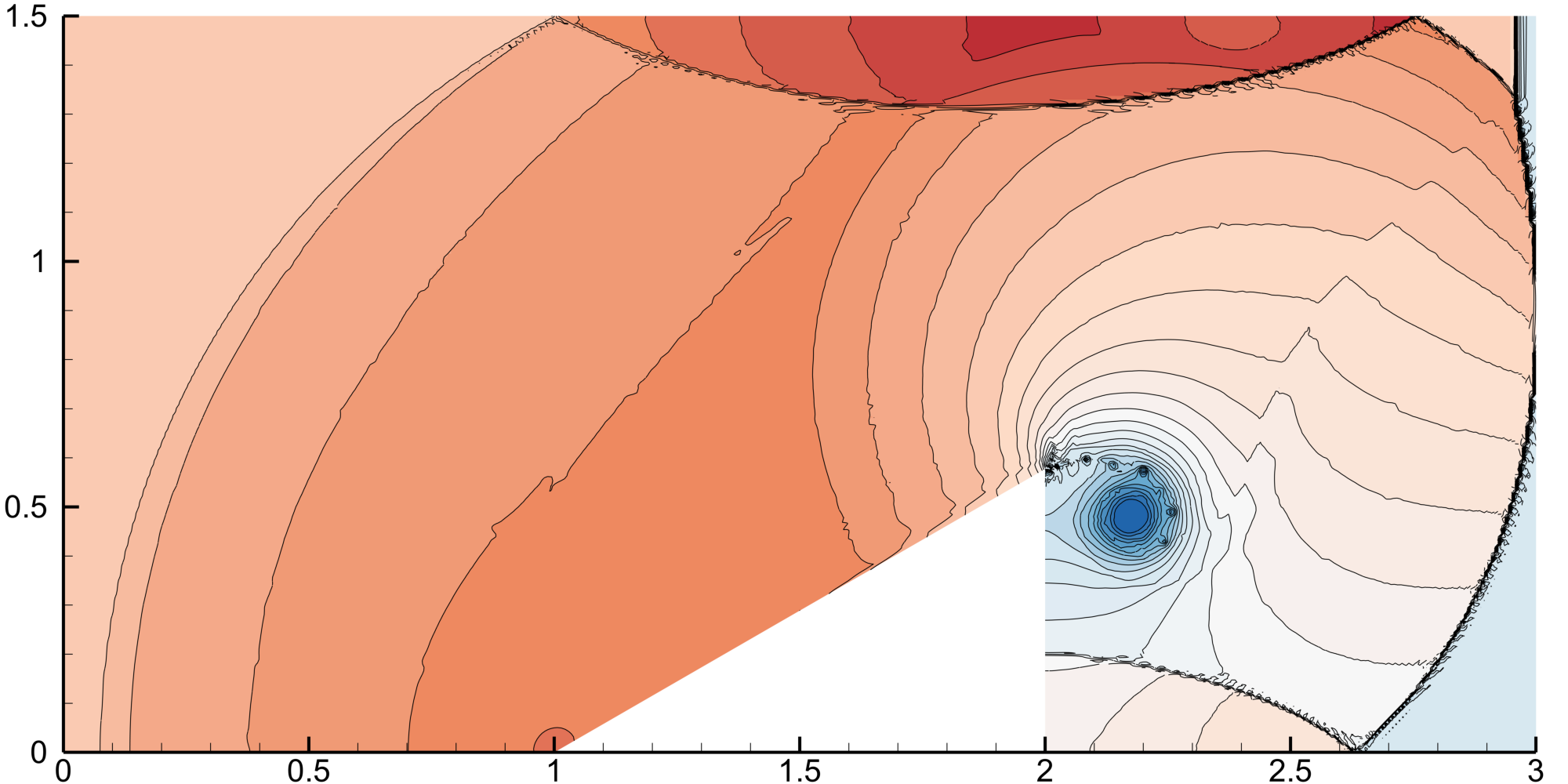}
		\caption{LWDG3}
	\end{subfigure}
	\caption{Mach~1.34 Schardin problem. 30 equally spaced density contours in \([0.6,2.9]\).}
	\label{fig:Schardin134}
\end{figure}

\begin{example}[Schardin problem at Mach 1.34]
	We consider the interaction of a Mach 1.34 shock with an equilateral wedge~\cite{10.1007/s001930000061}, following \cite[Example~6.10]{10.1007/s10915-011-9472-8}. The mesh is obtained by four uniform refinements of the mesh in \cite[Figure~11(c)]{10.48550/arXiv.2611.33574}. The methods resolve the shock--vortex interaction with little visible dissipation and remain robust in the low-pressure region without additional limiting as shown in \Cref{fig:Schardin134} at \(T=1.46\).
\end{example}

\section{Conclusions}\label{sec:conclusions}

We have extended PACL to fully discrete multi-entropy stability for compact single-step DG methods. We establish a weak entropy inequality for weighted patch averages and conservatively redistribute the cell averages and entropy budgets within each patch. The resulting methods satisfy fully discrete cell entropy inequalities under a suitable CFL condition without requiring an entropy-stable numerical flux or an auxiliary low-order scheme. We have also established a Lax--Wendroff theorem and proved that one limiting step preserves the approximation order, including at degenerate extrema.

Future work includes extensions to reconstructed DG and finite volume methods~\cite{10.1016/j.jcp.2008.05.025}, the Godunov--Powell MHD equations and convection--diffusion equations. We also aim to establish a fully discrete local minimum entropy principle for the Euler and MHD equations using convex truncations of the specific entropy.

\appendix

\section{Construction of the cRKDG predictor}\label{app:rk-reconstruction}
For the cRKDG stages $\vect{Y}_i$ in \Cref{tab:steps}, let $\vect{L}_i = -\op{D}_Kf(\vect{Y}_i)$. We construct a continuous RK extension~\cite{10.2307/2008218} $\vect{P}_K(\cdot,s)=\vect{u}+\tau\sum_i\beta_i(s)\vect{L}_i$ satisfying the accuracy assumption in \Cref{lem:relative-flux-accuracy}, where the polynomial weights satisfy $\beta_i(0)=0$ and $\beta_i(1)=b_i$. For $p=1,2,3$, corresponding to forward Euler, a two-stage second-order RK method and either of the two three-stage third-order RK methods below, respectively, set
\[
	\widetilde{\vect{P}}_K(s) =
	\begin{cases}
		\vect{u}, & p=1,\\
		\vect{u}+s\tau \vect{L}_1, & p=2,\\
		\vect{u}+s\tau \vect{L}_1+\dfrac{s^2\tau}{2c_2}(\vect{L}_2-\vect{L}_1), & p=3.
	\end{cases}
\]
Here $c_2=a_{21}$ is the second RK abscissa, equal to $1/3$ for Heun's third-order method~\cite[Eq.~(2.10)]{10.1137/23M158629X} and $1$ for SSP(3,3)~\cite{10.1016/0021-99918890177-5}.

Let $s_1,\ldots,s_p$ be the nodes of the $p$-point left Gauss--Radau rule. To match the local RK endpoint, set
\[
	\vect{P}_K(s)=\widetilde{\vect{P}}_K(s)
	+\prod_{i=1}^p\frac{s-s_i}{1-s_i}
	\left(\vect{u}+\tau\sum_j b_j\vect{L}_j-\widetilde{\vect{P}}_K(1)\right).
\]
Since $s_1=0$, $\vect{P}_K$ satisfies both RK endpoint conditions. Only the values $\vect{P}_K(s_i)=\widetilde{\vect{P}}_K(s_i)$ are needed in \eqref{eq:entropy-quadrature}.

For the smooth RK stages $\vect{y}_i$ in the proof of \Cref{prop:raw-order}, Taylor expansion gives $\op{G}(\vect{y}_2)-\op{G}(\vect{y}_1)=c_2\tau\op{G}'(\vect{U}^n)\op{G}(\vect{U}^n)+O(\tau^2)$ for $p=3$. Hence the corresponding polynomial $\widetilde{\vect{P}}_K$ has uniform error $O(\tau^p)$ for $p=1,2,3$. The endpoint correction preserves this order since the RK endpoint error is $O(\tau^{p+1})$ and the interpolation factor is bounded on $[0,1]$.

Under the hypotheses of \Cref{prop:raw-order}, replacing the smooth stages by the DG stages introduces an additional $O(\varepsilon)$ error by the same stage consistency argument. Since $\tau^p=O(\varepsilon)$, we have $\norm{\vect{P}_K(s)-\vect{U}(\cdot,t^n+s\tau)}_{L^\infty(K)}\le C\varepsilon$ uniformly in $s\in[0,1]$.

\section{CFL for linear transport with square entropy}\label{app:es-roots}
Consider linear transport with velocity $\alpha\vect{n}$, $\alpha>0$, $\abs{\vect{n}}=1$, and square entropy $\eta(u)=u^2/2$. Use exact spatial integration or the quadrature rules in \Cref{cor:space-quadrature}. We sharpen \Cref{thm:scheme-patch} by retaining the weighted sum of squared predictor increments in \eqref{eq:entropy-quadrature}.

Let $\op{D}_{K,\vect{n}}$ denote the unit-speed local DG transport operator with the norm induced by $\norm{\cdot}_{2,\omega}$. On affine cells, set
\begin{equation}\label{eq:calibration-scale}
	S_{aK}=\max\{\Lambda_{aK},\,\sup_{\abs{\vect{n}}=1}\norm{\op{D}_{K,\vect{n}}}_{2,\omega}\},
	\quad t=\tau\alpha S_{aK}.
\end{equation}
At fixed degree, $S_{aK}\simeq h_K^{-1}$ on shape-regular cells. On affine cells, exactness for linear fluxes gives $\op{D}_{K,\vect{n}}=-\vect{n}\cdot\nabla$ on $\mathbb{V}_K$, so the CK derivatives are powers of the same operator. On bilinear cells, enlarge $S_{aK}$ to include the $j$th roots of the operator norms of the interpolated CK state derivatives and the original CK flux derivatives of order $j$, $1\le j\le p-1$, for unit-speed transport.

Let $r=\norm{u-c}_{2,\omega}$. We seek bounds of the form $\norm{\Delta F}_{2,\omega}\le\alpha(P_{\rm BP}(t)-1)r$ and $\sum_i\omega_i\norm{P_K(s_i)-u}_{2,\omega}^2\le W_p(t)r^2$. The first follows from \cite[Remark~3.4]{10.48550/arXiv.2611.33574}. Since $\Delta\vect{G}^\ell=(u-c)\Delta F + \tfrac12\alpha\vect{n}\sum_i\omega_i(W_i-u)^2$, \eqref{eq:flux-state} and \eqref{eq:flux-entropy} hold with $d_{aK}^F=\alpha(P_{\rm BP}(t)-1)$ and $d_{aK}^\ell=d_{aK}^F+\alpha W_p(t)/2$.

For $p=1,2,3$, use the $p$-point left Gauss--Radau rule and the cRKDG methods of Appendix~\ref{app:rk-reconstruction}. On affine cells, the cRKDG and LWDG predictors have identical degree-$(p-1)$ expansions at the Radau nodes. On both affine and mapped cells, \eqref{eq:calibration-scale} bounds the $j$th increment term by $(s_i t)^j r/j!$ in the weighted norm. Exactness through degree $2p-2$ gives
\[
	P_{\rm BP}(t)=\sum_{j=0}^{p-1}\frac{t^j}{(j+1)!},\quad
	W_p(t)=\int_0^1\left(\sum_{j=1}^{p-1}\frac{(st)^j}{j!}\right)^2\dd s .
\]
For ADER-DG with $J=p-1$ Picard iterations, the time operator $\op{H}$ satisfies $(\op{H}v)(1)q(1)-\int_0^1(\op{H}v)q'=\int_0^1vq$ for $\op{H}v,q\in\Pk^{p-1}$. Integration by parts gives $\op{H}^j1=s^j/j!$ for $0\le j\le p-1$, yielding the same predictor expansion and bounds.

Let $t_a=\max_{K\in\mathcal T_a}\tau\alpha S_{aK}$. By \eqref{eq:patch-increments1} and \Cref{thm:patch}, $\tau A_a\le t_aP_{\rm BP}(t_a)$ and $2\tau B_a^\ell\le t_a[2P_{\rm BP}(t_a)-1+W_p(t_a)]$. Since $\mu_\ell=M_\ell=1$, \eqref{eq:cfl-entropy} holds if $tP_{\rm ES}(t)\le1$ for every active pair, where $P_{\rm ES}(t)=2P_{\rm BP}(t)-1+W_p(t)+tP_{\rm BP}(t)^2$. For all three methods, solving $r_mP_{\rm ES}(r_m)=1$ gives $r_m=0.618034$, $0.453565$ and $0.438967$ for $p=1,2,3$, respectively.

\section{Proof of the Lax--Wendroff theorem}\label{app:lw-proof}
Assume shape-regular meshes with uniformly bounded polynomial degrees and the local mesh condition $\abs{\omega_K}\le C\abs{K}$ of \cite[Remark~5.4]{10.48550/arXiv.2611.33574}. Thus each $\omega_K$ contains a uniformly bounded number of cells of comparable sizes. Use exact integration or compatible quadrature as in \Cref{rem:quadrature}, with positive volume weights and possibly signed face weights satisfying $\sum_q w_{e,q}=|e|$ and $\sum_q |w_{e,q}|\le C|e|$ uniformly in $h$. Assume $f\in C^1$ near $\mathcal D$ and use the admissible states in \eqref{eq:entropy-quadrature}. The completed fluxes and predictor maps, including traces and the RK reconstruction, preserve constants and are uniformly Lipschitz on the reference cells. The uniform interior bound allows us to prove $1-\theta_a=O(\tau/h_K)$ for small $\tau/h_K$, compensating for the factor $1/\tau$ in \eqref{eq:patch-face-correction}.

\begin{proposition}[Uniform consistency of the corrected fluxes]\label{prop:flux-consistency}
	Under these assumptions and the state and time-step bounds of \Cref{thm:entropy-limit}, for each active pair $(a,K)$,
	\begin{equation}\label{eq:small-patch-transfer}
		1-\theta_a\le C\tau/h_K,\quad
		\abs{\boldsymbol{\delta}_{aK}}\le C\tau h_K^{d-1}d_a,\quad
		d_a=\max_{J\in\mathcal T_a}\norm{\vect{u}-\vect{c}}_{L^\infty(J)},
	\end{equation}
	where $\vect{u},\vect{c}$ are as in \Cref{subsec:cfl} and $\tau=\tau_n$. If $\norm{\vect{u}-\boldsymbol{\xi}}_{L^\infty(\omega_K)}\le\delta$ for some $\boldsymbol{\xi}\in\mathcal D_0$, the vector $\boldsymbol{\mathfrak H}_{K,e}=(\boldsymbol{\mathfrak F}_{K,e},\mathfrak Q_{K,e}^1,\ldots,\mathfrak Q_{K,e}^L)$ of corrected integrated fluxes satisfies
	\begin{equation}\label{eq:uniform-corrected-flux}
		\abs{\frac{\boldsymbol{\mathfrak H}_{K,e}}{\abs{e}}-
		(\vect{f}_{\vect{n}}(\boldsymbol{\xi}),\vect{q}_1(\boldsymbol{\xi})\cdot\vect{n},\ldots,\vect{q}_L(\boldsymbol{\xi})\cdot\vect{n})}\le C\delta .
	\end{equation}
	The constants are uniform in $h$ and $\tau$.
\end{proposition}
\begin{proof}
	\emph{Local increments.} Set $\lambda=\tau/h_K$. Since $m_{aK}\simeq\abs{K}$ and $m_a\le\abs{\omega_K}\le C\abs{K}$, weighted polynomial norm equivalence gives $d_a^2\le CV_a$. For a fixed entropy $\eta=\eta_\ell$ with $\vect{v}=D\eta$, set $\Delta\vect{z}=\vect{z}_{aK}^\star-\avg{\vect{u}}_{aK}$ and $\Delta b=b_{aK}^{\ell,\star}-\avg{\eta(\vect{u})}_{aK}$. Subtracting the constant fluxes in \eqref{eq:dg} and \eqref{eq:share} gives
	\begin{equation}\label{eq:pair-time-increments}
		\abs{\Delta \vect{z}}\le C\lambda d_a,\quad
		\abs{\Delta b-\vect{v}(\vect{c})\Delta \vect{z}}\le C\lambda d_a^2 .
	\end{equation}
	Indeed, constant preservation and Lipschitz continuity give $O(d_a)$ deviations of the conservative fluxes from their values at $\vect{c}$. By \eqref{eq:relative-flux-bound} and \eqref{eq:target}, the relative volume flux $\vect{R}_{\vect{c}}^\ell(\vect{u})+\Delta\vect{G}^\ell$ is $O(d_a^2)$. Both cells sharing a contributing face belong to the patch, so the additional term $(\vect{v}(\vect{u}^\sigma)-\vect{v}(\vect{c}))(\widehat{\vect{F}}_{K,e,\tau}-\vect{F}_{\vect{n}}^\sigma)$ in \eqref{eq:target-face} is also $O(d_a^2)$. Division by $m_{aK}\simeq\abs{K}$ gives the factor $\lambda$.

	\emph{Limiting coefficients.} For sufficiently small $\lambda$, \eqref{eq:pair-time-increments} and $\mathcal D_0\Subset\operatorname{int}\mathcal D$ give $\theta_{aK}^{\rm adm}=1$. Taylor expansion at $\vect{c}$, Jensen's inequality on each cell and $J_a^\ell\ge\mu_\ell V_a/2$ give
	\[
		g_{aK}^\ell(1)\le C\lambda V_a,\quad
		g_{aK}^\ell(0)\le-\tfrac12\mu_\ell V_a+C(\lambda+\lambda^2)V_a
		\le-\tfrac14\mu_\ell V_a.
	\]
	Thus $\op{R}$ in \Cref{subsec:algorithm} gives $1-\theta_a\le C\lambda$ for $V_a>0$. The estimate is immediate for $V_a=0$ by constant preservation and for larger $\lambda$ since $1-\theta_a\le1$.

	\emph{Flux corrections.} By \eqref{eq:blend} and $\abs{\vect{Y}_a-\vect{Y}_{aK}^\star}\le Cd_a$, we obtain \eqref{eq:small-patch-transfer}. Since $N_a\le C$ and $\abs{e}\simeq h_K^{d-1}$, \eqref{eq:patch-face-correction} gives $\abs{\boldsymbol{\Phi}_{a,K,e}}/\abs{e}\le Cd_a$. The consistency of the uncorrected fluxes and $d_a\le2\delta$ yield \eqref{eq:uniform-corrected-flux}.
\end{proof}

\begin{proof}[Proof of \Cref{thm:entropy-limit}]
	\emph{Local oscillations.} Let $d_K^n\coloneqq\norm{\vect{U}_h^n-\bar{\vect{U}}_K^n}_{L^\infty(\omega_K)}$. We first show that $D_h\coloneqq\sum_{n,K}\tau_n\abs{K}d_K^n\to0$. For any smooth function $\vect{w}$ and $t\in[t^n,t^{n+1})$, applying the inverse inequality to $\vect{U}_h^n-\bar{\vect{w}}_K(t)$ on each cell in $\omega_K$ gives $d_K^n\le\frac{C}{\abs{K}} \int_{\omega_K}\abs{\vect{U}_h^n(\vect{x})-\vect{w}(\vect{x},t)}\dd x +Ch_K\norm{\nabla_{\vect{x}} \vect{w}}_\infty$, where we have used $\diam\omega_K\le Ch_K$. Multiplying by $\abs{K}$, integrating in time and using the bounded overlap of the neighborhoods $\omega_K$, we get $D_h\le C\norm{\vect{U}_h-\vect{w}}_{L^1(\Omega\times(0,T))} + Ch\norm{\nabla_{\vect{x}} \vect{w}}_\infty$. Letting $h\to0$ and using the density of smooth functions in $L^1$ gives the desired result. Similarly, $\sum_K\abs{K}d_K^0\to0$.

	For $g(\vect{U})=U_i$ or $g=\eta_\ell$, Lipschitz continuity and a positive quadrature rule exact for constants give $\abs{\op{I}_K(g(\vect{U}_h^n))/\abs{K}-g(\vect{U}_h^n(\vect{x}))}\le Cd_K^n$ for $\vect{x}\in K$. Hence the cell averages of $g(\vect{U}_h)$ converge to $g(\vect{U})$ in $L^1$, and similarly at $t=0$.

	\emph{Passage to the limit.} Let $\varphi\in C_c^\infty(\Omega\times[0,T))$ be periodic in space, with $\varphi\ge0$ for the entropy inequalities. Denote by $\varphi_K$ and $\varphi_e$ its cell and face averages at $t^{n+1}$, respectively. Multiply \eqref{eq:cell-equations} by $\varphi_K$ and sum over $K$ and $n$. By conservation, we may replace $\varphi_K$ by $\varphi_K-\varphi_e$ in the flux terms. Since $\abs{\varphi_K-\varphi_e}\le Ch_K\norm{\nabla\varphi}_\infty$ and $h_K\abs{\partial K}\le C\abs{K}$, it follows from \eqref{eq:uniform-corrected-flux} with $\boldsymbol{\xi}=\bar{\vect{U}}_K^n$ and $\delta=d_K^n$ that replacing the numerical fluxes by the physical fluxes at $\bar{\vect{U}}_K^n$ introduces an error of $O(D_h)$.

	Using the divergence theorem, $\sum_{e\subset\partial K}\abs{e} (\varphi_K-\varphi_e)\vect{n}_{K,e} =-\int_K\nabla\varphi(\vect{x},t^{n+1})\dd x$. Summation by parts in time and the above $L^1$ convergence then give the weak conservation law and the prescribed entropy inequalities~\cite{10.1002/cpa.3160130205,10.1090/S0025-5718-06-01881-3}, as in \cite[Theorem~3.9]{10.48550/arXiv.2610.30535}.
\end{proof}

\section*{Declarations}
The authors used ChatGPT and Codex (OpenAI), as well as Claude (Anthropic), to assist with mathematical discussions, proof examination, code development, and \LaTeX{} preparation. The authors reviewed and verified all AI-assisted content and computational results, made revisions as needed, and take full responsibility for the content of the manuscript. The authors declare no conflict of interest.

\section*{Acknowledgments}
Part of this research was conducted using computational and visualization resources and services provided by the Center for Computation and Visualization at Brown University. Both authors thank OpenAI for providing access to ChatGPT and Codex through the ChatGPT for Academic Researchers program. Zheng Sun also thanks Anthropic for providing access to Claude through the Claude Team plan for research labs.

\bibliographystyle{siamplain}
\bibliography{refs}
\end{document}